\documentclass[11pt]{amsart}
\usepackage[margin=1in]{geometry}
\usepackage{amsmath,amssymb,amsthm,mathtools,microtype,mathrsfs}
\usepackage{tikz,placeins,booktabs}
\usetikzlibrary{arrows.meta,calc,positioning,decorations.pathreplacing}
\usepackage[colorlinks=true,linkcolor=blue,citecolor=blue,urlcolor=blue,breaklinks=true]{hyperref}

\newtheorem{theorem}{Theorem}[section]
\newtheorem{proposition}[theorem]{Proposition}
\newtheorem{lemma}[theorem]{Lemma}
\newtheorem{corollary}[theorem]{Corollary}
\theoremstyle{definition}
\newtheorem{definition}[theorem]{Definition}
\newtheorem{openproblem}{Open problem}
\theoremstyle{remark}
\newtheorem{remark}[theorem]{Remark}

\definecolor{spBlue}{RGB}{24,105,165}
\definecolor{spRed}{RGB}{187,48,54}
\definecolor{spPurple}{RGB}{137,70,157}
\definecolor{spOchre}{RGB}{179,127,48}

\newcommand{\step}[1]{\par\smallskip\noindent\textit{#1}\enspace}
\title[Rotational invariance of chemical distance in low-intensity random interlacements]{Rotational invariance of chemical distance in low-intensity random interlacements}
\date{}
\author[Sara\'i Hern\'andez-Torres]{Sara\'i Hern\'andez-Torres}
\address[Sara\'i Hern\'andez-Torres]{Instituto de Matem\'aticas, Universidad Nacional Aut\'onoma de M\'exico, Mexico City, Mexico}
\email{saraiht@im.unam.mx}
\author[Xinyi Li]{Xinyi Li}
\address[Xinyi Li]{Beijing International Center for Mathematical Research, Peking University, Beijing, China}
\email{xinyili@bicmr.pku.edu.cn}
\author[Eviatar B. Procaccia]{Eviatar B. Procaccia}
\address[Eviatar B. Procaccia]{Faculty of Data and Decision Sciences, Technion -- Israel Institute of Technology, Haifa, Israel}
\email{eviatarp@technion.ac.il}
\author[Daisuke Shiraishi]{Daisuke Shiraishi}
\address[Daisuke Shiraishi]{ Graduate School of Informatics, Kyoto University, Kyoto, Japan}
\email{shiraishi@acs.i.kyoto-u.ac.jp}

\hypersetup{pdftitle={Rotational invariance of chemical distance in low-intensity random interlacements},pdfauthor={Sarai Hernandez-Torres, Xinyi Li, Eviatar B. Procaccia, Daisuke Shiraishi}}

\begin{document}
\raggedbottom
\begin{abstract}
We study graph distances along the edges traversed by random
interlacements on the integer lattice in dimensions five and higher.
We prove that, as the intensity tends to zero, the deterministic
limit shape of graph-distance balls, normalized to have unit radius
in a coordinate direction, converges to the Euclidean unit ball
at a polynomial rate.

%%\xinyi{[DELETABLE]} The proof couples interlacements on differently rotated lattices
%%by matching coarse trajectory samples and controlling the
%%intersections of the intervening bridges, allowing geodesics to
%%be transferred with asymptotically negligible relative cost.
% For random interlacements on $\mathbb Z^d$, $d\ge5$, the chemical
% distance on the interlacement set has a deterministic asymptotic
% shape, given by a norm $\rho_u$. We prove that this norm becomes
% Euclidean at low intensity: $\rho_u(v)/\rho_u(e_1)\to1$ uniformly on
% the unit sphere as $u\downarrow0$, with a polynomial rate. The proof
% couples the interlacements on $\mathbb Z^d$ with those on a rotated
% lattice $O\mathbb Z^d$, so that a geodesic in the first can be
% followed by a path in the second of almost the same expected length.
% The coupling matches trajectory samples through a common Gaussian
% path and then couples the short bridges between samples so that the
% connected components of their intersection graph agree on the two
% lattices.
\end{abstract}
\maketitle
\setcounter{tocdepth}{1}
\tableofcontents

\section{Introduction}
\label{sec:setup}
% \sectiongoal State the main result, Theorem~\ref{thm:main-isotropy}:
% the chemical-distance norm $\rho_u$ of random interlacements becomes
% Euclidean as $u\downarrow0$. We also state the comparison
% Theorem~\ref{thm:main-transport}, on which the whole proof rests, and
% deduce Theorem~\ref{thm:main-isotropy} from it
% (Section~\ref{sec:rotated-lattice}).

%\subsection{The chemical distance of random interlacements}
Random paths and percolation clusters carry intrinsic metrics whose
large-scale geometry is described by deterministic limit shapes.
For supercritical Bernoulli percolation, chemical-distance estimates
and shape theorems were established by Antal and
Pisztora~\cite{AntalPisztora} and Garet and Marchand~\cite{GaretMarchand};
analogous results for models with long-range correlations were
developed by Procaccia and Shellef \cite{PS14} and Drewitz, R\'ath and Sapozhnikov~\cite{DRS14}.
Identifying the shape is a further problem. In Euclidean
first-passage percolation~\cite{HowardNewman}, rotational symmetry
forces the asymptotic shape to be a Euclidean ball, whereas lattice
models may have directional preferences. Random interlacements, introduced by Sznitman~\cite{Sznitman}, provide
a natural setting in which to study whether these directional
effects disappear: as a Poisson process of doubly infinite transient
simple random walk trajectories modulo time shift on $\mathbb Z^d$, $d\ge3$, at low intensity, long portions of random walk
trajectories separate successive intersections, suggesting an
increasingly isotropic geometry. In this paper, we prove that the
chemical-distance limit shape of random interlacements becomes
Euclidean as the intensity tends to zero in dimensions $d\ge5$.

%Random interlacements at level $u>0$ ,
Let us describe the model and relevant results in a more precise fashion.
We write $\mathcal I^u\subset\mathbb Z^d$
for the set of sites visited by at least one trajectory, and $\mathcal E^u$ for
the set of nearest-neighbour edges crossed, by at least one
trajectory. The \emph{interlacement graph} at level $u$ is $(\mathcal I^u,\mathcal E^u)$.
Almost surely, any two vertices of $\mathcal I^u$ are joined by
a path in $\mathcal E^u$ that uses the traces of at most $\lceil d/2\rceil$
trajectories~\cite[Theorem~2.2]{ProcacciaTykesson},~\cite{RathSapozhnikov}; in
particular, the interlacement graph is almost surely connected. We denote its
graph distance by $d_u$, also called the \emph{chemical distance}, and study it in the low-intensity regime $u\downarrow0$. We write $|\cdot|$ for the Euclidean norm and
$e_1,\ldots,e_d$ for the coordinate unit vectors. For
$x\in\mathbb R^d$, let $[x]_u$ be a vertex of $\mathcal I^u$ closest to $x$ in Euclidean distance, with ties broken by an arbitrary fixed measurable rule. % (for instance,  lexicographic order).

Černý and Popov proved a
shape theorem for the chemical distance on the intrinsic graph of $\mathcal{I}^u$, in which any two neighbouring vertices of $\mathcal I^u$ are joined by an edge ~\cite[Theorems~1.1 and 1.3, Remark~1.4]{CP} (see also~\cite{DRS14}). 
As explained in \cite[Section~1, pp.~2--3]{HPR}, the argument of Černý and
Popov applies, with minor modifications, to the interlacement graph
considered here, and gives a function $\rho_u$ on $\mathbb Z^d$ such that
\begin{equation}\label{eq:norm-definition}
 n^{-1}d_u([0]_u,[nv]_u)\longrightarrow\rho_u(v)
 \quad\text{a.s. and in }L^1,\qquad v\in\mathbb Z^d.
\end{equation}
By homogeneity and continuity, $\rho_u$ extends to a norm on $\mathbb R^d$.

%%\sarai{I checked and we would need additional arguments to state our results for intrinsic graph on $\mathcal{I}^u  $. Not worth it.}

%The $L^1$ statement in \cite[Section~1]{HPR} uses $\ell^1$-nearestprojections; Lemma~\ref{lem:projection-invariance} shows that this choice does not affect \eqref{eq:norm-definition}. 
%and for every fixed $v\in\mathbb R^d$ the uniform shape theorem together with the vacancy bound \eqref{eq:projection-vacancy-tail} gives $|[nv]_u-nv|=o(n)$ and $n^{-1}d_u([0]_u,[nv]_u)\to\rho_u(v)$ almost surely.
For $d\ge5$, Hern\'andez-Torres, Procaccia and Rosenthal~\cite[Theorems~1 and 2]{HPR} showed that for every $\epsilon>0$ and
all sufficiently small $u$,
\begin{equation} \label{eq:HPR-bound}
 c_\epsilon u^{-1/2+\epsilon}|v|\le\rho_u(v)\le c_1u^{-1/2}|v|.
\end{equation}
So at low intensity $\rho_u$ is comparable to a multiple of the
Euclidean norm, up to a factor $u^{-\epsilon}$. Černý and Popov asked
\cite[Remark~1.2]{CP} whether $\rho_u$ becomes isotropic as
$u\downarrow0$, and Hern\'andez-Torres, Procaccia and Rosenthal
conjectured \cite{HPR} that $u^{1/2}\rho_u$ converges to a constant
multiple of the Euclidean norm. Our main result proves the isotropy
implied by this conjecture, and hence answers the analogue of the question of
Černý and Popov for the interlacement graph $(\mathcal I^u,\mathcal E^u)$. 

\begin{theorem}\label{thm:main-isotropy}
For every $d\ge5$,
\begin{equation} \label{eq:main-isotropy}
 \lim_{u\downarrow0}\sup_{|v|=1}
 \left|\frac{\rho_u(v)}{\rho_u(e_1)}-1\right|=0.
\end{equation}
Moreover, there are $c<\infty$, $u_0>0$ and $\kappa_{\mathrm{iso}}>0$,
depending only on $d$, such that the supremum is at most
$cu^{\kappa_{\mathrm{iso}}}$ for $0<u<u_0$.
\end{theorem}

Equivalently, the unit balls of $\rho_u/\rho_u(e_1)$ converge to the
Euclidean unit ball in Hausdorff distance. 
%We have not tried to optimize the exponent $\kappa_{\mathrm{iso}}$.

\subsection{Comparison with a rotated lattice}
\label{sec:rotated-lattice}
% \subgoal State Theorem~\ref{thm:main-transport} and deduce
% Theorem~\ref{thm:main-isotropy} from it.

The law of random interlacements is invariant under the symmetries of
$\mathbb Z^d$, but a
general rotation does not preserve $\mathbb Z^d$, so symmetry is not enough to give isotropy. Instead, we compare the interlacements on
$\mathbb Z^d$ with those on a rotated copy of the lattice.

Let $O(d)=\{O:O^TO=I_d\}$ be the orthogonal group. 
Fix $O\in O(d)$, and write $\Lambda_1=\mathbb Z^d$ and $\Lambda_2=O\mathbb Z^d$. We call
$\Lambda_1$ the \emph{source} lattice and $\Lambda_2$ the \emph{target} lattice.
Random interlacements on $\Lambda_2$ are defined as the image under $O$ of random
interlacements on $\mathbb Z^d$, and we write $(\mathcal I^{s,u},\mathcal E^{s,u})$,
$d_{s,u}$ and $[x]_{s,u}$ for the objects defined above on $\Lambda_s$, $s\in\{1,2\}$, dropping
the index $s$ on the source lattice. (Ties in $[x]_{2,u}$ are broken by the image
under $O$ of the rule on $\mathbb Z^d$.) 
By construction, the chemical-distance norm of the target graph is
$v\mapsto\rho_u(O^{-1}v)$. So if chemical distances on the two graphs nearly agree, then $\rho_u$ is nearly invariant under the rotation $O$.

The heart of the paper is the following comparison: geodesics of the
source lattice can be followed in the target lattice at a cost that
is, on average, only a factor $1+o(1)$ larger as $u\downarrow0$.
To state it, we write $|\gamma|$
for the number of edges of a finite path $\gamma$. 
When the two processes are coupled, $\mathbb P$ and $\mathbb E$ denote the joint law, including any
auxiliary randomness, and its expectation.

\begin{theorem}[Path comparison]\label{thm:main-transport}
For all sufficiently small $u>0$ there are $\varepsilon_u$ and
$c(u)<\infty$, with $\varepsilon_u\to0$ as $u\downarrow0$, such that
for every $O\in O(d)$ and $z\in\mathbb Z^d$ the two level-$u$
interlacement processes on $\Lambda_1$ and $\Lambda_2$ admit a
coupling with the following property. Let $\gamma_z$ be a geodesic of
the source graph from $[0]_{1,u}$ to $[z]_{1,u}$, chosen as a
measurable function of the source configuration. Then there is a path
$\widetilde\gamma_z$ in the target graph from $[0]_{2,u}$ to
$[z]_{2,u}$, measurable with respect to the coupled configuration and
its auxiliary randomness, such that
\begin{equation}\label{eq:main-transport}
 \mathbb E |\widetilde\gamma_z|\le(1+\varepsilon_u)\mathbb E |\gamma_z|+c(u).
\end{equation}
The constants $\varepsilon_u$ and $c(u)$ do not depend on $O$, $z$ or
the choice of the geodesic.
\end{theorem}

Both lattices sit in the same space $\mathbb R^d$, and the target endpoints
$[0]_{2,u}$ and $[z]_{2,u}$ are the nearest occupied target vertices to the
same points $0,z\in\mathbb R^d$ as the source endpoints.
%This is what turns \eqref{eq:main-transport} into a comparison of $\rho_u$ in two directions.

Before discussing the proof of Theorem~\ref{thm:main-transport}, let us show
how it implies Theorem~\ref{thm:main-isotropy}. 
%Applied along a ray, Theorem~\ref{thm:main-transport} gives the one-sided bound $\rho_u(O^{-1}v)\le(1+\varepsilon_u)\rho_u(v)$. Since $O$ is arbitrary and $\varepsilon_u$ does not depend on it, applying this bound to both $O$ and $O^{-1}$ makes it two-sided.

\begin{proof}[Proof of the first part of Theorem~\ref{thm:main-isotropy}, assuming Theorem~\ref{thm:main-transport}]
Fix $u>0$ small enough that Theorem~\ref{thm:main-transport} applies, and fix
$O\in O(d)$.

\step{Step 1: integer directions.} Let
$v\in\mathbb Z^d\setminus\{0\}$, and for each $n$ apply
Theorem~\ref{thm:main-transport} with $z=nv$. Only the marginal laws
enter below, so the couplings for different $n$ need not be related.
On the source side, $|\gamma_{nv}|=d_u([0]_u,[nv]_u)$, so
$n^{-1}\mathbb E|\gamma_{nv}|\to\rho_u(v)$ by the $L^1$ convergence in
\eqref{eq:norm-definition}. On the target side,
$|\widetilde\gamma_{nv}|\ge d_{2,u}([0]_{2,u},[nv]_{2,u})$, whose law
does not depend on the coupling. Applying $O^{-1}$ turns the target
graph into an interlacement graph on $\mathbb Z^d$ and the points
$0,nv$ into $0,nO^{-1}v$, so the almost-sure convergence in real
directions (with the projection convention of
Lemma~\ref{lem:projection-invariance}) gives
$n^{-1}d_{2,u}([0]_{2,u},[nv]_{2,u})\to\rho_u(O^{-1}v)$ almost surely
under the target law. Fatou's lemma and \eqref{eq:main-transport} give
\begin{equation}\label{eq:one-sided-comparison}
 \rho_u(O^{-1}v)
 \le\liminf_{n\to\infty}\frac{\mathbb E\,d_{2,u}([0]_{2,u},[nv]_{2,u})}{n}
 \le\liminf_{n\to\infty}\frac{\mathbb E|\widetilde\gamma_{nv}|}{n}
 \le(1+\varepsilon_u)\rho_u(v).
\end{equation}

\step{Step 2: all directions.} By homogeneity
\eqref{eq:one-sided-comparison} extends to $v\in\mathbb Q^d$, and by
continuity of the two norms to $v\in\mathbb R^d$. Since
$\varepsilon_u$ does not depend on $O$, we have shown
$\rho_u(O^{-1}w)\le(1+\varepsilon_u)\rho_u(w)$ for all
$w\in\mathbb R^d$ and $O\in O(d)$.

\step{Step 3: two-sided bound.} Let $|v|=1$ and choose $O$ with
$Ov=e_1$. Taking $w=e_1$ gives
$\rho_u(v)=\rho_u(O^{-1}e_1)\le(1+\varepsilon_u)\rho_u(e_1)$.
Replacing $O$ by $O^{-1}$ and taking $w=v$ gives
$\rho_u(e_1)=\rho_u(Ov)\le(1+\varepsilon_u)\rho_u(v)$. Hence
\[
 (1+\varepsilon_u)^{-1}\le\frac{\rho_u(v)}{\rho_u(e_1)}\le1+\varepsilon_u,
 \qquad |v|=1,
\]
and letting $u\downarrow0$ proves the first part of
Theorem~\ref{thm:main-isotropy}. The rate follows in the same way from
the bound $\varepsilon_u\le cu^{\kappa_{\mathrm{iso}}}$ of
Corollary~\ref{cor:polynomial-isotropy}.
\end{proof}

The rest of the paper is devoted to the proof of
Theorem~\ref{thm:main-transport}. A natural first attempt is to couple each
source trajectory with a target trajectory through a common Gaussian path,
using a strong approximation theorem, so that the coupled trajectories stay
within logarithmic distance of each other. However, this is not enough: a geodesic
switches between trajectories at their intersections, and intersections are
not preserved by a coupling of nearby trajectories. We therefore couple at
two levels. Trajectories are first matched only at a coarse scale, and the
fine-scale pieces are then coupled so that the connected components of their
intersection pattern agree on the two lattices.
Section~\ref{sec:construction-idea} gives a detailed overview of the proof.

\subsection{Open problems}
\label{sec:open-problems}
Theorem~\ref{thm:main-isotropy} settles the isotropy question of
\cite[Remark~1.2]{CP} for the traversed-edge graph. The scale part of
the conjecture of \cite{HPR} is still open.

\begin{openproblem}[Asymptotic scale]\label{prob:asymptotic-scale}
Theorem~\ref{thm:main-isotropy} establishes that $\rho_u(v)=\rho_u(e_1)|v|(1+o(1))$ uniformly in $v\ne0$  as
$u\downarrow0$. It remains to understand the quantity $\rho_u(e_1)$. The bounds~\eqref{eq:HPR-bound} suggest that $\rho_u(e_1)$ is of order $u^{-1/2}$, as conjectured in~\cite{HPR}. The lower bound loses a factor $u^{-\epsilon}$, which comes from the number of cut points that can be guaranteed on the trajectories followed by a geodesic.
Determine the asymptotic behaviour of $\rho_u(e_1)$ as $u\downarrow0$.
In particular, does $\lim_{u\downarrow0}u^{1/2}\rho_u(e_1)$ exist
and belong to $(0,\infty)$?
\end{openproblem}

\begin{openproblem}[Regularity of $\rho_u$ as a function of $u$]
For supercritical Bernoulli percolation on $\mathbb Z^d$, the chemical
distance norm is continuous with respect to the percolation
parameter~\cite{GMPT17}, and Lipschitz continuous away from the critical
parameter~\cite{CD22}. The latter extends to transitive graphs of
polynomial growth~\cite{GP25}. Lipschitz continuity of the chemical
distance norm also holds in other models, such as the Poisson Boolean
model~\cite{dubin2026lipschitz}.
Similar questions arise for the interlacement graph considered in this
paper. Is $u\mapsto\rho_u$ continuous?
For every $x$, the map $u\mapsto\rho_u(x)$ is non-increasing and, by
subadditivity, left-continuous, so the question is whether it is
right-continuous. This requires control of the geodesics when a small
fraction of the trajectories is removed. 
\end{openproblem}

%\xinyi{MAYBE SARAI SHOULD WRITE ONE OR TWO SENTENCES.}
\begin{openproblem}[Dimensions three and four]
\label{prob:low-dimensional-isotropy}
For $d\in\{3,4\}$, does $\rho_u(v)/\rho_u(e_1)\to1$ uniformly over
$|v|=1$ as $u\downarrow0$? The positive chemical speed used in
$d\ge5$ fails already for a single $n$-step simple random walk:
the expected distance between its endpoints in its trace is at most
$n^{5/6+o(1)}$ in $d=3$ \cite{BurdzyLawler} and is of order
$n/\sqrt{\log n}$ in $d=4$ \cite{ShiraishiWatanabe}. At levels
$u_N=d\alpha N^{2-d}$, $\alpha>0$, the rescaled occupation measures
converge to those of rotationally invariant Brownian interlacements
\cite[Theorem~3.2]{SznitmanBI}. In $d=3$ their trajectories intersect,
but this limit does not control the chemical distance between
successive intersections. In $d=4$ distinct Brownian interlacement
trajectories are almost surely disjoint, so the lattice switches
have no counterpart in the limiting trace
\cite[Proposition~2.5]{SznitmanBI}.
\end{openproblem}
% \begin{openproblem}[Dimensions three and four]
% Does $\rho_u(v)/\rho_u(e_1)\to1$ uniformly for $|v|=1$ as
% $u\downarrow0$ in dimensions $3$ and $4$?
% %\eviatar{should we say something about the different scaling of a single random walk in dimension $3$?}

% %\vspace{3mm}
%%%%\xinyi{MOVE Section 2.6 here and integrate}

% \xinyi{OPEN Q3: CONENCTION TO BROWNIAN INTERLACEMENT, ETC.}
% \end{openproblem}

\begin{remark}[The restriction to dimensions $d\ge5$]
The positive chemical speed $a$ in
\eqref{eq:lazy-chemical-speed} appears in both the source
estimate \eqref{eq:source-cover-good} and the target estimate
of Corollary~\ref{cor:selected-bridge-costs}.
Their matching leading terms yield the $1+o(1)$ factor
in \eqref{eq:global-total-cost}.

In dimension four, Shiraishi and Watanabe
\cite{ShiraishiWatanabe} proved that the expected graph
distance between the endpoints of an $n$-step simple
random walk, measured in its trace, is asymptotic to
$f(n)=c\,n(\log n)^{-1/2}$ for some constant $c>0$.
Substituting this scaling into the block decomposition
of Proposition~\ref{prop:bridge-chemical-upper}, with
$r=\lfloor K^{1/4}\rfloor$, would give
$(K/r)f(r)\sim2f(K)$, so direct summation does not
yield the required $1+o(1)$ factor.
Our proof also uses square summability of the Green
function and the scale window $2/d<\vartheta<1/2$,
both unavailable in dimensions three and four.

In dimension three, the intersection graph of Brownian
path segments over equal time intervals has a deterministic
graph-distance exponent $\theta\in(1/2,5/6]$
\cite{ShiraishiBrownian}; see also \cite{BaumlerHutchcroft}.
Whether an analogous exponent exists for a simple random
walk trace and agrees with $\theta$ remains open.
\end{remark}

\subsection{Organization}
Section~\ref{sec:preliminaries} collects notation and standard facts
about walks and interlacements. Section~\ref{sec:construction-idea}
describes the whole proof top-down: it states how the main estimates
combine, lists the scales, and indicates where each ingredient is
proved (Figure~\ref{fig:proof-tree}). Section~\ref{sec:skeleton-coupling}
couples the skeletons, and Section~\ref{sec:contact-partitions} couples
the bridges between skeleton points. Section~\ref{sec:walk-estimates}
proves estimates for single walks and for excursions through a ball,
and Section~\ref{sec:spatial-estimates} turns them into bounds that
hold simultaneously along all paths. Section~\ref{sec:global-transport}
puts everything together and proves Theorem~\ref{thm:main-transport}
and the rate in Theorem~\ref{thm:main-isotropy}.

\medskip

\noindent {\bf Acknowledgments}. The authors would like to thank Marek Biskup, Balasz Rath and Artem Sapozhnikov for fruitful discussions about this project. 

S.H.-T.~acknowledges the
support of the UNAM-PAPIIT grant IA106126. X.L.~is supported by Beijing Natural Science Foundation (JQ26001), National Natural Science Foundation of China (No.~12631006) and the National Key R\&D Program of China (No.~2021YFA1002700).  E.B.P~is supported by DFG grant
5010383 and COST grant CA24122.
D.S.~is supported in part by JSPS KAKENHI Grant Numbers JP26K00609 and JP23K22399.
\medskip

\noindent {\bf AI Statements}. This paper grew out of ideas developed by the authors through several years of discussion. AI tools provided substantial assistance in organizing these ideas, carrying out the calculations needed to choose the scales used in the proofs, and preparing a first draft. The authors then carefully reviewed and revised the draft to produce the present manuscript and take responsibility for its contents.

\section{Notation and preliminaries}
\label{sec:preliminaries}

In this section we fix notation and recall standard facts used throughout.
% Three of them are worth keeping in mind: the occupation identity
% \eqref{eq:time-blocking-palm}, which says that interlacements seen
% from a visit to a point look like a two-sided walk; the lazy
% representation \eqref{eq:lazy-representation}, which lets us work with
% lazy walks; and the chemical speed $a$ of
% \eqref{eq:lazy-chemical-speed}, the constant that cancels in the proof.
%Objects that are used in only one part of the proof are introduced there.

\subsection{General conventions}
 Throughout the paper we assume $d\ge5$ and $0 < u < 1$. %, which is the high-dimensional regime
%for intersections of random walks~\cite{ErdosTaylor}.

We write $\operatorname{PRM}(\mu)$ for the law of a Poisson random
measure with intensity $\mu$, $\mathcal L(\cdot)$ for the law of a
random element, and $d_{\mathrm{TV}}(\mu,\mu')=\sup_A|\mu(A)-\mu'(A)|$
for total variation distance. For a finite set $A$, $|A|$ is its
cardinality; for $z\in\mathbb Z^d$, $|z|_1=\sum_i|z_i|$.

For a graph $G$, we write $d_G$ for its graph distance, with
$d_G(x,y)=\infty$ if $x$ and $y$ lie in different connected components,
and for a set $A$ we write $G|_A$ for the subgraph of $G$ induced by
$A\cap V(G)$.

Recall the source and target lattices $ \Lambda_1 = \mathbb{Z}^d$ and $ \Lambda_2 = O\mathbb{Z}^d$ of Section~\ref{sec:rotated-lattice}. It is convenient to write $\Lambda_s=O_s\mathbb Z^d$
for $s\in\{1,2\}$, where $O_1=I_d$ and $O_2=O$. 
For $x\in\mathbb R^d$ and $r>0$ we write $B(x,r)$ for the Euclidean
ball and $B_\infty(x,r)$ for the box aligned with the axes of $\Lambda_s$:
\[
 B(x,r)=\{y\in\Lambda_s:|y-x|\le r\},\qquad
 B_\infty(x,r)=\{y\in\Lambda_s:\|O_s^{-1}(y-x)\|_\infty\le r\}.
\]
The lattice will be clear from the context. We measure distances between points
of different lattices in $\mathbb R^d$. 

\emph{Constants.} The letters $c,c_1,c_2,\ldots$ denote positive
finite constants that depend only on $d$ and on indicated fixed
parameters. In particular, they are uniform in $u$ and $O$, and their values may
change from line to line. We write $c(u)<\infty$ for a constant that
may depend on $u$ but is uniform in $O$ and in the endpoints of the
paths considered, and $Z_u\ge0$ for a random variable with
$\mathbb EZ_u<\infty$, with the same uniformity. 
%Such additive terms are harmless: in the proof of Theorem~\ref{thm:main-isotropy} they are divided by the displacement $n$, which tends to infinity at fixed $u$.
%In particular, we never need to control them as $u\downarrow0$. 
All asymptotic statements in $u$ hold for sufficiently small $u$.

\subsection{Random walks}
The simple and lazy random walk kernels on $\Lambda_s$ are
\[
 R_s(x,y)=\frac1{2d}\sum_{i=1}^d
 \bigl(\mathbf1_{\{y=x+O_se_i\}}+\mathbf1_{\{y=x-O_se_i\}}\bigr),
 \qquad Q_s=\tfrac12(I+R_s),
\]
where $I(x,y)=\mathbf1_{\{x=y\}}$. For a kernel $\mathsf p$, we write
$\mathbf{P}_x^{\mathsf p}$ and $\mathbf{E}_x^{\mathsf p}$ for the law
and expectation of the random walk $(S_n)_{n\ge0}$ with kernel $\mathsf p$
started at $x$. Unless said otherwise, a random walk has the lazy kernel
$Q_s$; the holding steps remove parity constraints from local limit
theorems \cite[Section~2.1]{LL} and do not change traversed edges. On
$\mathbb Z^d$ we write $Q=Q_1$, $\mathbf{P}_x=\mathbf{P}_x^Q$ and
$\mathbf{E}_x=\mathbf{E}_x^Q$. Durations count $Q_s$-steps, including
holding (lazy) steps.

For a path $w$ and an interval $J\subset\mathbb R$,
$w[J]=\{w_n:n\in J\cap\mathbb Z\}$ is the set of visited vertices;
parentheses indicate open endpoints. Hitting and exit times are
\[
 H_A=\inf\{n\ge0:S_n\in A\},\qquad
 \widetilde H_A=\inf\{n\ge1:S_n\in A\},\qquad
 \tau_{\mathcal D}=\inf\{n\ge0:S_n\notin \mathcal D\}.
\]
The transition and killed transition probabilities are
$q_n^s(x,y)=Q_s^n(x,y)$ and
$q_{\mathcal D,n}^s(x,y)=\mathbf{P}_x^{Q_s}(S_n=y,n<\tau_{\mathcal D})$;
we omit $s$ when $s=1$. We write $g(x,y)=\sum_{n\ge0}R_1^n(x,y)$ for
the Green function of simple random walk and
$G_{\mathcal D}^{\mathsf p}(x,y)=\sum_{n\ge0}
\mathbf{P}_x^{\mathsf p}(S_n=y,n<\tau_{\mathcal D})$ for the Green
function killed outside $\mathcal D$. The inner and outer vertex
boundaries of $A\subset\Lambda_s$ are
\[
 \partial_{\mathrm{in}}A=\{x\in A:R_s(x,A^c)>0\},\qquad
 \partial_{\mathrm{out}}A=\{y\notin A:R_s(y,A)>0\},
\]
where $R_s(y,A)=\sum_{x\in A}R_s(y,x)$. We use the heat-kernel,
Green-function and Harnack estimates of
\cite[Chapters~2, 4 and 6]{LL}.

 The $n$-step \emph{bridge law} from $x$ to $y$ is
\begin{equation} \label{eq:bridge}
 \mathbf{P}_{x,y}^{\mathsf p,n}
 =\mathbf{P}_x^{\mathsf p}\bigl((S_0,\ldots,S_n)\in\cdot\mid S_n=y\bigr),
\end{equation}
defined when $\mathsf p^n(x,y)>0$; $\mathbf{E}_{x,y}^{\mathsf p,n}$
is its expectation. A bridge \emph{occurrence} consists of a bridge
together with the trajectory and time interval it belongs to, so two
occurrences with the same endpoints are still distinct.

\subsection{Random interlacements}
\label{sec:prelim-interlacements}
In this subsection, we recall the construction of random interlacements and prove the occupation
identity \eqref{eq:time-blocking-palm}, which is used in
Propositions~\ref{prop:exact-time-blocking} and \ref{prop:joining-limit}.

We follow the notation and normalization of
\cite[Theorem~1.1 and Remark~1.4]{Sznitman}. We need interlacements
built from the kernels $\mathsf p\in\{R_s,Q_s,Q_s^K\}$, where $K$ is
the sampling period set in Table \ref{tab:scales} and used in Section~\ref{sec:skeleton-coupling}.
The proof of \cite[Theorem~2.1]{Teixeira} applies unchanged to these
symmetric transient kernels, allowing holding transitions and taking
counting measure as the reversible measure.

Let $W_{\mathsf p}$ be the space of two-sided $\mathsf p$-paths that
visit every finite set finitely often, and let
$(\theta_nw)_j=w_{n+j}$, $n,j\in\mathbb Z$, be the time shifts. Set
$W_{\mathsf p}^*=W_{\mathsf p}/\sim$, where $w\sim w'$ if
$w'=\theta_nw$ for some $n\in\mathbb Z$, and let
$\pi^*:W_{\mathsf p}\to W_{\mathsf p}^*$ be the quotient map; these
spaces carry their coordinate and quotient $\sigma$-fields. For finite
$A$ put
\[
 e_A^{\mathsf p}(x)=\mathbf1_A(x)\mathbf{P}_x^{\mathsf p}(\widetilde H_A=\infty),\qquad
 \operatorname{cap}_{\mathsf p}(A)=\sum_xe_A^{\mathsf p}(x),\qquad
 W_{A,\mathsf p}^*=\{w^*:w(\mathbb Z)\cap A\ne\varnothing\}.
\]
The first-entrance measure $Q_A^{\mathsf p}$ on $W_{\mathsf p}$ gives
mass $e_A^{\mathsf p}(x)$ to $\{w_0=x\}$; given $w_0=x$, the forward
path has law $\mathbf{P}_x^{\mathsf p}$ and the reversed past has law
$\mathbf{P}_x^{\mathsf p}(\cdot\mid\widetilde H_A=\infty)$,
independently. The intensity measure $\nu_{\mathsf p}$ on
$W^*_{\mathsf p}$ is characterized by
\begin{equation}\label{eq:time-blocking-entrance}
 \mathbf1_{W_{A,\mathsf p}^*}\nu_{\mathsf p}=(\pi^*)_*Q_A^{\mathsf p}
 \qquad\text{for all finite }A,
\end{equation}
where $(\pi^*)_*Q_A^{\mathsf p}$ is the image of $Q_A^{\mathsf p}$
under $\pi^*$. Without decoration, $e_A,\operatorname{cap},\nu,W^*$
refer to $\mathsf p=R_1$.

Let $\mathbf{P}_x^{\mathsf p,\leftrightarrow}$ be the law of the
two-sided path made of two independent $\mathsf p$-walks from $x$,
one for positive and one for negative times, and let
$\mathbf{E}_x^{\mathsf p,\leftrightarrow}$ be its expectation. We
shall often use the following occupation identity, which says that
$\nu_{\mathsf p}$, seen from a typical visit to $x$, is the two-sided
walk from $x$: for measurable $F:W_{\mathsf p}\to[0,\infty]$,
\begin{equation}\label{eq:time-blocking-palm}
 \int\nu_{\mathsf p}(dw^*)\sum_{n\in\mathbb Z}
 \mathbf1_{\{w_n=x\}}F(\theta_nw)
 =\mathbf{E}_x^{\mathsf p,\leftrightarrow}[F].
\end{equation}
To see this, note that both arms are transient. Decomposing the
backward arm at its last visit to $x$, and reversing the finite
segment before it by symmetry of $\mathsf p$, gives
\[
 \mathbf E_x^{\mathsf p,\leftrightarrow}F
 =\sum_{n\ge0}\mathbf E_x^{\mathsf p,\leftrightarrow}
   [F;S_{-n}=x,\ S_{-m}\ne x\text{ for }m>n]
 =\int Q_{\{x\}}^{\mathsf p}(dw)
   \sum_{n\ge0}\mathbf1_{\{w_n=x\}}F(\theta_nw),
\]
which is \eqref{eq:time-blocking-palm}. Restricting to paths whose
past avoids $A$ recovers \eqref{eq:time-blocking-entrance}.

Level-$u$ interlacements on $\Lambda_s$ are
$\omega_{s,u}\sim\operatorname{PRM}(u\nu_{R_s})$. %; an atom of this
%Poisson process is one trajectory occurrence. 
In the proof we work with
lazy trajectories. Let $\operatorname{erase}_*$ delete holding steps.
The first-entrance characterization gives
\begin{equation}\label{eq:lazy-representation}
 e_A^{Q_s}=\tfrac12e_A^{R_s},\qquad
 \operatorname{erase}_*\nu_{Q_s}=\tfrac12\nu_{R_s},\qquad
 \operatorname{erase}_*\operatorname{PRM}(2u\nu_{Q_s})
 =\operatorname{PRM}(u\nu_{R_s}).
\end{equation}
Indeed, escaping from $A$ requires a first step that is not a hold,
and erasing the holds turns the forward arm into a simple walk and
the backward arm into a simple walk conditioned to avoid $A$. The lazy
and simple representations have the same traversed graph and hence
the same chemical distances. We also use
\begin{equation}\label{eq:lazy-potential-identities}
 G_{\mathcal D}^{Q}=2G_{\mathcal D}^{R_1},\qquad
 \sum_{n\ge0}Q^n(x,y)=2g(x,y),\qquad
 \mathbf{P}_x(H_A<\infty)=\sum_{y\in A}g(x,y)e_A(y);
\end{equation}
the last identity holds because erasing holds does not change hitting
events. Finally, the capacity has the variational characterization
(see, e.g., \cite[Chapter~2]{Lawler91})
\begin{equation}\label{eq:capacity-variational}
 \operatorname{cap}(A)=\sup_{\substack{\mu\ge0,\ \mu\ne0\\
                                  \mathrm{supp}\mu\subset A}}
 \frac{\mu(A)^2}{\sum_{x,y}\mu(x)g(x,y)\mu(y)}.
\end{equation}

\subsection{Chemical distance along a walk}
%\subgoal Define the chemical speed $a$ of a walk on its own trace;
%Proposition~\ref{prop:poly-prefix-tail} gives a quantitative version.

For a path $w$ and integers $i \leq j$, the \emph{chronological interval} of $w$ from $i$ to $j$ is the segment $(w_i,w_{i+1},\ldots,w_j)$, consisting of the $j - i$ steps from $w_i$ to $w_j$ (read in either direction). 
We write $\mathcal H_w[i,j]$ for the graph traced by this interval: its vertex set is $w[i,j]$ and its edge set is the set of edges traversed by the interval. 

For a random walk $S$, we write
$D_n=d_{\mathcal H_S[0,n]}(S_0,S_n)$ for the chemical distance between its endpoints in its own trace.  
The cut-time argument of~\cite[Lemmas~2.1--2.2]{Croydon} 
shows that, for a simple random walk in $d \geq 5$, $D_n/n$ converges $\mathbf P_0^{R_1}$-almost surely to a deterministic positive constant. By the law of large numbers, the lazy random walk makes $n/2+o(n)$
non-holding steps by time $n$. Hence there is a deterministic constant $a$,
which we call the \emph{chemical speed}, such that for the lazy random walk
\begin{equation}\label{eq:lazy-chemical-speed}
 \lim_{n\to\infty}\frac{D_n}{n} = a \in(0,1/2]
 \quad \mathbf{P}_0\text{-a.s.}
\end{equation}
The constant $a$ plays a central role in the proof of Theorem~\ref{thm:main-transport} and throughout this manuscript, appearing in the lower bound for chemical distances on the source lattice $\Lambda_1$ and in the upper bound for chemical distances on the target lattice $\Lambda_2$.
%the corresponding constant for simple random walk is $2a$.

%\subsection{Where we use \texorpdfstring{$d\ge5$}{d>=5}}
%\xinyi{MAYBE WE SHOULD DELETE? IF SO, ONE SHOULD ALSO DELETE REFERENCES ERDOSTAYLOR. ANOTHER OPTION IS TO SIMPLIFY IT AND PUT IT TO A REMARK TALKING ABOUT DIMENSION 3 AND 4}\eviatar{Anyways should not be here but after theorems are stated},
%The assumption $d\ge5$ enters in three ways. First, a walk has a
%positive density of cut times \cite{ErdosTaylor},
%\cite[Chapter~3]{Lawler91}, which gives the positive
%chemical speed and its quantitative estimates
%(Proposition~\ref{prop:poly-prefix-tail}). Second,
%$\sum_xg(0,x)^2<\infty$ \cite[Chapter~4]{LL}, which controls repeated
%intersections between walks. Third, for $L=\lceil u^{-\vartheta}\rceil$
%the window $2/d<\vartheta<1/2$ is nonempty. It allows both
%$u^2L^d\to\infty$, used for concentration of occupation times, and
%$uL^{2+\delta_0}\to0$ for some $\delta_0>0$, which makes atypical
%excursions sparse.
\section{Outline of the proof}
\label{sec:construction-idea}
Fix $O\in O(d)$ and $z\in\mathbb Z^d$. The lattices
$\Lambda_1=\mathbb Z^d$ and $\Lambda_2=O\mathbb Z^d$ lie in the same
physical space. The endpoints $0,z$ stay fixed. Given a source geodesic
$\gamma$ from $[0]_{1,u}$ to $[z]_{1,u}$, of length $D$, we want a
target path from $[0]_{2,u}$ to $[z]_{2,u}$ of expected length at most
$(1+o(1))\mathbb ED+c(u)$.

The coupling is constructed before the geodesic is chosen. First we
match positions sampled along the trajectories. Between successive
samples there is still a random walk bridge to fill. We couple these
bridges so that a switch from one source trajectory to another can
usually be made on the target. We then follow the pieces of $\gamma$
in order and join the gaps by paths in the target interlacement.
Figure~\ref{fig:spatial-coupling-and-transport} shows the resulting
path; Table~\ref{tab:scales} gives the parameters.

\subsection{Step 1: coupling the time skeletons}
\label{sec:outline-step1}
We first match positions, leaving the paths between them free. On
$\Lambda_s$ use the lazy walk with kernel $Q_s$: its interlacement at
intensity $2u$ traverses the level-$u$ graph by
\eqref{eq:lazy-representation}. For each doubly infinite trajectory
$w$, take an independent uniform offset $h\in\{0,\ldots,K-1\}$ and retain its position every $K$ steps:
$v_j=w_{h+jK}$, $j\in\mathbb Z$. Proposition~\ref{prop:exact-time-blocking}
gives
\begin{equation}\label{eq:idea-skeleton-laws}
 \operatorname{PRM}(2u\nu_{Q_s})
 \longmapsto \operatorname{PRM}((2u/K)\nu_{Q_s^K}),\qquad
 \mathcal L(\text{fillings}\mid\text{skeletons})
 =\bigotimes_{v}\;\bigotimes_{j\in\mathbb Z}
      \mathbf P_{v_j,v_{j+1}}^{Q_s,K}.
\end{equation}
Here $v$ runs over skeleton trajectory occurrences. Even if a pair
of vertices recurs, each passage has its own bridge.

To construct the two skeletons jointly we start with finite sampled
walks, called \emph{seeds}. Use the common Poisson construction of
Section~\ref{sec:ordinary-word-coupling} to pair seed occurrences at
roots $x,y$ with $|x-y|\le\sqrt d$.
Give each pair the same geometric number $M$ of
sampled vertices, of mean $p^{-1}=u^{-2}$. Given $M=m$, couple
the two lazy walks for $(m-1)K$ steps to the \emph{same} Gaussian
walk in physical space; its increment covariance $I_d/(2d)$ is
unchanged by $O$. Keep the samples $v_i,\widetilde v_i$ at times
$iK$ and discard the auxiliary walk interiors. For every $t>0$ there is $c_t=c(d,t)<\infty$ such that
\[
 \mathbb P\!\left(\max_{0\le i<m}|v_i-\widetilde v_i|>
 c_t\log(Km+2)\,\middle|\,M=m\right)\le c_tK^{-t}
\]
by \eqref{eq:paired-word-bound}. One approximation controls all
samples of a seed at once.

\begin{figure}[!htbp]
\centering
\begin{tikzpicture}[x=.89cm,y=.83cm,font=\small,line cap=round,
 target/.style={blue!65!black},link/.style={densely dashed,thick},
 paired/.style={black!50,thin,densely dotted}]
 \node[anchor=west] at (0,2.6) {(a) One paired seed};
 \draw[orange!70!black,dashed] (.15,.8)--(1.15,1.55)--(2.25,.95)--(3.35,1.65);
 \node[anchor=west,text=orange!70!black] at (3.45,1.65) {$B$};
 \foreach \x/\y/\xx/\yy in {.15/.65/.25/.93,1.1/1.4/1.27/1.69,
                            2.22/.78/2.33/1.07,3.29/1.5/3.41/1.8}{
   \draw[paired] (\x,\y)--(\xx,\yy);
   \fill (\x,\y) circle (2pt);
   \draw[target,fill=white,thick] (\xx-.055,\yy-.06) rectangle
       (\xx+.055,\yy+.06);}
 \node[anchor=west] at (0,.12) {$\bullet$ source sample};
 \node[anchor=west,text=blue!65!black] at (0,-.43) {$\square$ target sample};
 \begin{scope}[shift={(5.05,0)}]
  \node[anchor=west] at (-.55,2.6) {(b) Order along two limiting trajectories};
  \foreach \y/\lat in {1.55/1,.25/2}
     \node[anchor=east] at (-.02,\y) {$\Lambda_{\lat}$};
  \draw[very thick] (.15,1.55)--(1.45,1.55);
  \draw[link] (1.45,1.55)--(1.95,1.55);
  \draw[very thick] (1.95,1.55)--(3.25,1.55);
  \draw[paired] (.8,1.45)--(.8,.35);
  \draw[paired] (2.6,1.45)--(4.6,.35);
  \draw[target,very thick] (.15,.25)--(1.45,.25);
  \draw[target,link] (1.45,.25)--(1.95,.25);
  \draw[black!55,very thick] (1.95,.25)--(3.25,.25);
  \draw[target,link] (3.25,.25)--(3.95,.25);
  \draw[target,very thick] (3.95,.25)--(5.25,.25);
  \foreach \x/\lab in {.8/1,2.6/2}
    \node[above=2pt] at (\x,1.55) {seed $\lab$};
  \foreach \x/\lab in {.8/{seed $1$},2.6/{fresh chain},4.6/{seed $2$}}
    \node[below=2pt] at (\x,.25) {\lab};
 \end{scope}
\end{tikzpicture}
\caption{Left: both walks are compared to the same Gaussian path $B$;
only their samples are retained. Right: dashed segments are links,
and dotted lines identify copies of the same seed. Joining preserves
the order \emph{within} a retained seed.}
\label{fig:idea-skeleton-pieces}
\end{figure}
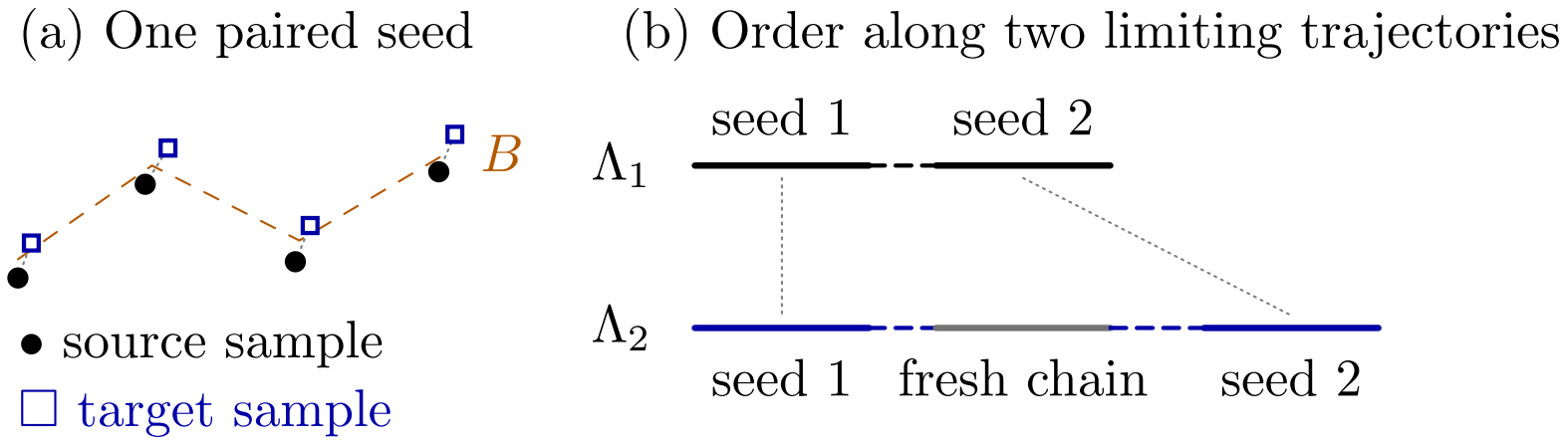

Now join the seeds on each lattice separately. At round $j$, a chain
ending at $x$ is joined to a second chain rooted at $y$ by a
$Q_s^K$-bridge of $L_j+1$ steps, called a \emph{link}. To select $y$, represent the second roots by Poisson
marks below a fixed height and extend the marks above that height.
If the selected mark is below the threshold, take its chain; if it is
above, sample a fresh chain of the same generation from $y$. Unused
second chains are discarded. The rule gives $y$ the law
$Q_s^{K(L_j+1)}(x,\cdot)$ and preserves the Poisson walk law
(Section~\ref{sec:priority-sewing}). The limit on each
lattice has the skeleton law in \eqref{eq:idea-skeleton-laws}
(Proposition~\ref{prop:joining-limit}). An original seed retained
on both sides still pairs its samples, even if its neighbours differ
(Figure~\ref{fig:idea-skeleton-pieces}). Only now do we fill in the
$K$-step bridges.

\subsection{Step 2: coupling the intersections of bridges}
\label{sec:outline-step2}
Close skeleton vertices do not suffice to transfer a switch: the
geodesic may leave one trajectory for another \emph{between} sampling
times. Group the paired bridge occurrences whose source starting
vertices lie in the same cell of a randomly shifted grid of mesh
$H/(10\sqrt d)$, with $H$ much larger than a typical bridge displacement. These families are fixed before observing the bridge
interiors. In each family, label a source bridge and its target
partner by the same index $i$.

For a filling $X^s$ on lattice $\Lambda_s$, join distinct labels
$i,j$ when
$X_i^s[\ell,K-\ell]\cap X_j^s[\ell,K-\ell]\ne\varnothing$.
Write $\mathcal R_s(X^s)$ for the label sets of the nontrivial
components. Here $\ell$ steps are trimmed at each end: near a pinned vertex,
intersection probabilities can depend on exact lattice coincidences. The full
bridges remain available for traversal. At a visit chosen from the
source trajectories alone, the uniform time offset gives probability
at most $2\ell/K$ of lying in a trimmed end.

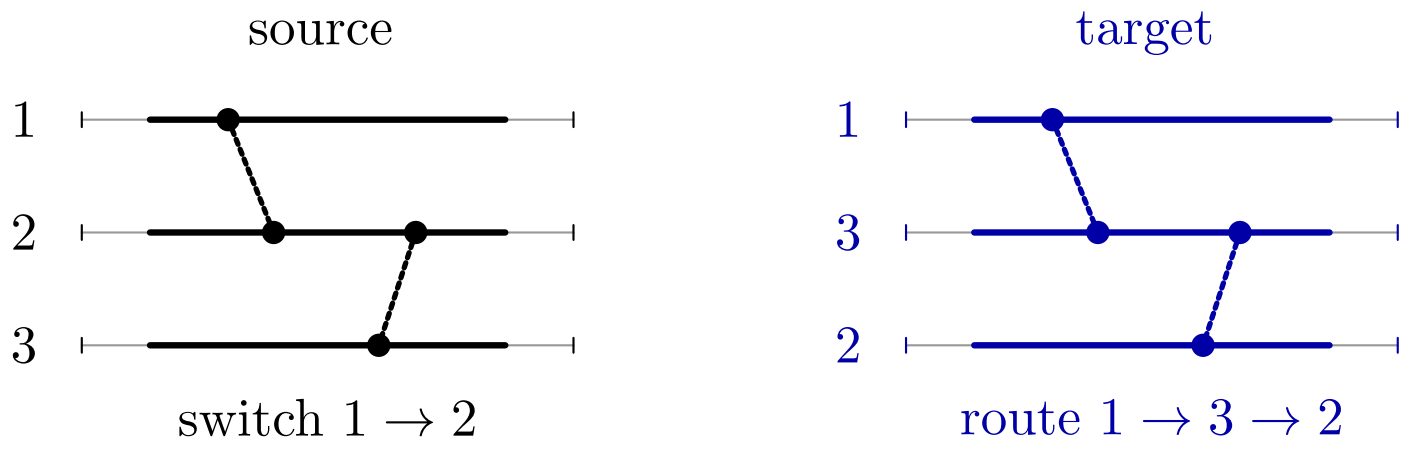
\begin{figure}[!htbp]
\centering
\begin{tikzpicture}[x=.94cm,y=.82cm,font=\small,line cap=round,
  time line/.style={black!40,thin},middle/.style={very thick},
  contact/.style={densely dotted,line width=1pt},
  hit/.style={circle,fill,inner sep=1.55pt}]
 \foreach \dx/\side/\shade/\second/\third in
  {0/source/black/2/3,5.8/target/blue!65!black/3/2}{
  \begin{scope}[shift={(\dx,0)},color=\shade]
   \node at (1.85,2.6) {\side};
   \foreach \y/\i in {1.9/1,.99/\second,.08/\third}{
    \node[anchor=east] at (0,\y) {$\i$};
    \draw[time line] (.17,\y)--(3.63,\y);
    \draw[middle] (.65,\y)--(3.15,\y);
    \foreach \x in {.17,3.63}{\draw[thin] (\x,\y-.06)--(\x,\y+.06);}
   }
   \draw[contact] (1.2,1.9)--(1.52,.99);
   \draw[contact] (2.52,.99)--(2.26,.08);
   \foreach \x/\y in {1.2/1.9,1.52/.99,2.52/.99,2.26/.08}
      \node[hit] at (\x,\y) {};
  \end{scope}}
 \node at (1.9,-.5) {switch $1\to2$};
 \node[text=blue!65!black] at (7.7,-.5) {route $1\to3\to2$};
\end{tikzpicture}
\caption{Each horizontal line is one labelled bridge in its own time
coordinate. A dotted line identifies two visits to the same vertex
in the thick portions $[\ell,K-\ell]$. The two graphs have different
edges but the same component $\{1,2,3\}$; following its three target
bridges costs at most $3K$.}
\label{fig:idea-contact-components}
\end{figure}

It suffices to couple \emph{components}: if $1$ meets $2$ on the
source, a target route $1\to3\to2$ is enough
(Figure~\ref{fig:idea-contact-components}). Why should components have
nearly the same law? For a bounded connected group of bridges the
short walks near an intersection contribute the same factor on both
lattices, while the long pieces between intersections have Gaussian
transition probabilities to leading order
(Theorem~\ref{thm:finite-component-rotation}). After also excluding
intersections between different groups, the product bridge laws give
\[
  \pi_2(\mathfrak r)\ge(1-\theta_u)\pi_1(\mathfrak r),
  \qquad \theta_u\le cu^{\eta_c},
\]
for some $\eta_c>0$ and every admissible partition $\mathfrak r$ in a regular family.
Here $\pi_s$ is the law of $\mathcal R_s(X^s)$; regularity bounds the
family size, bridge displacements and distances between paired endpoints (Section~\ref{sec:global-coupling}),
and admissibility in such a family means that at most $m_0$ labels
belong to nontrivial components.

Given the source partition $\mathfrak r$, accept it on the target
with probability $\min\{1,\pi_2(\mathfrak r)/\pi_1(\mathfrak r)\}$;
on rejection use the residual target law
(Theorem~\ref{thm:partition-source-coupling}). Then sample the target
bridges given their partition. For an admissible source filling,
rejection has conditional probability at most $\theta_u$. On acceptance
the chemical length is controlled as well: if $D_K^i$ is the distance
in target bridge $i$ between its endpoints, and $a$ is the chemical
speed per lazy step in \eqref{eq:lazy-chemical-speed}, then for some $\eta_m>0$
\[
 \mathbb E\big[(D_K^i-aK)_+\mathbf1_{\{\mathrm{acceptance}\}}\mid X^1\big]
 \le cK^{1-\eta_m}
 \qquad\text{(Corollary~\ref{cor:selected-bridge-costs}).}
\]
Given both joining histories and the grid, couple regular families
independently, and fill the remaining bridges independently. Each
lattice retains the marginal in \eqref{eq:idea-skeleton-laws}. The
conditional estimates apply even to bridges selected after observing
the entire source.

\subsection{Step 3: covering the source geodesic by trajectory intervals}
\label{sec:outline-step3}
An edge of $\gamma$ lies on a source trajectory, but consecutive
edges of $\gamma$ need not be consecutive steps of any trajectory.
We replace $\gamma$ by a concatenation of trajectory intervals with
the same endpoints, using only the source trajectories. An interval
may be traversed backward.

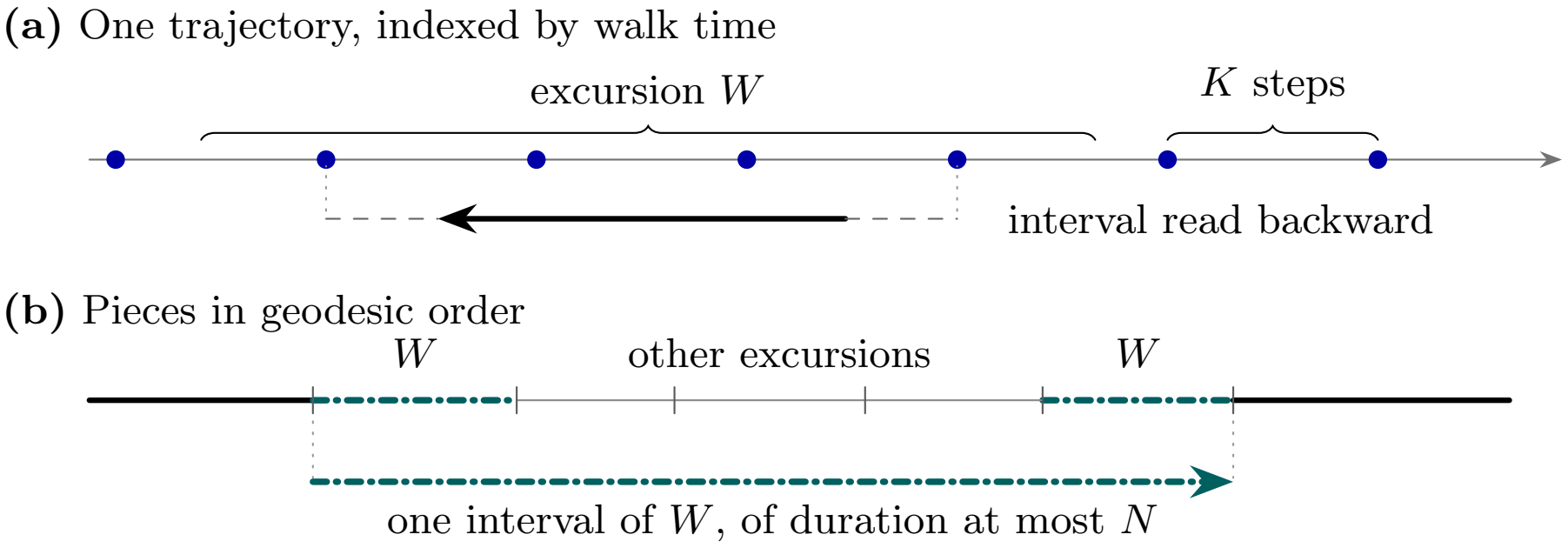
\begin{figure}[!htbp]
\centering
\begin{tikzpicture}[x=1cm,y=1cm,font=\footnotesize,line cap=round,
  >=Stealth,keep/.style={black,line width=1.2pt},
  bad/.style={teal!75!black,dash dot,line width=1.4pt}]
  \node[anchor=west] at (0,3.45)
    {\textbf{(a)} One trajectory, indexed by walk time};
  \draw[black!55,->] (.8,2.45)--(12,2.45);
  \foreach \x in {1,2.6,4.2,5.8,7.4,9,10.6}
    \fill[blue!65!black] (\x,2.45) circle (2pt);
  \draw[decorate,decoration={brace,amplitude=3pt}]
    (1.65,2.6)--(8.45,2.6) node[midway,above=4pt]{excursion $W$};
  \draw[decorate,decoration={brace,amplitude=3pt}]
    (9,2.6)--(10.6,2.6) node[midway,above=4pt]{$K$ steps};
  \draw[keep,<-] (3.45,2.0)--(6.55,2.0);
  \draw[black!60,dashed] (2.6,2.0)--(3.45,2.0)
                          (6.55,2.0)--(7.4,2.0);
  \draw[black!40,dotted] (2.6,2.06)--(2.6,2.40)
                          (7.4,2.06)--(7.4,2.40);
  \node[anchor=west] at (7.65,2.00) {interval read backward};
  \node[anchor=west] at (0,1.28)
    {\textbf{(b)} Pieces in geodesic order};
  \draw[keep] (.8,.62)--(2.5,.62) (9.5,.62)--(11.6,.62);
  \draw[bad] (2.5,.62)--(4.05,.62) (8.05,.62)--(9.5,.62);
  \draw[black!45] (4.05,.62)--(8.05,.62);
  \foreach \x in {2.5,4.05,5.25,6.7,8.05,9.5}
    \draw[black!65] (\x,.52)--(\x,.72);
  \node[above=1pt] at (3.28,.7) {$W$};
  \node[above=1pt] at (6.05,.7) {other excursions};
  \node[above=1pt] at (8.78,.7) {$W$};
  \draw[black!40,dotted] (2.5,.46)--(2.5,.03) (9.5,.46)--(9.5,.03);
  \draw[bad,->] (2.5,0)--(9.5,0);
  \node[below=1pt] at (6,0) {one interval of $W$, of duration at most $N$};
\end{tikzpicture}
\caption{Dots in (a) are skeleton times. The dashed extensions round
the interval outward to complete bridges. In (b), the two dash-dotted pieces
are carried by the same bad excursion. The replacement skips the
intervening pieces without introducing a new cut.}
\label{fig:idea-transport}
\end{figure}

At the source scale $L$, an \emph{excursion} $W$ runs from an entrance
into $B(x_z,L)$ to the next exit from $B(x_z,m_{\mathrm b}L)$ around the same box centre $x_z$.
Thus excursions cut trajectories at spatial boundaries; bridges cut
the same trajectories at sampling times (Figure~\ref{fig:idea-transport}).
Call $W$ \emph{good} if, whenever a path of $d'$ edges in its traversed
trace inside $B(x_z,L/2)$ joins $W_i$ to $W_j$,
\begin{equation}\label{eq:idea-good-excursion}
 a|j-i|\le d'+cL^{2-\gamma_0}.
\end{equation}
Otherwise $W$ is \emph{bad}. Here $\gamma_0>0$ is from
Lemma~\ref{lem:conditional-core-lower}; it suffices to test the full
excursion trace, since an earlier trace contains fewer edges.

Cut $\gamma$ into blocks of $q_L\asymp LL_f/\log L$ edges, where $L_f$ is the finer source scale.
A box is
\emph{exceptional} if its core can be crossed in fewer than $2q_L$ edges, if it has too many changes
of excursion along a simple path in its core, too many excursions,
or an excursion longer than $N=\lceil c_{\mathrm{dur}}L^2\log L\rceil$.
A block starting in such a box is split into single edges. Every other
block stays in its starting core: leaving would give a crossing in at
most $q_L$ edges. Assign each edge to an excursion that traverses it
and split the block whenever this excursion changes.

Read the resulting pieces in order. For a good excursion, take the
interval between its first visits to the two endpoints of the piece.
For a bad excursion $W$, go instead from the start of its first
remaining piece to the end of its last remaining piece, following
$W$; then resume after that piece. Thus each bad occurrence is used at
most once. If $r$ intervals remain, $T_G$ is the duration of good
intervals and exceptional single edges, and $T_B$ that of the bad
replacements, then
\begin{equation}\label{eq:idea-duration-accounting}
 aT_G\le D+crL^{2-\gamma_0},\qquad T_B\le N\,N_{\mathrm{bad}},
\end{equation}
where $N_{\mathrm{bad}}$ counts distinct bad occurrences used. The first
bound sums \eqref{eq:idea-good-excursion} over disjoint pieces of
$\gamma$ and uses $a\le1$ for single edges. Crossing estimates bound
$r$; conditional excursion estimates bound $N_{\mathrm{bad}}$ along
every possible geodesic. This gives the bounds of
Theorem~\ref{thm:source-chronological-cover}: for deterministic
$\chi_u,\xi_u$ and an integrable remainder $Z_u$, simultaneously over
the source geodesics,
\begin{equation}\label{eq:outline-cover}
 r\le\chi_u D+Z_u,\qquad
 aT_G\le(1+\xi_u)D+Z_u,\qquad T_B\le\xi_u D+Z_u,
 \qquad K\chi_u\to0,\quad \xi_u\to0 .
\end{equation}

\subsection{Why the source and repair scales differ}
\label{sec:scales}
On the source side we need to rule out shortcuts along the geodesic.
Fix a sufficiently small $\delta_0>0$.
In an $L$-box with at most $cuL^{d-2}$ excursions, each excursion
has conditional probability at most $cL^{4-d+\delta_0}$ of being
bad, conditional on the excursion data $\mathcal S$ of
Proposition~\ref{prop:port-global-product} (exteriors and entrance--exit data
for boxes with disjoint buffers). Thus the
conditional expected number of bad excursions is bounded by
$cuL^{2+\delta_0}=o(1)$. The number of entering trajectories itself
need not be small. On the target side we need to \emph{find} a
connection: we take $R$ so that $uR^2$ grows as a power of $R$.
With high probability any two occupied vertices in the core of an
$R$-box can then be joined at cost $cR^2$
(Section~\ref{sec:spatial-estimates}).

\begin{table}[!htbp]
\centering\small
\begin{tabular}{@{}lll@{}}
\toprule
Parameter & Choice & Role\\
\midrule
$K$ & $\lceil u^{-b}\rceil$, $b=3/(d-1)$ & lazy steps between samples\\
$p$ & $u^2$ & stopping probability of a seed\\
$L_j$ & $\lceil L_0 2^{\beta j}\rceil$, $L_0=\lceil u^{-1}\rceil$
 & $L_j+1$ skeleton steps per link\\
$R_0$ & $K^{1/2+\sigma/2}$ & bound on a typical bridge displacement\\
$H$ & $K^{1/2+\sigma}$ & spatial scale of a bridge family\\
$\ell$ & $\lfloor K^{1-\sigma}\rfloor$ & time trimmed at each end for contacts\\
$k$ & $\lfloor K^{1-8\sigma}\rfloor$ & separation of marked intersection times\\
$n_{\mathrm c}$ & $\lfloor K^{1/8}\rfloor$ & time window around a marked contact\\
$L_f,\ L$ & $\lceil u^{-(\vartheta-\upsilon)}\rceil,\ \lceil u^{-\vartheta}\rceil$
 & fine and coarse source box radii\\
$R$ & $\lceil u^{-1/2-\zeta}\rceil$ & first radius tried for a repair\\
$m_{\mathrm b}$ & fixed, $\ge4$ & outer excursion radius is $m_{\mathrm b}L$\\
$m_0$ & fixed integer, $\ge2$ & cutoff on labels in nontrivial components\\
\bottomrule
\end{tabular}
\caption{Time is measured in lazy steps unless skeleton steps are
specified. Here $\sigma=10^{-3}$, $2/d<\beta<1$,
$2/d<\vartheta-\upsilon<\vartheta<1/2$ and $\zeta>0$.
Section~\ref{sec:global-parameters} fixes the exponents.}
\label{tab:scales}
\end{table}
The spatial and temporal scales, respectively, satisfy
\begin{equation}\label{eq:global-contact-masses}
 R_0\ll H\ll L_f\ll L\ll u^{-1/2}\ll R,\qquad
 n_{\mathrm c}\ll k\ll\ell\ll K .
\end{equation}
In particular, a typical bridge is small compared with a family cell,
and a source interval is contained in a ball small compared with a
repair core.

\subsection{Step 4: following the cover on the target}
\label{sec:outline-step4}
Read the source intervals in geodesic order. Keep an interval if it
lies in a seed with a surviving target partner and avoids the spatial
exceptions of Section~\ref{sec:global-exceptions}. Round it outwards
to the nearest sampling times. This adds at most $2K$ steps and stays
within the seed, since seed boundaries are sampling times. The
corresponding target bridges concatenate in the required order.

Consider two retained intervals with a common source endpoint. If
their incident bridge occurrences coincide, the one target bridge
joins the rounded ends. If they are distinct and meet at middle
times in one accepted family, their labels lie in the same target
component. A chain of at most $m_0$ bridges in that component joins
the rounded ends at cost at most $m_0K$.

For a missing interval or failed junction, a \emph{repair} is a path
of edges already traversed in the target interlacement. At a failed
junction it joins the two rounded ends. Across a missing interval it
joins the adjacent retained ends, using the nearest occupied target
vertex to a source endpoint when the neighbouring interval is also
missing. Consecutive repairs therefore meet. At the two ends we attach
the path to $[0]_{2,u}$ and $[z]_{2,u}$. Each rounded end is a paired skeleton vertex within
$2R_0+c\log(1/u)$ of the source endpoint, and a source interval has
diameter $O(L)=o(R)$. These two facts locate the repair, even if
the target bridges wander between samples (Figure~\ref{fig:spatial-coupling-and-transport}).

Why are the repairs affordable? For a visit chosen from the source
trajectories, the probability of a trimmed end is $O(\ell/K)$; for
two typical bridge starts near that visit, the random grid shift
separates their cells with probability $O(R_0/H)$. These estimates
are applied before restricting to retained intervals. For a regular
family with admissible source partition, the conditional rejection
probability is at most $\theta_u$. Missing intervals due to links
or lost seeds are counted in Section~\ref{sec:forward-losses}.
If a connection fails at radius $R$, try $2R,4R,\ldots$.
Corollary~\ref{cor:connector-cost-envelope} bounds the total cost
simultaneously over the boxes and endpoints the path can select.
The choice of scales makes an $R^2$ charge negligible: with $\chi_u$
from \eqref{eq:outline-cover} and $u^{\eta_s}$ the bound on losses at
joining outside spatial exceptions,
\[
 R^2\,p/K=o(1),\qquad
 R^2\chi_u\bigl(pL_0+u^{\eta_s}+\ell/K+R_0/H+\theta_u\bigr)=o(1).
\]
The first factor pays for links met per unit duration and the second
for losses per interval. The spatial exceptions are bounded
simultaneously along every source path. Thus the total cost
$\mathcal C_{\mathrm{rep}}$ of repairs and endpoint attachments
satisfies $\mathbb E\mathcal C_{\mathrm{rep}}\le o(1)\mathbb ED+c(u)$
by \eqref{eq:global-repair-cost}.

\subsection{Comparing the two lengths}
\label{sec:outline-spine}
Write $\mathcal C_G$ for the length used to traverse the rounded,
retained target bridges from the good part of the source cover,
counting repeated uses. There are at most $T_G/K+2r$ such bridge
occurrences. On acceptance use a shortest path in the bridge trace;
on rejection its full walk costs at most $K$. The conditional bridge
estimate of Section~\ref{sec:outline-step2} therefore gives
\[
 \mathbb E\mathcal C_G
 \le (a+cK^{-\eta_m}+\theta_u)\,\mathbb E(T_G+2Kr).
\]
The retained bad intervals cost at most $T_B+2Kr$ in all;
successful junctions cost at most $m_0Kr$. By
\eqref{eq:outline-cover}, $K\mathbb Er=o(1)\mathbb ED+c(u)$.
Adding the repairs gives
\begin{equation}\label{eq:proof-spine}
 \begin{aligned}
 \mathbb E|\widetilde\gamma|
 &\le \mathbb E\mathcal C_G+\mathbb ET_B+cK\mathbb Er+
       \mathbb E\mathcal C_{\mathrm{rep}}\\
 &\le a\mathbb ET_G+o(1)\mathbb ED+c(u)
 \le (1+o(1))\mathbb ED+c(u).
 \end{aligned}
\end{equation}
The leading coefficient is one because the speed $a$ in the source
bound for $T_G$ is the same as in the target bridge bound. The error
is uniform in $z$ and $O$. At fixed $u$, division by the displacement
and passage to the directional limit remove $c(u)$. Comparison in
both directions then gives the normalized Euclidean norm as
$u\downarrow0$ (Corollary~\ref{cor:polynomial-isotropy}).

\begin{figure}[!htbp]
\centering
\begin{tikzpicture}[x=1cm,y=1cm,font=\footnotesize,>=Stealth,
  entry/.style={align=center,text width=3.65cm,inner sep=4pt,
                rounded corners=2pt,draw=black!40},
  arr/.style={->,semithick,draw=black!65}]
\node[entry] (src) at (-4.35,0)
  {Core crossings\\and excursion lengths\\[-1pt]$\Downarrow$\\
   ordered cover: $r,T_G,T_B$};
\node[entry] (cpl) at (0,0)
  {Paired samples\\and bridge contacts\\[-1pt]$\Downarrow$\\
   switches and target lengths};
\node[entry] (rep) at (4.35,0)
  {Target connections\\in repair boxes\\[-1pt]$\Downarrow$\\
   cost of missing intervals\\and failed switches};
\node[align=center,inner sep=3pt] (end) at (0,-1.65)
  {$\mathbb E|\widetilde\gamma|\le(1+o(1))\mathbb ED+c(u)$};
\draw[arr] (src.south)--(end.west);
\draw[arr] (cpl.south)--(end.north);
\draw[arr] (rep.south)--(end.east);
\end{tikzpicture}
\caption{The source cover is Theorem~\ref{thm:source-chronological-cover}.
Sections~\ref{sec:skeleton-coupling} and~\ref{sec:contact-partitions}
give the paired pieces and their costs; Corollary~\ref{cor:connector-cost-envelope}
bounds repairs. Section~\ref{sec:global-transport} combines the three estimates.}
\label{fig:proof-tree}
\end{figure}
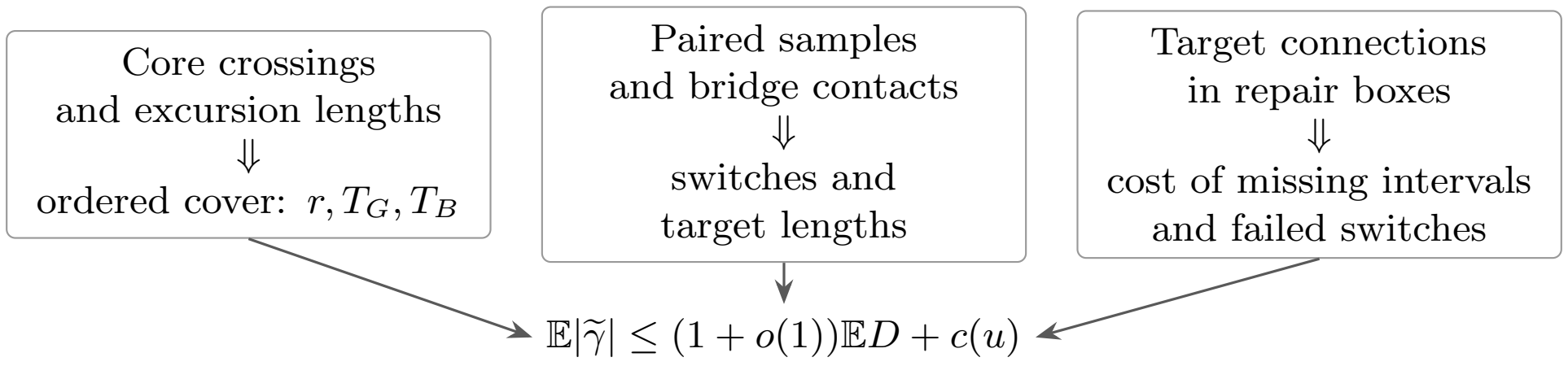

\begin{figure}
\centering
\resizebox{\linewidth}{!}{%
\begin{tikzpicture}[
  x=.25cm,y=.25cm,>=latex,line cap=round,line join=round,
  font=\small,
  source trace/.style={draw=black!25,line width=1pt},
  target trace/.style={draw=spBlue!30,line width=1.1pt},
  source route/.style={draw=black,line width=1.25pt},
  target route/.style={draw=spBlue,line width=1.7pt},
  repair/.style={draw=spRed,line width=1.9pt,dash pattern=on 3pt off 1.3pt},
  detour/.style={draw=spPurple,line width=1.9pt},
  source sample/.style={circle,fill=black,inner sep=1.7pt},
  target sample/.style={rectangle,draw=spBlue,fill=white,inner sep=1.8pt,line width=.8pt},
  source contact/.style={circle,fill=black,draw=white,inner sep=2.6pt,line width=.7pt},
  bad interval/.style={draw=teal!75!black,line width=1.35pt,
    dash pattern=on 3pt off 1pt on .65pt off 1pt},
  bad end/.style={draw=teal!75!black,fill=white,line width=.75pt},
  target contact/.style={circle,fill=spPurple,draw=white,inner sep=2.6pt,line width=.7pt},
  note/.style={fill=white,fill opacity=.94,text opacity=1,inner sep=3pt,align=center},
  tag/.style={fill=white,inner sep=1.2pt,font=\footnotesize},
  leader/.style={draw=black!55,line width=.55pt,->}
]

\begin{scope}
  \clip (0,0) rectangle (68,31);
  \draw[step=1,black!9,line width=.18pt] (0,0) grid (68,31);
  \begin{scope}[rotate=10]
    \draw[step=1,spBlue!11,line width=.18pt] (-8,-16) grid (76,35);
  \end{scope}
\end{scope}
\draw[black!20,line width=.5pt] (0,0) rectangle (68,31);

\draw[source trace] (5,6)--(5,10)--(3,10)--(3,13);
\draw[source trace] (26,10)--(26,13)--(28,13)--(28,15);
\draw[source trace] (33,12)--(35,12)--(35,14);
\draw[source trace] (33,10)--(33,12);
\draw[source trace] (34,9)--(38,9)--(38,15)--(42,15)--(42,18);
\draw[source trace] (54,17)--(54,14)--(56,14)--(56,17);
\draw[source trace] (60,21)--(60,24)--(63,24)--(63,26);

\draw[black!35,line width=5.8pt] (19,7)--(22,7)--(22,10)--(26,10);
\draw[spOchre!55,line width=6pt] (44,14)--(44,18)--(49,18);

\def\sourcegeodesic{%
  (1,3)--(2,3)--(4,3)--(4,6)--(8,6)--(8,7)--(13,7)--(13,9)--(17,9)
  --(17,7)--(22,7)--(22,10)--(29,10)--(29,12)--(33,12)
  --(33,16)--(37,16)--(37,14)--(44,14)--(44,18)--(52,18)
  --(52,17)--(56,17)--(56,21)--(64,21)--(65,21)}
\draw[white,line width=3.2pt] \sourcegeodesic;
\draw[source route] \sourcegeodesic;
% The chronological interval is in the source trace. Only its ends
% must be on the geodesic; neither need be a sampling time.
\draw[white,line width=2.5pt] (9,7)--(9,4)--(12,4)--(12,7);
\draw[bad interval] (9,7)--(9,4)--(12,4)--(12,7);
\foreach \x in {9,12}{
  \draw[bad end] (\x,7.35)--(\x+.35,7)--(\x,6.65)--(\x-.35,7)--cycle;
}
\node[tag,text=teal!75!black] (bad-tag) at (11.3,2.4) {in $T_B$};
\draw[leader,teal!75!black] (bad-tag.north)--(10.5,4);

\begin{scope}[rotate=10]
  \draw[target trace] (12,7)--(12,10)--(14,10)--(14,7);
  \draw[target trace] (7,5)--(7,2)--(10,2)--(10,4);
  \draw[target trace] (28,7)--(27,7)--(27,10);
  \draw[target trace] (34,5)--(35,5)--(35,8);
  \draw[target trace] (37,4)--(38,4)--(38,7);
  \draw[spPurple!30,line width=1.1pt] (34,4)--(34,5);
  \draw[spPurple!30,line width=1.1pt] (38,7)--(38,11)--(42,11);
  \draw[target trace] (60,10)--(60,13)--(62,13)--(62,10);
  \draw[target trace] (64,10)--(64,7)--(67,7);

  \def\targetpath{%
    (2,3)--(3,3)--(5,3)--(5,5)--(7,5)--(7,6)--(9,6)--(9,4)--(12,4)--(12,7)--(16,7)
    --(16,4)--(19,4)--(19,5)--(20,5)--(20,2)--(24,2)--(24,5)--(28,5)--(28,7)
    --(31,7)--(31,5)--(34,5)--(34,9)--(37,9)--(37,7)--(38,7)
    --(46,7)--(46,4)--(50,4)--(50,9)--(54,9)--(54,6)--(57,6)--(57,8)
    --(58,8)--(58,10)--(66,10)--(67,10)}
  \draw[white,line width=3.5pt] \targetpath;

  \draw[target route]
    (3,3)--(5,3)--(5,5)--(7,5)--(7,6)--(9,6)--(9,4)--(12,4)--(12,7)--(16,7)
    --(16,4)--(19,4)--(19,5)--(20,5);
  \draw[target route] (28,5)--(28,7)--(31,7)--(31,5)--(34,5);
  \draw[target route] (38,7)--(45,7);
  \draw[target route] (51,9)--(54,9) (57,8)--(58,8)--(58,10)--(66,10);

  \draw[repair] (20,5)--(20,2)--(24,2)--(24,5)--(28,5);
  \draw[repair] (45,7)--(46,7)--(46,4)--(50,4)--(50,9)--(51,9);
  \draw[repair] (54,9)--(54,6)--(57,6)--(57,8);
  \node[target sample] at (54,9) {};
  \node[target sample] at (57,8) {};
  \coordinate (repair-switch) at (56,6);
  % Endpoint attachments use edges of the same target trace.
  \draw[repair] (2,3)--(3,3) (66,10)--(67,10);
  \coordinate (target-start) at (2,3);
  \coordinate (target-end) at (67,10);
  \draw[spBlue,line width=.7pt,fill=white]
    (2,3) circle (.28) (67,10) circle (.28);

  \draw[detour] (34,5)--(34,9)--(37,9)--(37,7)--(38,7);
  \node[target contact] at (34,5) {};
  \node[target contact] at (38,7) {};
  \coordinate (target-contact-one) at (34,5);
  \coordinate (target-contact-two) at (38,7);
  \coordinate (target-detour) at (36,9);
  \coordinate (repair-one) at (24,2);
  \coordinate (repair-two) at (49,4);
  \coordinate (skipped-loop) at (61,13);

  \foreach \x/\y/\name in {3/3/0,9/6/1,16/7/2,20/5/3,
      28/5/4,31/7/5,43/7/6,45/7/7,51/9/8,58/8/9,63/10/10,66/10/11}{
    \coordinate (tv\name) at (\x,\y);
    \node[target sample] at (tv\name) {};
  }
  \node[tag,text=spBlue,above=1pt] at (14,7) {$\widetilde I$};
  \node[tag,text=spBlue] at (30,4.0) {$1$};
  \node[tag,text=spPurple] at (35.8,10.8) {$3$};
  \node[tag,text=spBlue] at (42,6) {$2$};
  \node[tag,text=spBlue] at (60,8.7) {$\widetilde\gamma$};
\end{scope}

\coordinate (source-start) at (1,3);
\coordinate (source-end) at (65,21);
\draw[black,line width=.7pt,fill=white]
  (source-start) circle (.28) (source-end) circle (.28);

\foreach \x/\y/\name in {2/3/0,8/6/1,15/9/2,19/7/3,
    26/10/4,29/12/5,41/14/6,44/14/7,49/18/8,56/17/9,61/21/10,64/21/11}{
  \coordinate (sv\name) at (\x,\y);
  \draw[black!45,densely dotted,line width=.6pt] (sv\name)--(tv\name);
  \node[source sample] at (sv\name) {};
}
\foreach \x/\y in {22/7,22/10}
  \node[source sample] at (\x,\y) {};
\node[source contact] at (33,12) {};
\node[source contact] at (38,14) {};
\node[tag] at (31.0,13.2) {$1$};
\node[tag] at (35,16.9) {$2$};
\node[tag,text=black!55] at (41,16) {$3$};
\node[tag] at (53.6,19.2) {$\gamma$};

\node[tag] (source-start-tag) at (3,1.9) {$[0]_{1,u}$};
\draw[leader] (source-start-tag.north west)--(source-start);
\node[tag,text=spBlue] (target-start-tag) at (1.4,4.8) {$[0]_{2,u}$};
\draw[leader,spBlue] (target-start-tag.south)--(target-start);
\node[tag,below left=1pt] at (sv1) {$S_K$};
\node[tag,text=spBlue,above left=1pt] at (tv1) {$\widetilde S_K$};
\node[tag,above right=3pt] at (source-end) {$[z]_{1,u}$};
\node[tag,text=spBlue,below=4pt] at (target-end) {$[z]_{2,u}$};

\draw[decorate,decoration={brace,amplitude=4pt},black!50]
  (2,12.5)--(19,12.5);
\node[note] (word-note) at (10.5,16.2)
  {samples of a paired seed\\
   $S_{jK}\leftrightarrow\widetilde S_{jK}$};
\draw[leader] (word-note.south)--(10.5,13.1);
\draw[decorate,decoration={brace,mirror,amplitude=3pt},black!55]
  (2,.8)--(8,.8);
\node[below=3pt,font=\footnotesize,fill=white,inner sep=1pt] at (5,.8)
  {one $K$-step bridge};

\node[note] (connector-note) at (22.5,22)
  {joining link\\$L_j+1$ skeleton steps};
\draw[leader] (connector-note.south)--(22,9.0);
\node[note,text=spRed] (repair-one-note) at (23.5,1.4)
  {repair across the link};
\draw[leader,spRed] (repair-one-note.north)--(repair-one);

\node[note,text=spPurple] (contact-note) at (33.9,26.8)
  {component $\{1,2,3\}$\\
   $1\to2$ in the source\\$1\to3\to2$ in the target};
\draw[leader,spPurple] (contact-note.south)--(target-detour);

\node[note,text=spOchre!80!black] (lost-note) at (49.2,22.1)
  {source interval in a seed\\with no surviving partner};
\draw[leader,spOchre!80!black] (lost-note.south)--(46,18);
\node[note,text=spRed] (repair-two-note) at (51,7)
  {repair between retained ends};
\draw[leader,spRed] (repair-two-note.north)--(repair-two);

\node[note,text=spRed] (switch-note) at (61.3,11.4)
  {failed switch};
\draw[leader,spRed] (switch-note.north west)--(repair-switch);

\node[note,text=spBlue] (chemical-note) at (61.2,28)
  {a shortest path in the\\bridge trace skips this loop};
\draw[leader,spBlue] (chemical-note.south)--(skipped-loop);

\node[anchor=west,fill=white,inner sep=3pt] at (1,29.5)
  {$\Lambda_1=\mathbb Z^d$ and {\color{spBlue}$\Lambda_2=O\mathbb Z^d$} in physical space};

\draw[source route] (1,-3)--(4,-3);
\node[anchor=west] at (4.5,-3) {source geodesic};
\draw[target route] (21,-3)--(24,-3);
\node[anchor=west] at (24.5,-3) {transported pieces};
\draw[repair] (43,-3)--(46,-3);
\node[anchor=west] at (46.5,-3) {repairs in the target graph};
\node[align=center] at (34,-6.2)
  {$D=|\gamma|,\qquad
    \mathbb E|\widetilde\gamma|\le(1+\varepsilon_u)\mathbb E D+c(u),
    \qquad\varepsilon_u\longrightarrow0$.};
\end{tikzpicture}%
}
\caption{Summary of proof ideas}
\label{fig:spatial-coupling-and-transport}
\end{figure}
Figure~\ref{fig:spatial-coupling-and-transport} shows the source geodesic $\gamma$ and its transported path in
physical space. Dotted lines pair samples of surviving seeds.
Between the two diamonds, a chronological interval of a bad excursion
(dash-dotted) replaces part of $\gamma$. It contributes to $T_B$;
after rounding, the target follows $\widetilde I$. At the black contact,
the source switches from $1$ to $2$; the target uses bridge $3$
(purple). From left to right, the three interior red paths repair a
link, a seed without a surviving partner, and a failed switch.
These paths and the endpoint attachments use traversed target edges.
Pale grids represent the lattices; pale branches are unused traversed
edges. Crossings between lattices do not give connections.
Planar schematic for $d\ge5$, not to scale.

\FloatBarrier
\section{Coupling the trajectory skeletons}
\label{sec:skeleton-coupling}
Fix $O\in O(d)$ and let $\Lambda_1=\mathbb Z^d$ and
$\Lambda_2=O\mathbb Z^d$. The aim of this section is to couple the
trajectory skeletons of random interlacements on the original lattice $\Lambda_1$ and the rotated lattice $\Lambda_2$ sampled every $K=\lceil u^{-3/(d-1)}\rceil$
lazy steps respectively, pairing finite pieces with nearby sampled positions
while preserving the interlacement law on each lattice.
Proposition~\ref{prop:exact-time-blocking} identifies the skeleton
intensity and the conditional laws of the intervening bridges.
We first couple finite seeds through a common Gaussian walk
(Section~\ref{sec:ordinary-word-coupling}), and then join them
separately on the two lattices, retaining the identities of surviving
seeds. Lemma~\ref{lem:joining-round} preserves the Poisson law of
the finite chains at each joining round, and
Lemma~\ref{lem:height-fluctuations} controls the height fluctuations
that govern losses in this operation.
Proposition~\ref{prop:joining-limit} identifies the limiting
trajectories as interlacements and shows that, on each lattice,
their seed and link patterns are stationary and independent of
the trajectories.
These marks allow us to estimate losses even for intervals chosen
after observing all source paths:
Lemma~\ref{lem:gap-count} bounds losses caused by links, while
Lemma~\ref{lem:unpaired} separates missing-partner losses into a
conditionally controlled term and height exceptions estimated in
Section~\ref{sec:global-exceptions}.
Lemma~\ref{lem:exceptional-seeds} controls long or badly coupled
seeds.

\subsection{Sampling interlacement trajectories in time}
\label{sec:exact-time-blocking}
%Fix $O\in O(d)$ and let $\Lambda_1=\mathbb Z^d$ and
%$\Lambda_2=O\mathbb Z^d$. 
On $\Lambda_s$ the lazy interlacement at intensity $2u$ traverses
the level-$u$ graph by \eqref{eq:lazy-representation}. We first
identify the law of its sampled vertices and the law of the paths
between them.

\begin{proposition}[Time sampling]\label{prop:exact-time-blocking}
Independently for each trajectory $w$ of
$\operatorname{PRM}(2u\nu_{Q_s})$, choose a uniform
$r\in\{0,\ldots,K-1\}$. Its \emph{time skeleton} is the sequence
$(w_{r+jK})_{j\in\mathbb Z}$ modulo time shift. The skeletons have law
$\operatorname{PRM}(\lambda\nu_{Q_s^K})$, where $\lambda=2u/K$.
Conditional on them, the intervening paths have law
$\bigotimes_v\bigotimes_{j\in\mathbb Z}\mathbf P_{v_j,v_{j+1}}^{Q_s,K}$,
with one factor for each passage on each skeleton occurrence $v$.
\end{proposition}

\begin{proof}
Translate each trajectory by its chosen offset so that time zero is
a sampling time. Write $\bar w$ for its class modulo shifts by $K\mathbb Z$:
changing the original representative merely permutes the $K$ possible
offsets. Write $\bar\nu$ for the resulting measure when the original
intensity is $\nu_{Q_s}$. For every $x\in\Lambda_s$ and measurable
$F\ge0$ on two-sided paths, $n=r+Kj$ and the occupation identity
\eqref{eq:time-blocking-palm} give
\[
 \int\bar\nu(d\bar w)\sum_{j\in\mathbb Z}
    \mathbf1_{\{w_{Kj}=x\}}F(\theta_{Kj}w)
 =\frac1K\int\nu_{Q_s}(dw^*)\sum_{n\in\mathbb Z}
    \mathbf1_{\{w_n=x\}}F(\theta_n w)
 =\frac1K\mathbf E_x^{Q_s,\leftrightarrow}[F(S)] .
\]
Taking $F(w)=G((w_{Kj})_j)$ gives the occupation identity for
$K^{-1}\nu_{Q_s^K}$. It determines the skeleton intensity: to root
at the first sampled visit to $x$, insert
$\mathbf1_{\{w_{Kj}\ne x\ \forall j<0\}}$ in $F$. Every skeleton
can be rooted this way by taking $x$ to be its first visited site
in a fixed enumeration of $\Lambda_s$.

Under $\mathbf P_x^{Q_s,\leftrightarrow}$, conditioning on
$(S_{Kj})_j$ gives the stated product of bridges by the Markov property
and reversibility. The rooting restriction depends only on the sampled
vertices, so the same product applies under $\bar\nu$. Poisson marking
and multiplication by $2u$ give the assertion. In particular, filling
the skeletons with these bridges recovers also the original joint law
of the trajectories and their sampling offsets.
\end{proof}

\subsection{Seeds, links and chains}
\label{sec:seeds-links}
Seeds are the pieces that can be paired. Links join these pieces on
each lattice separately. We choose their lengths so that the fraction
of skeleton steps spent in links vanishes as $u\downarrow0$; see
\eqref{eq:pattern-rates}.

\begin{definition}[Seeds, links and chains]\label{def:seeds}
A \emph{seed} from $x$ is a $Q_s^K$-walk stopped independently after
each visit with probability $p=u^2$. Its number $M$ of vertex
occurrences, counting repeated visits, satisfies
$\mathbb P(M=m)=p(1-p)^{m-1}$, $m\ge1$.
A \emph{type-$j$ link} is a $Q_s^K$-bridge of $L_j+1$ skeleton
steps, each representing $K$ lazy steps, where
$L_j=\lceil L_0 2^{\beta j}\rceil$, $L_0=\lceil u^{-1}\rceil$ and
$2/d<\beta<1$. A \emph{chain} is formed by joining the last vertex of
one seed or chain to the first vertex of the next by a link. Its
\emph{pattern} records the seed intervals and link types in skeleton
time; $\theta_t$ translates these intervals by $-t$.
\end{definition}

Starting with seeds at generation zero, round $j$ joins two
generation-$j$ chains by one type-$j$ link. A generation-$n$ pattern
therefore has one type-$j$ link per $2^{j+1}$ seeds for each $j<n$.
Two children with $V_1,V_2$ vertex occurrences give a parent with
$V_1+V_2+L_j$ vertex occurrences: the link endpoints are already
counted. Thus the limiting mean number of vertex occurrences per
seed, including the intervening links, is $m_\infty$ below. Choose the
root intensity $\alpha$ so that the limiting visit intensity is $\lambda$:
\begin{equation}\label{eq:skeleton-normalization}
 m_\infty=p^{-1}+\sum_{j\ge0}2^{-j-1}L_j,\qquad
 \lambda=2u/K,\qquad \alpha=\lambda/m_\infty .
\end{equation}
Since $\beta<1$, the series is $O(L_0)$. We use
$\varepsilon_*=[\alpha(KL_0)^{d/2}]^{-1/2}$ in the joining estimates.

\subsection{Coupling seeds}
\label{sec:ordinary-word-coupling}\label{sec:lattice-word-sewing}
We pair roots in physical space and compare the two walks to one
Gaussian path. Take a homogeneous Poisson process of intensity $\alpha$
on $\mathbb R^d$. Each atom gives a pair of roots $(x,y)$: on
$\Lambda_s$ take the centre of the unit cell
$z+O_s[-1/2,1/2)^d$, $z\in\Lambda_s$, containing the atom, where
$O_1=I_d$ and $O_2=O$. Since either centre is within $\sqrt d/2$ of
the atom, $|x-y|\le\sqrt d$. For each fixed lattice separately,
the root counts at its sites are independent
$\operatorname{Poisson}(\alpha)$ variables. Give each pair an
independent uniform label to identify its two occurrences later.

Let $W$ be a $Q_1$-walk from $0$. Its increments are bounded and have
covariance $I_d/(2d)$. Zaitsev's approximation
\cite[Theorem~1.3]{Zaitsev}, after scaling the increments to unit
covariance, couples $W$ through time $n$ to a centred Gaussian walk
$B$ from $0$ with independent increments of the same covariance.
By the exponential Markov inequality, for each $t>0$ there is
$c_t=c(d,t)<\infty$ such that
\begin{equation}\label{eq:single-walk-gaussian-bound}
 \mathbb P\!\left(\max_{0\le i\le n}|W_i-B_i|>
       c_t\log(n+2)\right)\le c_t(n+1)^{-t}.
\end{equation}
Since $OB$ has the same law as $B$, the original and rotated
couplings can be sampled conditionally independently given $B$.
Denote the resulting joint law by $\Pi_n$; it satisfies
\begin{equation}\label{eq:common-gaussian-coupling}
 \begin{gathered}
 (B,W^1)\stackrel{\rm law}=(B,W),\qquad
 (B,W^2)\stackrel{\rm law}=(OB,OW),\\
 W^1,\ W^2\ \text{are conditionally independent given }B.
 \end{gathered}
\end{equation}
For $S=x+W^1$ and $\widetilde S=y+W^2$, the triangle inequality and
\eqref{eq:single-walk-gaussian-bound} give, after increasing $c_t$,
\begin{equation}\label{eq:common-gaussian-walk-bound}
 \Pi_n\!\left(\max_{0\le i\le n}|S_i-\widetilde S_i|>
 c_t\log(n+2)\right)\le c_t(n+1)^{-t}
\end{equation}
uniformly over $O$ and the paired roots.

At each atom independently sample $M$. Given $M=m\ge2$, use
$\Pi_{(m-1)K}$ and retain $v_r=S_{rK}$ and
$\widetilde v_r=\widetilde S_{rK}$, $0\le r<m$; if $m=1$, retain only
the roots. Poisson marking gives each marginal seed process intensity
\begin{equation}\label{eq:initial-word-intensity}
 \alpha\sum_{x\in\Lambda_s}\sum_{m\ge1}p(1-p)^{m-1}
       \mathbf P_x^{Q_s^K}\big((S_0,\ldots,S_{m-1})\in\cdot\big).
\end{equation}
For $m\ge2$, $(m-1)K\ge K$; for $m=1$, the root displacement is at
most $\sqrt d$. Hence
\begin{equation}\label{eq:paired-word-bound}
 \mathbb P\!\left(\max_{0\le r<m}|v_r-\widetilde v_r|>
 c_t\log(Km+2)\,\middle|\,M=m\right)\le c_tK^{-t}.
\end{equation}
The bound holds simultaneously at every sample of one seed. Keep only
the paired skeleton vertices and discard the auxiliary walk interiors.
By Proposition~\ref{prop:exact-time-blocking} the eventual $K$-step
fillings on each lattice must have the indicated bridge product law;
their coupling between lattices is still free.

\subsection{Joining finite pieces}\label{sec:priority-sewing}
A join has two requirements: its right child should usually be an
existing chain, and the concatenation must have exactly the walk law.
We meet both by adapting the Poisson matching and concatenation
construction of Borb\'enyi, R\'ath and Rokob~\cite[Sections~6--7]{BRR}.
Here we retain the joining links and the identities of the paired
seeds; these records will be used in Section~\ref{sec:forward-losses}
to control intervals selected after observing the source trajectories.
Work on one lattice $\Lambda_s$. The seeds are the generation-$0$ chains. In round $j$,
a link of $L_j+1$ skeleton steps joins two generation-$j$ chains
into a generation-$(j+1)$ chain.

Assume that the current roots form a Poisson process of intensity
$\alpha2^{-j}$, that their patterns are i.i.d.\ and independent of the
roots, and that, given roots and patterns, their paths are independent
$Q_s^K$-walks. This holds at $j=0$ by \eqref{eq:initial-word-intensity}.
Colour each chain first or second by an independent fair coin.
The first endpoints $x_i$ and the second roots $y_k^0$ form independent
Poisson processes of intensity $\alpha_j=\alpha2^{-j-1}$: indeed,
$\sum_x Q_s^{Kn}(x,y)=1$ for every duration $n$. A link from $x$
must end with distribution $\mathsf q_j(x,\cdot)$, where
$\mathsf q_j(x,y)=Q_s^{K(L_j+1)}(x,y)$.

At each original second root $y_k^0$, place its chain at height
$\alpha_j\mathsf V_k$, with independent $\mathsf V_k$ uniform on
$[0,1]$. Above height $\alpha_j$ add independent Poisson points so
that the entire process $\mathcal Y_j$ has intensity counting measure
on $\Lambda_s$ times Lebesgue measure on $\mathbb R_+$. Each added
point carries an independent generation-$j$ pattern and a walk from
its site with that pattern, with new seed labels.

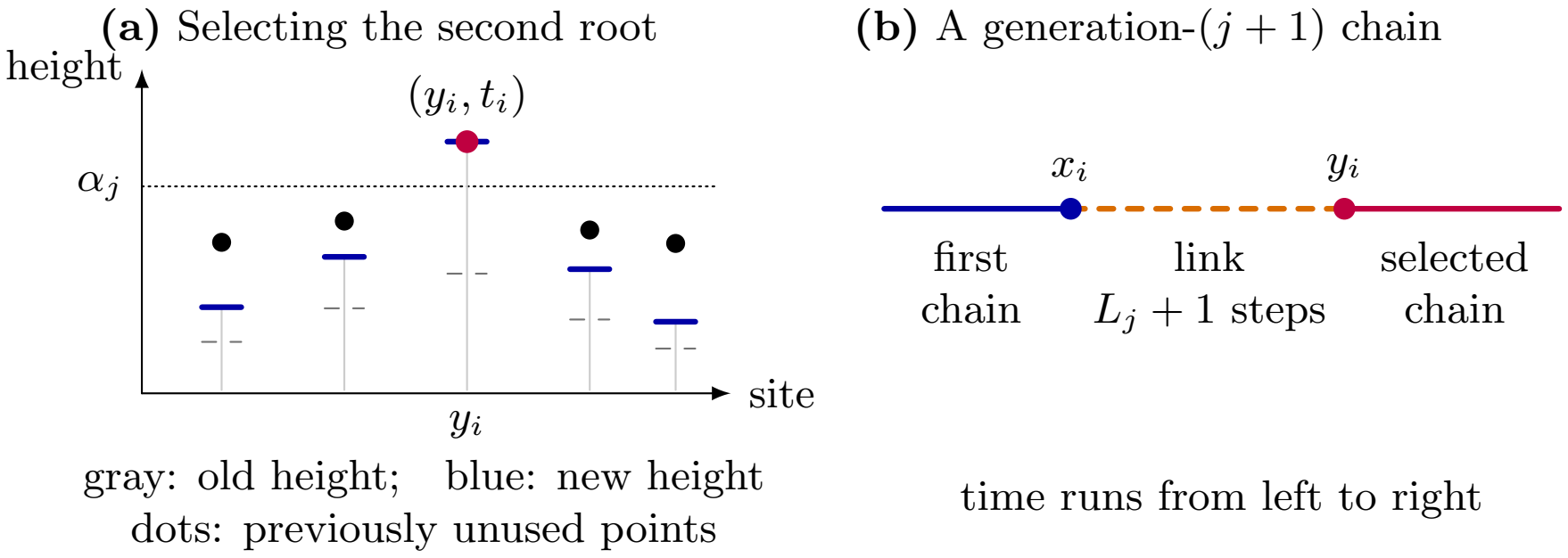
\begin{figure}[!htbp]
\centering
\begin{tikzpicture}[x=.91cm,y=.83cm,>=latex,font=\footnotesize,
  line cap=round,old/.style={black!55,dashed},after/.style={blue!65!black,very thick}]
\node[anchor=west] at (-.5,3.25) {\textbf{(a)} Selecting the second root};
\draw[->] (0,0)--(4.8,0) node[right]{site};
\draw[->] (0,0)--(0,2.9) node[left]{height};
\draw[densely dotted] (0,1.85)--(4.7,1.85);
\node[left] at (0,1.85) {$\alpha_j$};
\foreach \x/\a/\b in {.65/.46/.77,1.65/.76/1.22,2.65/1.07/2.25,3.65/.66/1.11,4.35/.40/.64}{
 \draw[black!20] (\x,.03)--(\x,\b);
 \draw[old] (\x-.16,\a)--(\x+.16,\a);
 \draw[after] (\x-.16,\b)--(\x+.16,\b);}
\foreach \x/\y in {.65/1.35,1.65/1.54,3.65/1.46,4.35/1.34}
 \fill (\x,\y) circle (2pt);
\fill[purple] (2.65,2.25) circle (2.4pt);
\node[above] at (2.65,2.3) {$(y_i,t_i)$};
\node[below] at (2.65,0) {$y_i$};
\node[align=center] at (2.3,-1) {gray: old height;\quad blue: new height\\
                                   dots: previously unused points};
\begin{scope}[shift={(6.3,.35)}]
 \node[anchor=west] at (-.65,2.9) {\textbf{(b)} A generation-$(j+1)$ chain};
 \draw[blue!65!black,very thick] (-.25,1.3)--(1.27,1.3);
 \draw[orange!85!black,very thick,dashed] (1.27,1.3)--(3.5,1.3);
 \draw[purple,very thick] (3.5,1.3)--(5.25,1.3);
 \fill[blue!65!black] (1.27,1.3) circle (2.3pt);
 \fill[purple] (3.5,1.3) circle (2.3pt);
 \node[above=2pt] at (1.27,1.3) {$x_i$};
 \node[above=2pt] at (3.5,1.3) {$y_i$};
 \node[below=3pt,align=center] at (.46,1.3) {first\\chain};
 \node[below=3pt,align=center] at (2.4,1.3) {link\\$L_j+1$ steps};
 \node[below=3pt,align=center] at (4.4,1.3) {selected\\chain};
 \node[align=center] at (2.5,-1.3) {time runs from left to right};
\end{scope}
\end{tikzpicture}
\caption{Raise the height at each site $y$ by $t\mathsf q_j(x_i,y)$
until a point is first reached. Here $t_i>\alpha_j$, so the selected
chain is fresh. Given $y_i$, the link from $x_i$ is sampled
independently of the selected chain rooted at $y_i$.}
\label{fig:joining-finite-pieces}
\end{figure}

Give first chains independent uniform priorities $U_i$. Starting
from height zero, process them in priority order wherever their
choices interact. For chain $i$, raise the current profile by
$t\mathsf q_j(x_i,\cdot)$ until it reaches the first unused point
$(y_i,t_i)$; denote this value of $t$ by $\mathsf e_i$. Join $x_i$
to $y_i$ by an independent link of law
$\mathbf P_{x_i,y_i}^{Q_s^K,L_j+1}$. If $t_i\le\alpha_j$ this
retains an original second chain; otherwise it uses a fresh chain.
Discard unused original second chains. Retained seeds keep their
labels. Each parent receives a fresh independent indexing label;
future choices use fresh randomness and do not inspect seed labels
or whether either child was fresh (Figure~\ref{fig:joining-finite-pieces}).

\begin{lemma}[One joining round]\label{lem:joining-round}
The allocation is well defined. Let $\mathcal F_j^{\mathrm f}$ record
the first chains' paths, patterns, indexing labels and priorities
on this lattice. Then
\begin{equation}\label{eq:joining-product}
 \mathcal L\bigl((y_i,\mathsf e_i)_i\mid\mathcal F_j^{\mathrm f}\bigr)
 =\bigotimes_i\bigl[\mathsf q_j(x_i,\cdot)\otimes\operatorname{Exp}(1)\bigr].
\end{equation}
The parents satisfy the same induction hypothesis with $j$ replaced
by $j+1$. Two children with $V_1,V_2$ vertex occurrences give a
parent with $V_1+V_2+L_j$ vertex occurrences.
\end{lemma}

\begin{proof}
An earlier allocation can affect $i$ only through an overlap of
kernel supports. Such an overlap requires
$|O_s^{-1}(x_i-x_k)|_\infty\le 2K(L_j+1)$. From an independently
inserted occurrence with a uniform priority, the expected number of
overlap paths of length $n$ with strictly decreasing priorities is
at most $\{\alpha_j[4K(L_j+1)+1]^d\}^n/(n+1)!$: sum the Poisson
factorial moments over possible sites and order the $n+1$ priorities.
The bound tends to zero, so the inserted occurrence starts no infinite
decreasing path. The Poisson insertion formula gives this property
at every occurrence almost surely. Local finiteness now gives each
a finite predecessor set. The union of these sets for any finite
collection can therefore be processed in increasing priority order.

Condition on $\mathcal F_j^{\mathrm f}$. For one allocation, as the
profile rises, the unused points above each site $y$ are encountered
at rate $\mathsf q_j(x_i,y)$ in the parameter $t$. The first arrival
thus has law $\operatorname{Exp}(1)$, independently of its site,
whose law is $\mathsf q_j(x_i,\cdot)$. Above the new profile, the
unused points, shifted down by that profile, again form a Poisson
process of the original intensity
\cite[Propositions~4.1 and~4.3, and Remark~4.2]{PT}.
Iteration on each finite
predecessor set gives \eqref{eq:joining-product}.

The allocation does not inspect the second-chain marks. Conditional
on their sites, the selected second chains have independent prescribed
pattern and walk laws, whether original or fresh. Moreover, for
$z_0=x$, $z_{L_j+1}=y$ and $\mathsf q_j(x,y)>0$,
\[
 \mathsf q_j(x,y)\,
 \mathbf P_{x,y}^{Q_s^K,L_j+1}
    (S_r=z_r,\ 0\le r\le L_j+1)
 =\prod_{r=0}^{L_j}Q_s^K(z_r,z_{r+1}).
\]
Thus each parent has two independent child patterns separated by a
type-$j$ link and, given its root and pattern, is a $Q_s^K$-walk.
These marked parents are independent given the starting vertices
of the first chains, whose Poisson intensity is $\alpha_j$. The
link contributes $L_j$ interior vertex occurrences, giving the stated count.
\end{proof}

The height at $y$ after priorities through $q$ have been processed is
\[
 g_{j,q}(y)=\sum_{i:U_i\le q}\mathsf e_i\mathsf q_j(x_i,y),
 \qquad 0\le q\le1.
\]
Its mean is $q\alpha_j$. Write $b_j=\sup_{x,y}\mathsf q_j(x,y)
\le c[K(L_j+1)]^{-d/2}$ by the heat kernel bound. The following
estimate separates losses caused by extreme uniform marks from
those caused by an atypical height at a site.

\begin{lemma}[Height fluctuations]\label{lem:height-fluctuations}
Under the one-lattice law the fields $(g_{j,q}(y))_y$, jointly over
$q$, have dependence range $2K(L_j+1)$ in lattice coordinates. For
$0<\epsilon_j\le1/2$, uniformly in $y$,
\begin{equation}\label{eq:skeleton-height-exceptions}
 \mathbb P(g_{j,1-\epsilon_j}(y)>\alpha_j)
 +\mathbb P(g_{j,1}(y)<(1-\epsilon_j)\alpha_j)
 \le 2e^{-\epsilon_j^2\alpha_j/(8b_j)} .
\end{equation}
For first chain $i$ and original second chain $k$ one has
\begin{equation}\label{eq:joining-loss-flags}
 \begin{aligned}
 \mathbf1_{\{t_i>\alpha_j\}}&\le
 \mathbf1_{\{U_i>1-\epsilon_j\}}
 +\mathbf1_{\{g_{j,1-\epsilon_j}(y_i)>\alpha_j\}},\\
 \mathbf1_{\{k\ {\rm unused}\}}&\le
 \mathbf1_{\{\mathsf V_k>1-\epsilon_j\}}
 +\mathbf1_{\{g_{j,1}(y_k^0)<(1-\epsilon_j)\alpha_j\}} .
 \end{aligned}
\end{equation}
\end{lemma}
\begin{proof}
By \eqref{eq:joining-product} the first endpoints carry independent
uniform and exponential marks. Thus sets farther than $2K(L_j+1)$
apart depend on disjoint sets of marked endpoints. The Poisson
exponential formula and $\sum_x\mathsf q_j(x,y)=1$ give, for
$|\theta|b_j\le1/2$,
\[
 \log\mathbb E e^{\theta(g_{j,q}(y)-q\alpha_j)}
 =q\alpha_j\sum_x
 \frac{\theta^2\mathsf q_j(x,y)^2}{1-\theta\mathsf q_j(x,y)}
 \le2\alpha_j b_j\theta^2 .
\]
Chernoff's bound at $\theta=\pm\epsilon_j/(4b_j)$ yields
\eqref{eq:skeleton-height-exceptions}. The two pathwise inequalities
follow by monotonicity: $t_i=g_{j,U_i}(y_i)$ and $k$ is unused
exactly when $g_{j,1}(y_k^0)<\alpha_j\mathsf V_k$.
\end{proof}

\subsection{The limit is an interlacement}\label{sec:joint-sewing-limit}
\label{sec:hierarchical-phases}
To follow a paired seed into an infinite trajectory, we show that
the construction eventually stops changing what is seen in any fixed
finite set. We work on one lattice. For a finite set $B$ and an
integer $h\ge0$, record each chain hitting $B$ from its first to its
last visit, including the radius-$h$ path and pattern windows at every visit to
$B$. Windows are read in skeleton time; reaching a chain endpoint is
recorded. Local stabilization means that each such finite multiset is
eventually constant. We keep the labels of individual seeds separately
from these records; parent labels are used only in the joining rounds.

\begin{proposition}[Convergence to interlacements]\label{prop:joining-limit}
Almost surely the chains stabilize locally to doubly infinite
trajectories with law $\operatorname{PRM}(\lambda\nu_{Q_s^K})$.
Given the trajectories, their patterns are independent with a common
stationary law $\mathfrak m$. Under this law the probabilities that a
type-$j$ link starts at time $0$, or covers the edge from time $0$ to
time $1$, are respectively
\begin{equation}\label{eq:pattern-rates}
 \eta_j=\frac{2^{-j-1}}{m_\infty},\qquad
 \delta_j=\frac{2^{-j-1}(L_j+1)}{m_\infty}.
\end{equation}
Every seed retained in all subsequent rounds keeps its occurrence label.
\end{proposition}
\begin{proof}
\emph{The pattern at a typical visit.}
A generation-$n$ chain has $2^n$ seeds and $2^{n-j-1}$ links of
type $j<n$. Write $V_n$ for its number of vertex occurrences and
$\mathfrak p_n$ for its pattern. The pattern viewed from a typical
vertex occurrence has law
$\mathfrak m_n$, where
\[
 m_n:=2^{-n}\mathbb EV_n
 =p^{-1}+\sum_{j<n}2^{-j-1}L_j\uparrow m_\infty,\qquad
 \int G\,d\mathfrak m_n=
 \frac{\mathbb E\sum_{t=0}^{V_n-1}G(\theta_t\mathfrak p_n)}
      {\mathbb EV_n}.
\]
A link contributes $L_j$ new vertex occurrences because both its ends already
belong to its children. For $n\ge J$, consider the $2^{n-J}$
generation-$J$ subchains. The windows at vertices at least $h+1$
steps from either end of their subchain have a common distribution
independent of $n$. Their mass under $\mathfrak m_n$ is $a_{J,h}/m_n$,
where $a_{J,h}=2^{-J}\mathbb E(V_J-2h-2)_+$ and
\[
 0\le m_n-a_{J,h}\le(2h+2)2^{-J}
                     +\sum_{j\ge J}2^{-j-1}L_j.
\]
The right side tends to zero since $\beta<1$. Thus each window law
converges in total variation; the consistent limits define
$\mathfrak m$. Shifting the sum over $t$ by one changes it by at most
$2\|G\|_\infty$, so $\mathfrak m$ is stationary. Counting the starts
and the $L_j+1$ edges of each type-$j$ link gives \eqref{eq:pattern-rates}.

\emph{Stabilization.} At a site $y$, write $g=g_{j,1}(y)$.
Only finitely many first endpoints have kernels reaching $y$, and
their predecessor sets are finite. After processing their union,
the profile at $y$ already equals $g$. Conditional on these
allocations, the unused points on $\{y\}\times(g,\infty)$, shifted
down by $g$, form a rate-one Poisson process
\cite[Proposition~4.3]{PT}. The mean number of unused
original second chains at $y$ is therefore $\mathbb E(\alpha_j-g)_+$.
The mean number of fresh chains selected at $y$ is the same: original
and selected second roots both have intensity $\alpha_j$. By
\eqref{eq:joining-product},
\[
 \mathbb E|g-\alpha_j|
 \le\left(2\alpha_j\sum_x\mathsf q_j(x,y)^2\right)^{1/2}
 \le c\sqrt{\alpha 2^{-j}(KL_j)^{-d/2}}.
\]
The allocation does not inspect the second-chain paths or patterns.
Each deleted or fresh chain thus contributes at most $2^jm_\infty$
vertex occurrences in expectation. By translation invariance, their combined
mean number of vertex occurrences at any fixed site is at most
\begin{equation}\label{eq:sewing-occupation-loss}
 c2^jm_\infty\sqrt{\alpha 2^{-j}(KL_j)^{-d/2}}
 \le c\lambda\varepsilon_*2^{-j(\beta d/2-1)/2}.
\end{equation}
This is summable since $\beta d/2>1$. The mean contribution of new
link interiors, $\alpha_jL_j$ per site, is summable since $\beta<1$.
Consequently each finite $B$ sees only finitely many created or
deleted vertex occurrences, and the number of visits to $B$ in every
generation is bounded by a single integrable variable: its initial
count plus all later births.

After the last change of occurrences in $B$, a join can change a
first-to-last segment only if both children visit $B$; each such join
reduces the number of visiting chains by one. The expected number
of visits to $B$ within $h$ steps of either chain endpoint is at most
$2(h+1)|B|\alpha 2^{-n}$ in generation $n$, by symmetry of $Q_s^K$.
Thus eventually no radius-$h$ window at a visit meets an endpoint.
Each such path window lies in the finite Euclidean
$Kh$-neighbourhood of $B$, since a skeleton step has length at most
$K$. Applying the preceding stabilization argument also to this
neighbourhood shows that the path windows stabilize. The pattern
windows stabilize as well, since joins leave retained subchains
unchanged. Apply this endpoint estimate to every
site and every $h$: the successive chains containing a persistent
visit agree on nested intervals whose lengths tend to infinity on
both sides. Every limiting visit thus belongs to a doubly infinite
trajectory, with only finitely many visits to each finite set.

\emph{Identification.} For any bounded nonnegative function of a
record in $B$, the sum over visiting chains converges almost surely
and is bounded by a constant times the integrable visit count above.
In particular, if $\omega_n$ and $\omega$ denote the finite point measures
of records before and after stabilization, then for bounded $f\ge0$,
\[
 \mathbb E e^{-\langle\omega,f\rangle}
 =\lim_n \exp\{-\mathbb E\langle\omega_n,1-e^{-f}\rangle\}
 =\exp\{-\mathbb E\langle\omega,1-e^{-f}\rangle\}.
\]
Thus the limiting records are Poisson. It
remains to identify this intensity. For bounded functions $F,G$ of
radius-$h$ path and pattern windows, respectively, symmetry and
Lemma~\ref{lem:joining-round} give
\begin{align*}
 &\mathbb E\sum_{(w,\mathfrak p)}\,
   \sum_{h<t<V(w)-h-1}\mathbf1_{\{w_t=x\}}
             F(\theta_t w)G(\theta_t\mathfrak p)\\
 &\qquad=\alpha 2^{-n}\mathbf E_x^{Q_s^K,\leftrightarrow}[F]\,
       \mathbb E\sum_{h<t<V_n-h-1}G(\theta_t\mathfrak p_n)
 \;\longrightarrow\;
 \lambda\,\mathbf E_x^{Q_s^K,\leftrightarrow}[F]\int G\,d\mathfrak m .
\end{align*}
Here the outer sum is over generation-$n$ chains, $V(w)$ is their
number of vertex occurrences, and the omitted end visits have intensity at
most $2(h+1)\alpha 2^{-n}$ at $x$. The left side converges to the
same visit sum for the limiting process by stabilization and
dominated convergence. A monotone class argument extends the identity from finite
windows to measurable functions of the rooted path and pattern. Restrict
to visits whose past avoids $B$ and sum over $x\in B$; by
\eqref{eq:time-blocking-palm} the first-entrance intensity is $\lambda Q_B^{Q_s^K}$ with an independent
$\mathfrak m$-pattern. By stationarity the pattern law is unchanged by a
change of time origin. Exhausting the lattice by finite sets
proves the claimed marked Poisson law. Retained seeds keep their
original labels at every join, hence also in the limit.
\end{proof}

Apply the proposition on each lattice, using independent joining
randomness given the initial paired seeds. Any seed that survives on
both lattices can still be identified by its label.

\subsection{Losses along intervals selected from the source}
\label{sec:delayed-fillings}\label{sec:forward-losses}
The trajectory intervals of a source geodesic are chosen after all
source paths have been observed. An interval cannot be transported by its
paired seed if it meets a link, if its seed was added in a source
replacement, or if its original target partner was discarded. We
bound these losses without assuming that the intervals were fixed
before the source paths were sampled.

Write $\mathscr J$ for both joining histories, including their
patterns and labels, and $\mathbf S,\widetilde{\mathbf S}$ for the
limiting skeletons. Given $\mathscr J$, couple the two arrays of
$K$-step bridges with their prescribed product marginals. The product
$\mu_{\mathbf S}$ on the source has one factor
$\mathbf P_{x,y}^{Q_1,K}$ for each passage between consecutive
samples, and likewise for $\widetilde\mu_{\widetilde{\mathbf S}}$
on the target. Write $X,Y$ for the resulting lazy trajectories after
forgetting all marks. Before forgetting the positions on the skeletons
we require
\begin{equation}\label{eq:delayed-prescribed-marginals}
 \mathcal L(\text{source bridge array}\mid\mathscr J)=\mu_{\mathbf S},\qquad
 \mathcal L(\text{target bridge array}\mid\mathscr J)=\widetilde\mu_{\widetilde{\mathbf S}} .
\end{equation}
For estimates involving discarded seeds, fill the discarded
occurrences independently given the histories, independently also
of the limiting fillings. Use one bridge for each occurrence,
wherever it reappears in a longer chain. Thus on either lattice the
collection of \emph{all initial seeds}, with fillings restored, has
its original Poisson walk law.

Let $\mathcal F_1=\sigma(X)$. Select from $\mathcal F_1$ a finite
list of $r$ trajectory intervals of positive duration, of total
duration $T$ in lazy steps. % repeated uses count separately.

\begin{lemma}[Intervals meeting a link]\label{lem:gap-count}
For the number $N_{\mathrm{gap}}$ of selected intervals containing
a step of a link,
\begin{equation}\label{eq:selected-gap-count}
 \mathbb E[N_{\mathrm{gap}}\mid\mathcal F_1]
 \le\sum_{j\ge0}(\eta_j T/K+\delta_jr)
 \le c\bigl((p/K)T+pL_0r\bigr).
\end{equation}
\end{lemma}
\begin{proof}
On the source alone, the marked process has the law obtained by
sampling the time offsets from the lazy paths as in
Proposition~\ref{prop:exact-time-blocking} and attaching independent
stationary patterns as in Proposition~\ref{prop:joining-limit}.
Indeed the conditional source bridge product depends only on
$\mathbf S$. Given $X$, an interval of $t$ steps therefore contains
$t/K$ sampling times on average, counting its left but not its
right endpoint. A link meeting it either covers its first step in
chronological order or starts at one of those sampling times. For
type $j$, the two contributions are at most $\delta_j$ and
$\eta_j t/K$, by \eqref{eq:pattern-rates}. Sum over the list and use
$m_\infty\ge p^{-1}$ and $\sum_j2^{-j-1}(L_j+1)\le cL_0$.
\end{proof}

An interval avoiding links lies in one seed. Charge a source seed
born in a replacement to the round of its birth. If it is an
initial source seed whose target partner disappears, charge it to
the first round at which that partner is discarded. To bound these
charges, define the following counts \emph{before testing for the
loss in that round}:
\begin{itemize}
\item $w^-_{j,i}$ counts the selected link-free intervals lying
in the second child of source parent $i$ formed in round $j$ and
retained in the limit, whether that child was original or fresh.
\item $w^+_{j,i}$ counts the selected link-free intervals in
initial source seeds whose partners lie in original target second
chain $i$ just before the round-$j$ allocation.
\end{itemize}
Each sum $\sum_i w^\pm_{j,i}$ is at most $r$. Write $U_{j,i}$ for
the priority of the first child of source parent $i$, and
$\mathsf V_{j,i}$ for the uniform height mark of target second chain $i$.

\begin{lemma}[Intervals without a target partner]\label{lem:unpaired}
Let $N_{\mathrm{loss}}$ count the selected intervals avoiding links
whose seed has no surviving target partner. For the thresholds
$\epsilon_j$ of \eqref{eq:joining-loss-flags},
\begin{equation}\label{eq:skeleton-selected-flags}
 \begin{gathered}
 N_{\mathrm{loss}}\le N_{\mathrm{flag}}+N_{\mathrm{height}},\qquad
 \mathbb E[N_{\mathrm{flag}}\mid\mathcal F_1]\le2r\sum_j\epsilon_j,\\
 N_{\mathrm{flag}}=
 \sum_{j,i}\left(w_{j,i}^-\mathbf1_{\{U_{j,i}>1-\epsilon_j\}}
       +w_{j,i}^+\mathbf1_{\{\mathsf V_{j,i}>1-\epsilon_j\}}\right).
 \end{gathered}
\end{equation}
Here $N_{\mathrm{height}}$ is the sum with the same weights of the
respective height indicators in \eqref{eq:joining-loss-flags}, at the
selected source root or original target root.
\end{lemma}
\begin{proof}
The pathwise inequality follows from the two charges and
\eqref{eq:joining-loss-flags}. For the conditional mean, expose
different information on the two sides.

On the source, retain the round-$j$ parents with their new occurrence
labels, paths, patterns and second-child positions; forget the
inherited labels and whether each second child was original or fresh.
Given the first chains (without ancestry), \eqref{eq:joining-product}
makes the law of the selected roots independent of the priorities.
The selected second children have the prescribed independent laws
given these roots, and the links are sampled given their endpoints.
Consequently this parent record is independent of the priorities
carried by its individual parents. Reveal all later source joins,
tracking which parts of these parents survive but not the erased
ancestry. Later allocations use fresh randomness and do not inspect
that ancestry. The priorities, indexed by the new parent labels,
are still independent uniforms conditional on this record.

On the target, reveal instead the entire source joining history,
the original seed pairing, and the target history through the
round-$j$ colouring, before the heights are assigned. The target
marks $\mathsf V_{j,i}$ are independent uniforms given this record:
the two lattices use separate joining randomness.

Each record determines $\mathbf S$. Adjoining the aligned source
fillings therefore preserves the conditional uniform laws just
obtained: by \eqref{eq:delayed-prescribed-marginals}, given the full
histories, the source filling law is always
$\mu_{\mathbf S}$. The first enlarged record determines $X$ and
$w^-_{j,i}$, the second determines $X$ and $w^+_{j,i}$. Thus the
conditional expectation of either weighted sum in round $j$, given
its own enlarged record, is $\epsilon_j\sum_i w^\pm_{j,i}\le
\epsilon_jr$. Condition again on $\mathcal F_1$ and sum over $j$.
%The height terms will be bounded spatially in
%Section~\ref{sec:global-exceptions}.
\end{proof}

\begin{lemma}[Long or badly coupled seeds]\label{lem:exceptional-seeds}
Fix $q_*,t>0$, set $n_*=\lceil Kp^{-1}u^{-q_*}\rceil$, and take
boxes of side $s_{\mathrm{box}}\ge1$ growing at most polynomially in $u^{-1}$.
For each original paired seed of duration $n=K(M-1)$, the ball
of radius $n+\sqrt d$ around its source root contains both paths.
Mark boxes meeting this ball if either (i) $n\le n_*$ and some
paired samples differ by more than $c_{t,q_*}\log(1/u)$, or
(ii) $2^jn_*<n\le2^{j+1}n_*$ for a fixed $j\ge0$.
For these fields, indexed respectively by $0$ and $j+1$, the
one-box probabilities $\pi_i$ and dependence ranges $r_i$ in box
units satisfy
\begin{equation}\label{eq:exceptional-word-fields}
 \begin{aligned}
 \pi_0&\le c_t\alpha(n_*+s_{\mathrm{box}})^dK^{-t},
 &r_0&\le c(1+n_*/s_{\mathrm{box}}),\\
 \pi_{j+1}&\le c\alpha(2^{j+1}n_*+s_{\mathrm{box}})^d e^{-c2^ju^{-q_*}},
 &r_{j+1}&\le c(1+2^jn_*/s_{\mathrm{box}}).
 \end{aligned}
\end{equation}
For every fixed polynomial bound on $s_{\mathrm{box}}$ and every
prescribed power of $u$, one may choose $t$ sufficiently large that
both $\sum_i(r_i+1)^{d-1}\pi_i^{1/(2d)}$ and
$\sum_i(r_i+1)^d\pi_i^{1/2}$ are smaller than that power for small $u$.
\end{lemma}
\begin{proof}
In (i), $\log(KM+2)\le c_{q_*}\log(1/u)$; apply
\eqref{eq:paired-word-bound}. In (ii), the geometric tail gives
$\mathbb P(n>2^jn_*)\le e^{-c2^ju^{-q_*}}$.
Multiply each probability by the expected number of eligible roots
near the box. Boxes testing disjoint root sets are independent.
The first contribution can absorb any fixed polynomial by increasing
$t$; the remaining contributions are summable by the exponential
tail in $2^j$. %Lemma~\ref{lem:greedy-animals} then bounds these
%exceptions along the source geodesic.
\end{proof}

\section{Coupling bridge intersections and their chemical lengths}
\label{sec:contact-partitions}

In Section~\ref{sec:skeleton-coupling}, we constructed
a coupling of the skeletons obtained by sampling the
interlacement trajectories on the two lattices every
$K$ steps. In this section, we extend this coupling to obtain
a coupling of the full interlacement processes
on the two lattices.
By Proposition~\ref{prop:exact-time-blocking}, conditional
on the skeleton on each lattice, the trajectory segments
between successive sampling times are independent
$K$-step bridges with laws determined by their endpoints.
Thus, given the coupled skeletons, any coupling of
the two resulting product measures yields the correct
interlacement law on each lattice.

In constructing this coupling, we need to preserve
the connections required to transfer a path from
the source lattice to the target lattice.
With this in mind, we introduce the intersection graphs
defined in \eqref{eq:contact-graph-definition}.
If the partitions into connected components of these
two graphs agree, then whenever two source bridges
intersect in their middle portions, the corresponding
target bridges can be joined by a chain of intersecting
target bridges, even if they do not intersect directly.
Theorem~\ref{thm:partition-source-coupling} constructs
such a coupling and bounds the probability that the
two partitions disagree, conditional on all the
source bridges.

Connecting target bridges in the manner described above
may increase the length of the target path, but we will
show in Section~\ref{sec:global-transport} that this
additional length is asymptotically negligible in the
path comparison.
We also need to estimate the chemical distance between
the endpoints of each target bridge corresponding to
a selected source bridge.
Since the selection may depend on the entire source
configuration, Corollary~\ref{cor:selected-bridge-costs}
provides estimates conditional on this configuration.

\subsection{Setting and statement}
\label{sec:partition-coupling}

Recall the lattices $\Lambda_1=\mathbb Z^d$ and
$\Lambda_2=O\mathbb Z^d$ from
Section~\ref{sec:rotated-lattice}, and the lazy random
walk kernels $Q_s=\tfrac12(I+R_s)$ from Section~2.2.
The skeletons are obtained by sampling trajectories
every $K$ steps.
Fix a finite ordered label set $\mathsf I$.
For each $i\in\mathsf I$, let $(a_i^1,b_i^1)$ and
$(a_i^2,b_i^2)$ be the endpoints of the corresponding
$K$-step trajectory intervals on the two lattices.
We fix these endpoints and assume
\begin{equation}\label{eq:paired-endpoints}
 \max_{i\in\mathsf I}
 (|a_i^1-a_i^2|+|b_i^1-b_i^2|)\le c\log K.
\end{equation}
All endpoint pairs are assumed attainable in $K$ steps.
Set
\[
 \mu_i^s=\mathbf{P}_{a_i^s,b_i^s}^{Q_s,K},\qquad
 \mu_A^s=\bigotimes_{i\in A}\mu_i^s\quad(A\subset\mathsf I),
 \qquad \mu_s=\mu_{\mathsf I}^s.
\]
Throughout this section,
$X=(X_i^1)_{i\in\mathsf I}$ and
$Y=(X_i^2)_{i\in\mathsf I}$ denote the collections
of source and target bridges, with laws $\mu_1$
and $\mu_2$, respectively.

We use the bridge scales $K$, $H=K^{1/2+\sigma}$,
$\ell=\lfloor K^{1-\sigma}\rfloor$,
$k=\lfloor K^{1-8\sigma}\rfloor$ and
$n_{\mathrm c}=\lfloor K^{1/8}\rfloor$
from Table~\ref{tab:scales}, where $\sigma=10^{-3}$.
Fix an integer cutoff $m_0\ge2$; constants may depend
on $m_0$. In the endpoint diameter bounds below,
$H$ may be replaced by $cH$ for any fixed $c$, with
constants depending on $c$. This allows for the
$O(\log K)$ difference between paired endpoints
in \eqref{eq:paired-endpoints}.

\begin{definition}[Intersection graph and its components]
\label{def:contact-graph}
For $s\in\{1,2\}$, consider a collection
$X^s=(X_i^s)_{i\in\mathsf I}$ of $K$-step bridges
on $\Lambda_s$. The \emph{intersection graph}
$\mathcal G_s(X^s)$ has vertex set $\mathsf I$,
with edges defined by
\begin{equation}\label{eq:contact-graph-definition}
 \{i,j\}\in E(\mathcal G_s(X^s))
 \quad\Longleftrightarrow\quad i\ne j,\quad
 X_i^s[\ell,K-\ell]\cap X_j^s[\ell,K-\ell]\ne\varnothing.
\end{equation}
A component is \emph{nontrivial} if it contains at
least two labels. We describe the component partition
by listing its nontrivial components:
\begin{equation}\label{eq:contact-partition-definition}
 \mathcal R_s(X^s)=
 \{A\subset\mathsf I: A\text{ is the vertex set of a component of }
                  \mathcal G_s(X^s),\ |A|\ge2\}.
\end{equation}
The remaining labels form singleton components.
Under $\mu_s$, we abbreviate $\mathcal R_s(X^s)$
to $\mathcal R_s$ and write
$\pi_s(\mathfrak r)=\mu_s(\mathcal R_s=\mathfrak r)$.
A partition $\mathfrak r$ is \emph{admissible} if
$\sum_{A\in\mathfrak r}|A|\le m_0$ and, for each
$A\in\mathfrak r$, the source endpoints
$\{a_i^1,b_i^1:i\in A\}$ have diameter at most $H$.
\end{definition}

We restrict both intersection times to $[\ell,K-\ell]$
because intersections near the fixed endpoints can depend
on exact lattice coincidences. The resulting time separation
from $0$ and $K$ also permits the uniform local limit
estimates below.

When working on a single lattice, we omit the index $s$.
For bridge paths $x_i,x_j$, write
\[
 h_{ij}(x_i,x_j)
 =\mathbf1_{\{x_i[\ell,K-\ell]\cap
                    x_j[\ell,K-\ell]\ne\varnothing\}},
 \qquad i\ne j.
\]
We abbreviate $h_{ij}(X_i,X_j)$ to $h_{ij}$ and set
$\mathcal C_A=\{\mathcal G[A]\text{ is connected}\}$,
where $\mathcal G[A]$ is the subgraph induced by $A$.
The connection probability of $A$ is
\[
 \kappa_s(A)=\kappa_s(A;(a_i^s,b_i^s)_{i\in A})
 =\mu_A^s(\mathcal C_A).
\]
The event $\mathcal C_A$ concerns only intersections
within $A$. For $\mathcal R_s=\mathfrak r$, each listed
group must also be a whole component, and all remaining
bridges must be isolated.

Choose a constant $c_{1,m_0}$ depending only on $d$
and $m_0$, sufficiently large for the estimates below,
and set
\[
 q_s=\sum_{i<j}\mu_s(h_{ij}=1),\qquad
 \delta_s=\sup_{i,x_i}\sum_{j\ne i}
             \mu_j^s(h_{ij}(x_i,X_j)=1),
 \qquad \zeta_K=c_{1,m_0}K^2\ell^{-d/2}.
\]
Here $x_i$ ranges over deterministic $K$-step bridge
paths from $a_i^s$ to $b_i^s$. Thus $q_s$ is the
expected number of edges of $\mathcal G_s$, while
$\delta_s$ bounds the sum of intersection
probabilities with a fixed bridge path, uniformly
in that path and its label.
Corollary~\ref{cor:between-groups} bounds the probability
of an intersection between distinct groups by
$\zeta_K$, when each group is conditioned to be
connected, the groups contain at most $m_0$ labels
in total, and the endpoints within each group have
diameter at most $cH$ for a fixed $c$.

\begin{theorem}[Partition coupling]
\label{thm:partition-source-coupling}
There exist $\eta>0$ and $c_{1,m_0}<\infty$ such that,
for all sufficiently large $K$, the measures $\mu_1$
and $\mu_2$ admit a coupling $(X,Y)$ and an event
$\mathcal A$ (the acceptance event) with the following
properties. Set $\eta_K=c_{1,m_0}K^{-\eta}$ and
$\theta_K=m_0\eta_K+q_2+m_0\delta_2+\zeta_K$.
For every $x$ in the support of $\mu_1$ such that
$\mathfrak r=\mathcal R_1(x)$ is admissible,
\begin{equation}\label{eq:partition-rejection}
 \mathbb P(\mathcal A^c\mid X=x)\le\theta_K.
\end{equation}
Under the conditional law given $X=x$, we also have
\begin{equation}\label{eq:partition-completion}
 \mathcal R_2(Y)=\mathfrak r\quad\hbox{on }\mathcal A,\qquad
 \mathcal L(Y\mid X=x,\mathcal A)
 =\mu_2(\,\cdot\mid\mathcal R_2=\mathfrak r).
\end{equation}
The conditional law in \eqref{eq:partition-completion}
is understood whenever $\mathbb P(\mathcal A\mid X=x)>0$.
\end{theorem}

\begin{proof}
We first compare the probabilities of admissible partitions:
\begin{equation}\label{eq:partition-ratio}
 \pi_2(\mathfrak r)\ge(1-\theta_K)\pi_1(\mathfrak r)
 \qquad\text{for every admissible }\mathfrak r.
\end{equation}
We then use this estimate to bound the conditional
rejection probability in a maximal coupling of
$\pi_1$ and $\pi_2$; see \cite[Section~A.4.2]{LL}.

\step{Step 1: proof of \eqref{eq:partition-ratio}.}
Fix a nonempty admissible partition
$\mathfrak r=\{A_1,\ldots,A_j\}$ and set
$\mathcal C=\bigcap_{\alpha=1}^j\mathcal C_{A_\alpha}$.
Independence gives
$\mu_s(\mathcal C)=\prod_\alpha\kappa_s(A_\alpha)$.
Under $\mu_s(\cdot\mid\mathcal C)$, the groups
$(X_i^s)_{i\in A_\alpha}$ and the unlisted bridges
are independent, and each unlisted bridge $i$ has law
$\mu_i^s$.

For $\mathcal R_s=\mathfrak r$ to hold, we must also
exclude intersections between distinct listed groups,
among unlisted bridges, and between listed and unlisted
bridges. Conditional on $\mathcal C$, the probabilities
of these three types of intersection are at most
$\zeta_K$, $q_s$ and $m_0\delta_s$, respectively.
The first bound follows from
Corollary~\ref{cor:between-groups}, and the other two
from the definitions of $q_s$ and $\delta_s$.
A union bound therefore gives
\[
 (1-q_s-m_0\delta_s-\zeta_K)
       \prod_\alpha\kappa_s(A_\alpha)
 \le\pi_s(\mathfrak r)
 \le\prod_\alpha\kappa_s(A_\alpha).
\]

We may assume $\theta_K<1$, as
\eqref{eq:partition-ratio} is otherwise immediate.
By Theorem~\ref{thm:finite-component-rotation},
$\kappa_2(A_\alpha)\ge(1-\eta_K)\kappa_1(A_\alpha)$.
Since $j\le m_0/2$, the preceding bounds imply
\[
 \pi_2(\mathfrak r)
 \ge(1-q_2-m_0\delta_2-\zeta_K)(1-\eta_K)^j\pi_1(\mathfrak r)
 \ge(1-\theta_K)\pi_1(\mathfrak r).
\]
For the empty partition, the same inequality follows from
$\pi_2(\varnothing)\ge1-q_2$ and
$\pi_1(\varnothing)\le1$.

\step{Step 2: the coupling.}
Sample $X$ with law $\mu_1$, set
$\mathfrak r=\mathcal R_1(X)$, and define
\[
 \mathfrak a(\mathfrak r)
 =1\wedge\frac{\pi_2(\mathfrak r)}{\pi_1(\mathfrak r)}.
\]
Take $U$ uniform on $[0,1]$, independently of $X$,
and define
$\mathcal A=\{U\le\mathfrak a(\mathfrak r)\}$.
On $\mathcal A$, set the target partition
$\mathfrak r'=\mathfrak r$.
On $\mathcal A^c$, sample $\mathfrak r'$ with
probabilities proportional to
$(\pi_2(\mathfrak r')-\pi_1(\mathfrak r'))_+$.
Finally, conditional on $(X,U,\mathfrak r')$,
sample the target bridge collection $Y$ with law
$\mu_2(\,\cdot\mid\mathcal R_2=\mathfrak r')$.

The total mass assigned to any target partition
$\mathfrak r'$ is
\[
 \min\{\pi_1(\mathfrak r'),\pi_2(\mathfrak r')\}
 +(\pi_2(\mathfrak r')-\pi_1(\mathfrak r'))_+
 =\pi_2(\mathfrak r').
\]
Thus $Y$ has law $\mu_2$, and its sampling rule gives
\eqref{eq:partition-completion}.
For admissible $\mathfrak r$, \eqref{eq:partition-ratio}
gives $1-\mathfrak a(\mathfrak r)\le\theta_K$, proving
\eqref{eq:partition-rejection}.
\end{proof}

We next control the chemical lengths of target bridges
selected using the entire source configuration.
Write $D_K^i$ for the graph distance
between the endpoints of bridge $i$ in its own trace;
in particular, $D_K^i(Y)$ denotes this distance
for target bridge $i$. Recall the chemical speed
$a$ from \eqref{eq:lazy-chemical-speed}.

\begin{corollary}[Costs of selected bridges]
\label{cor:selected-bridge-costs}
Under the coupling of
Theorem~\ref{thm:partition-source-coupling}, assign to
each label $i$ a nonnegative integer $n_i(X)$ that
may depend on the entire source collection
$X=(X_j^1)_{j\in\mathsf I}$.
In applications, $n_i(X)$ is the number of uses of
target bridge $i$.
Set $N(X)=\sum_i n_i(X)<\infty$ and assume
$q_2+m_0\delta_2+\zeta_K\le1/2$.
There exist $\eta_1>0$ and $c_{1,m_0}<\infty$ such
that, for all sufficiently large $K$, the following
conditional bounds hold on the event that
$\mathcal R_1(X)$ is admissible and
$|b_i^2-a_i^2|\le cH$ whenever $n_i(X)>0$:
\begin{align}
 \mathbb E \!\left[
   \sum_i n_i(X)(D_K^i(Y)-aK)_+\mathbf1_{\mathcal A}
   \mid X\right]
 &\le c_{1,m_0}K^{1-\eta_1}N(X),
       \label{eq:selected-positive-cost}\\
 \mathbb E [K N(X)\mathbf1_{\mathcal A^c}\mid X]
 &\le K\theta_KN(X).
       \label{eq:selected-rejected-cost}
\end{align}
\end{corollary}

\begin{proof}
For sufficiently large $K$, the hypotheses give
$\theta_K<1$. Thus \eqref{eq:partition-completion}
yields, for any nonnegative function $W$ of the
target bridges,
\[
 \mathbb E [W(Y)\mathbf1_{\mathcal A}\mid X]
 =\mathfrak a(\mathcal R_1(X))\,
   \mu_2(W\mid\mathcal R_2=\mathcal R_1(X)).
\]
Admissibility and \eqref{eq:paired-endpoints} give
a target endpoint diameter at most $H+O(\log K)\le2H$
for each $A\in\mathcal R_1(X)$; selected singletons
have displacement at most $cH$ by hypothesis.
Applying Theorem~\ref{thm:partition-chemical-upper}
with these endpoint bounds and
$q_2+m_0\delta_2+\zeta_K\le1/2$ gives
\[
 \mu_2\bigl((D_K^i-aK)_+
       \mid\mathcal R_2=\mathcal R_1(X)\bigr)
 \le c_{1,m_0}K^{1-\eta_1}
 \qquad\text{whenever }n_i(X)>0.
\]
Since the weights $n_i(X)$ are fixed after conditioning
on $X$, multiplying by them, summing over $i$, and
using $\mathfrak a\le1$ proves
\eqref{eq:selected-positive-cost}.

The second estimate follows directly from
\eqref{eq:partition-rejection}, because $N(X)$
is determined by $X$.
\end{proof}

For disjoint bridge collections coupled independently
given the joint skeletons, these bounds also hold
after conditioning on all source bridges.

\subsection{Local limit theorems}
\label{sec:heat-kernels}

To compare connection probabilities, we will express
endpoint conditions and intersections at fixed times
as linear constraints on independent walk increments. This
subsection provides the required local limit estimates,
together with a bound on the probability that a bridge
visits a given vertex at a given time.

For the estimates concerning a single walk, we work
on $\mathbb Z^d$ with $Q=Q_1$; rotation gives the
same estimates on $\Lambda_s$. Write
$q_n(x)=Q^n(0,x)=\mathbf P_0^Q(S_n=x)$ and define
$\Lambda(\theta)=\log\sum_z e^{\theta\cdot z}Q(0,z)$.
The tilted kernel is
$Q_\theta(x,y)=e^{\theta\cdot(y-x)-\Lambda(\theta)}Q(x,y)$,
with walk law $\mathbf P_x^{Q_\theta}$ and transition
probabilities $q_n^\theta(x)=Q_\theta^n(0,x)$.
The mean and covariance of one increment under
$Q_\theta$ are $\nabla\Lambda(\theta)$ and
$\nabla^2\Lambda(\theta)$, respectively.
Fourier inversion gives
$\sup_x q_n^\theta(x)\le c_1n^{-d/2}$ uniformly
for small $\theta$. Moreover, the uniform tilted
local limit theorem \cite[Proposition~2.3.13]{LL}
gives
$q_n^\theta(n\nabla\Lambda(\theta))
\ge c_1^{-1}n^{-d/2}$
for sufficiently large $n$, provided that the mean
position $n\nabla\Lambda(\theta)$ belongs to $\mathbb Z^d$.
Without tilting, the increment covariance is
$I_d/(2d)$, and the local limit estimates of
\cite[Theorems~2.3.11--2.3.12]{LL} give
\begin{equation}\label{eq:scalar-gaussian-kernel}
 \log q_n(x)=-\frac d2\log n+c_d-\frac{d|x|^2}{n}
 +O_d(n^{-1}+|x|^4n^{-3}),\qquad |x|\le n^{5/8}.
\end{equation}

For an $n$-step bridge from $x$ to $y$ with
$|y-x|/n\le v_0$, where $v_0>0$ is sufficiently small,
choose $\theta$ with $\nabla\Lambda(\theta)=(y-x)/n$.
The tilt leaves the bridge law unchanged, so the
preceding bounds give
\begin{equation}\label{eq:finite-component-bridge-point-density}
 \mathbf{P}_{x,y}^{Q,n}(S_t=z)
 =\frac{q_t^\theta(z-x)q_{n-t}^\theta(y-z)}
        {q_n^\theta(y-x)}
 \le c_1\left(\frac{t(n-t)}n\right)^{-d/2},
 \qquad 1\le t<n.
\end{equation}

The next lemma gives a Gaussian approximation with a
relative error bound for integer linear combinations
of independent walk increments. Its proof uses
Cram\'er's exponential tilt and a local expansion at the tilted mean
\cite[Chapter~VIII]{Petrov},
\cite[Section~22]{BhattacharyaRao}.

Fix $s\in\{1,2\}$, an integer $D'\ge1$, and a finite
set $V\subset\mathbb Z^{D'}$.
Consider independent random vectors $X_1,\ldots,X_N$
with common law $Q_s(0,\cdot)$, and choose
$v_1,\ldots,v_N\in V$.
For $v=(v^{(1)},\ldots,v^{(D')})$ and $x\in\mathbb R^d$,
the notation $v\otimes x$ denotes the block vector
$(v^{(1)}x,\ldots,v^{(D')}x)\in\mathbb R^{dD'}$.
Define
\[
 \mathsf Y=\sum_{k=1}^Nv_k\otimes X_k\in\Lambda_s^{D'},
 \qquad
 \Psi(\theta)=\log\mathbb Ee^{\theta\cdot\mathsf Y},
 \qquad
 \Sigma_\theta=\nabla^2\Psi(\theta),\quad\Sigma=\Sigma_0,
\]
where $\theta\in\mathbb R^{dD'}$.
The tilted law $\mathbb P_\theta$ is defined by
$d\mathbb P_\theta/d\mathbb P
=\exp\{\theta\cdot\mathsf Y-\Psi(\theta)\}$,
and $\mathbb E_\theta$ denotes expectation under
this law. We write $\varphi_\Sigma$ for the centred
Gaussian density with covariance $\Sigma$.
For $\rho\ge1$ and $N\ge N_0\ge1$, set
\[
 \varepsilon(N,N_0,\rho)
 =\frac{N\rho^4}{N_0^4}+\frac{N\rho^2}{N_0^3}
  +\frac{N^2}{N_0^3}.
\]

\begin{lemma}[Tilted local limit theorem]
\label{lem:tilted-llt}
With the notation above, suppose that
$u_1,\ldots,u_{D'}\in V$ generate $\mathbb Z^{D'}$
and satisfy
\[
 \#\{k\in\{1,\ldots,N\}:v_k=u_j\}\ge N_0
 \quad\text{for each }j\in\{1,\ldots,D'\},
 \qquad N^{1/2}\le N_0\le N.
\]
There exist $\theta_0,\varepsilon_0,c>0$, depending
only on $d$, $D'$ and $V$, such that, whenever
$\varepsilon(N,N_0,\rho)\le\varepsilon_0$, the
following statements hold uniformly in
$O\in O(d)$, $s\in\{1,2\}$, and the choice of
$v_1,\ldots,v_N$ satisfying these assumptions.
\begin{enumerate}
\item[(a)] For $|\theta|\le\theta_0$, we have
  $cN_0I\le\Sigma_\theta\le c^{-1}NI$ and
  $\sup_x\mathbb P_\theta(\mathsf Y=x)
  \le c^{-1}(\det\Sigma_\theta)^{-1/2}$.

\item[(b)] For every $y\in\Lambda_s^{D'}$ with
  $|y|\le\rho$, there exists $\theta_y$ satisfying
  $|\theta_y|\le c^{-1}\rho/N_0$ and
  $\mathbb E_{\theta_y}\mathsf Y=y$. Moreover,
  \[
   \mathbb P_{\theta_y}(\mathsf Y=y)
   =(2\pi)^{-dD'/2}(\det\Sigma_{\theta_y})^{-1/2}
   \bigl[1+O(N^2/N_0^3)\bigr].
  \]

\item[(c)] For every $y\in\Lambda_s^{D'}$ with
  $|y|\le\rho$, we have
  $\mathbb P(\mathsf Y=y)=\varphi_\Sigma(y)
  \bigl[1+O(\varepsilon(N,N_0,\rho))\bigr]$.
\end{enumerate}
\end{lemma}

\begin{proof}
The isometry $O_s^{-1}$ on each spatial block preserves
norms and covariance determinants, so it suffices to
work with $s=1$. Write
\[
 f_\theta(t)=\mathbb E_\theta
 e^{it\cdot(\mathsf Y-\nabla\Psi(\theta))}.
\]
Each $u_j$ occurs at least $N_0$ times, the $u_j$ span
$\mathbb R^{D'}$, and the increment covariances under
small tilts are comparable to $I_d$. Hence
\[
 \Sigma=\left(\sum_kv_kv_k^T\right)\otimes I_d/(2d),
 \qquad cN_0I\le\Sigma_\theta\le CNI
\]
for $|\theta|\le\theta_0$ sufficiently small.
The probabilities of $0$ and each $\pm e_r$ stay
bounded away from zero under these tilts.
Since the $u_j\otimes e_r$ generate $\mathbb Z^{dD'}$
and each $u_j$ occurs at least $N_0$ times, for some
fixed $r_0>0$ we have
\[
 |f_\theta(t)|\le
 \begin{cases}
  e^{-c\,t^T\Sigma_\theta t},& |t|\le r_0,\\
  e^{-cN_0},&
  t\in[-\pi,\pi]^{dD'},\ |t|>r_0.
 \end{cases}
\]
Fourier inversion gives (a), using $N\le N_0^2$.

To prove (b), symmetry and boundedness of the increments
yield
\[
 \Psi(\theta)=\tfrac12\theta^T\Sigma\theta
 +O(N|\theta|^4),\qquad
 \nabla\Psi(\theta)-\Sigma\theta=O(N|\theta|^3),
\]
together with
$\|\Sigma_\theta-\Sigma\|\le CN|\theta|^2$.
For $y\in(\mathbb Z^d)^{D'}$ with $|y|\le\rho$,
the bound $N\rho^2/N_0^3\le\varepsilon_0$ ensures
that
\[
 \theta\longmapsto
 \Sigma^{-1}\bigl(y-(\nabla\Psi(\theta)-\Sigma\theta)\bigr)
\]
maps the ball $|\theta|\le C\rho/N_0$ into itself
and is a contraction there, provided that
$\varepsilon_0$ is sufficiently small.
Its fixed point $\theta_y$ satisfies
$\nabla\Psi(\theta_y)=y$ and
$|\theta_y|\le C\rho/N_0$.
Since $\rho/N_0\le\sqrt{\varepsilon_0}$, we also have
$|\theta_y|\le\theta_0$ for small enough $\varepsilon_0$.

It remains to estimate the probability at the tilted
mean. For $|t|\le r_0$, the cumulant expansion gives
\[
 f_\theta(t)=
 \exp\{-\tfrac12t^T\Sigma_\theta t
       +iT_\theta(t)+R_\theta(t)\},
\]
where $T_\theta(t)$ is a real homogeneous polynomial
of degree three in $t$, with
$|T_\theta(t)|\le CN|t|^3$, while
$|R_\theta(t)|\le CN|t|^4$ and
$|R_\theta(t)|\le C|t|^2t^T\Sigma_\theta t$.
The term linear in $T_\theta(t)$ is purely imaginary.
Thus, for sufficiently small $r_0$,
\[
 \left|\operatorname{Re}f_\theta(t)
       -e^{-t^T\Sigma_\theta t/2}\right|
 \le Ce^{-t^T\Sigma_\theta t/4}
       \bigl(N|t|^4+N^2|t|^6\bigr).
\]
Write
\[
 G_\theta=\int_{\mathbb R^{dD'}}
               e^{-t^T\Sigma_\theta t/2}\,dt
 =(2\pi)^{dD'/2}(\det\Sigma_\theta)^{-1/2}.
\]
Integrating the preceding bound and using
$\Sigma_\theta\ge cN_0I$ gives
\[
 \int_{|t|\le r_0}
 \left|\operatorname{Re}f_\theta(t)
       -e^{-t^T\Sigma_\theta t/2}\right|\,dt
 \le C G_\theta
       \left(\frac{N}{N_0^2}+\frac{N^2}{N_0^3}\right).
\]
The remaining portions of the Fourier integral and
of $G_\theta$ have total absolute value at most
$CG_\theta N^{dD'/2}e^{-cN_0}$.
Using $N_0\le N\le N_0^2$, we conclude that the
total error in replacing the Fourier integral by
$G_\theta$ is at most $CG_\theta N^2/N_0^3$.
Fourier inversion at $\theta=\theta_y$ proves (b).

For (c), the preceding expansions of $\Psi$ and
$\Sigma_\theta$ give
\[
 \theta_y\cdot y-\Psi(\theta_y)
 =\tfrac12y^T\Sigma^{-1}y+O(N\rho^4/N_0^4),
 \qquad
 \det\Sigma_{\theta_y}
 =\det\Sigma\,[1+O(N\rho^2/N_0^3)].
\]
Substituting these estimates and (b) into the tilting identity
\[
 \mathbb P(\mathsf Y=y)
 =e^{\Psi(\theta_y)-\theta_y\cdot y}
  \mathbb P_{\theta_y}(\mathsf Y=y)
\]
proves (c).
\end{proof}

\subsection{Sizes of intersection components}
\label{sec:component-poissonization}

We now estimate the probability that many labels
belong to components of size at least two.
Together with the bounds on $q$ and $\delta$ in
\eqref{eq:q-delta-bounds}, this will allow us to
choose the cutoff $m_0$ in
Section~\ref{sec:global-parameters}.
Throughout this subsection, we work on a single
lattice and omit the index $s$.

\begin{lemma}[Labels in nontrivial components]
\label{lem:component-intensities}
Let $N_{\mathrm{nt}}=\sum_{A\in\mathcal R}|A|$
be the number of labels belonging to nontrivial
components. For each fixed $m_0\ge2$, if
$q+\delta\le1$, then
\begin{equation}\label{eq:active-index-tail}
 \mathbb P(N_{\mathrm{nt}}\ge m_0)
 \le c_{m_0}(q+\delta)^{m_0/2}.
\end{equation}
\end{lemma}

\begin{proof}
If $\mathcal G[A]$ is connected and $|A|=m\ge2$,
its labels can be ordered as $i_1,\ldots,i_m$
so that $h_{i_1i_2}=1$ and, for each $r\ge3$,
$h_{i_ji_r}=1$ for at least one $j<r$.
Fix the paths $x_{i_1},\ldots,x_{i_{m-1}}$ of
the first $m-1$ bridges. Integrating over the path
of the last bridge with law $\mu_{i_m}$ and
summing over its possible labels gives
\[
 \sum_{i_m\notin\{i_1,\ldots,i_{m-1}\}}
 \mu_{i_m}\bigl(
   \exists j<m:\ h_{i_ji_m}(x_{i_j},X_{i_m})=1
 \bigr)
 \le(m-1)\delta,
\]
by a union bound and the definition of $\delta$.
Repeating this argument for the bridges in positions
$m,m-1,\ldots,3$, and then summing over the ordered
first pair, whose total intersection probability is
$2q$, yields
\[
 \sum_{\substack{A\subset\mathsf I\\ |A|=m}}
       \mu_A(\mathcal C_A)
 \le 2(m-1)!\,q\,\delta^{m-2},
 \qquad 2\le m\le m_0.
\]

On $\{N_{\mathrm{nt}}\ge m_0\}$, take whole nontrivial
components until the next would bring their total to
at least $m_0$. If the chosen components contain $v_0$
labels, take a connected subset of size
$\max\{2,m_0-v_0\}$ from the next component.
Such a subset exists by the ordering above.
This gives disjoint connected sets
$A_1,\ldots,A_r$ with $2\le|A_j|\le m_0$ and total size
$v\in\{m_0,m_0+1\}$.

For fixed sizes $m_1,\ldots,m_r$, it follows from
a union bound over disjoint label sets, independence
of their bridge collections, and the preceding
connectedness estimate that the probability of
finding such sets is at most
\[
 c_{m_0}\prod_{j=1}^r q\delta^{m_j-2}
 \le c_{m_0}(q+\delta)^{v-r}
 \le c_{m_0}(q+\delta)^{m_0/2}.
\]
Here $v=\sum_jm_j$ and $r\le v/2$, so
$v-r\ge m_0/2$; the last inequality also uses
$q+\delta\le1$.
Summing over the finitely many possible size lists
completes the proof.
\end{proof}

For the bridge collections used in
Section~\ref{sec:global-coupling}, both $q$ and
$\delta$ are bounded by positive powers of $u$.
Indeed, consider a collection of
$n\le c_1(u/K)H^d$ bridges, each with endpoint
displacement at most $c_1H$.
As $H/K=o(1)$, applying
\eqref{eq:finite-component-bridge-point-density}
to bridge $j$ and summing over the two intersection
times gives, for each fixed path $x_i$,
\[
 \mu_j\bigl(h_{ij}(x_i,X_j)=1\bigr)
 \le\sum_{p,t=\ell}^{K-\ell}
          \mu_j\bigl(X_j(t)=x_i(p)\bigr)
 \le c_1K^2\ell^{-d/2}.
\]
Consequently,
\begin{equation}\label{eq:q-delta-bounds}
\begin{aligned}
 \delta&\le c_1nK^2\ell^{-d/2}
        \le c_1uK^{1+3d\sigma/2},\\
 q&\le c_1n^2K^2\ell^{-d/2}
    \le c_1u^2K^{d/2+5d\sigma/2}.
\end{aligned}
\end{equation}
With $K=\lceil u^{-3/(d-1)}\rceil$, both bounds tend
to zero as positive powers of $u$ for $d\ge5$ and
$\sigma=10^{-3}$.

\subsection{Connection probabilities on the two lattices}
\label{sec:finite-component-rotation}
\label{sec:contact-trees}

We compare connection probabilities on the two lattices,
as needed in the proof of
Theorem~\ref{thm:partition-source-coupling}.

\begin{theorem}[Comparison of connection probabilities]
\label{thm:finite-component-rotation}
\label{prop:polynomial-component-rotation}
There exist $\eta>0$ and $c_{m_0}<\infty$ such that,
for all sufficiently large $K$ and every
$A\subset\mathsf I$ with $2\le |A|\le m_0$ whose
source endpoints have diameter at most $H$, we have
\[
 \left|\frac{\kappa_2(A)}{\kappa_1(A)}-1\right|
 \le c_{m_0}K^{-\eta}.
\]
The bound is uniform in $O\in O(d)$ and in the paired
endpoints satisfying \eqref{eq:paired-endpoints}.
\end{theorem}

\begin{proof}
\step{Overview.}
Fix $A$ with $m=|A|\le m_0$ and identify its labels
with $\{1,\ldots,m\}$. For $s\in\{1,2\}$, put
\[
 F_s=\kappa_s(A)\prod_{i=1}^m q_K^s(a_i^s,b_i^s).
\]
Thus $F_s$ is the probability that independent walks reach
the prescribed endpoints and their middle portions form a
connected intersection graph. Summing over all trees with
marked intersections counts each such realization with
multiplicity; let $Z_s$ denote the resulting sum of
probabilities, defined in Step~3.
We show that
$F_s=\chi_{d,n_{\mathrm c}}^{m-1}Z_s(1+O(K^{-\eta}))$,
where the common positive factor $\chi_{d,n_{\mathrm c}}$,
defined in Step~5, accounts for repeated contacts near
each marked intersection. We then use Gaussian approximations
to compare $Z_s$ and the endpoint probabilities on the two lattices.
All error exponents below depend only on $d$ and $\sigma$;
$m_0$ affects only the constants and the threshold for $K$.

\step{Step 1: Gaussian approximation for marked trees.}
Fix $s\in\{1,2\}$ and use $O_s^{-1}$ to identify
$\Lambda_s$ with $\mathbb Z^d$. We omit $s$ temporarily.
Let $\mathfrak t$ be a tree on $\{1,\ldots,m\}$.
Orient its edges and let $\mathsf C\in\mathbb Z^{(m-1)\times m}$
be its incidence matrix: the row for $e=i\to j$ is
$e_i^T-e_j^T$, where $e_i$ is the $i$th coordinate
vector of $\mathbb R^m$. For each incidence $(i,e)$, choose
$t_{i,e}\in I_K:=[\ell,K-\ell]\cap\mathbb Z$.
Times on the same walk may coincide.

For independent walks $S_i$ starting at $a_i$, define
\[
 \begin{aligned}
 \mathsf Y&=\left(
 (S_i(K)-a_i)_{i=1}^m,
 \bigl(S_i(t_{i,e})-a_i-S_j(t_{j,e})+a_j\bigr)_{e=i\to j}
 \right),\\
 y&=\left((b_i-a_i)_{i=1}^m,(a_j-a_i)_{e=i\to j}\right).
 \end{aligned}
\]
Then $F_{\mathfrak t}(\mathbf t;\mathbf a,\mathbf b)
:=\mathbb P(\mathsf Y=y)$ is the probability that
the walks end at $b_i$ and meet at the chosen pairs of times.
Put $\Sigma=\operatorname{Cov}(\mathsf Y)$ and
$\varphi_{\mathfrak t}(\mathbf t;\mathbf a,\mathbf b)
=\varphi_\Sigma(y)$. We claim that, uniformly in these data,
\begin{equation}\label{eq:gaussian-tree-approximation}
 F_{\mathfrak t}=\varphi_{\mathfrak t}
 (1+O_{m,d}(\varepsilon_{\mathrm{gauss}})),\qquad
 \varepsilon_{\mathrm{gauss}}
 =\frac{KH^4}{\ell^4}+\frac{KH^2}{\ell^3}+\frac{K^2}{\ell^3}
 =O(K^{-1+8\sigma}).
\end{equation}

Each increment of walk $i$ has a coefficient in a fixed
finite subset of $\mathbb Z^{2m-1}$. Its first $\ell$
increments have coefficient $v_i=(e_i,\mathsf Ce_i)$,
and its last $\ell$ increments have coefficient $w_i=(e_i,0)$.
The vectors $w_1,\ldots,w_m$ and any $m-1$ of the $v_i$
form a basis of $\mathbb Z^{2m-1}$, because each maximal
minor of $\mathsf C$ is $\pm1$. Each basis vector occurs
at least $\ell$ times, $\sqrt{mK}\le\ell$, and
$|y|\le c_{1,m}H$, since both endpoint diameters are $O(H)$.
Lemma~\ref{lem:tilted-llt}(c), with $D'=2m-1$,
$N=mK$, $N_0=\ell$ and $\rho=c_{1,m}H$,
gives \eqref{eq:gaussian-tree-approximation}, because
$\varepsilon(mK,\ell,c_{1,m}H)\le c_m\varepsilon_{\mathrm{gauss}}$.
Part~(a) of Lemma~\ref{lem:tilted-llt} also gives
$c_{m,d}\ell I\le\Sigma\le c_{1,m,d}KI$.

\step{Step 2: regularity in the intersection times.}
Regard $\Sigma$ as a continuous, piecewise linear function of
the meeting times. Its one-sided derivatives satisfy
$\|\partial_t\Sigma\|\le c_{m,d}$, including at coincident times.
Together with $|y|\le c_{m,d}H$ and $\Sigma\ge c_{m,d}\ell I$,
this gives
\begin{equation}\label{eq:contact-time-regularity}
 \begin{aligned}
 |\partial_t\log\varphi_{\mathfrak t}|
 &=\frac12\left|-\operatorname{tr}(\Sigma^{-1}\partial_t\Sigma)
       +y^T\Sigma^{-1}(\partial_t\Sigma)\Sigma^{-1}y\right|\\
 &\le\omega_K:=c_{m,d}(\ell^{-1}+H^2\ell^{-2}).
 \end{aligned}
\end{equation}
Fix an integer $q\ge0$ and all but one meeting time.
Write $f(t)=\varphi_{\mathfrak t}(\mathbf t)$ and let
$t_*$ maximize $f$ on $I_K$.
Since $\omega_K|I_K|\to\infty$,
\eqref{eq:contact-time-regularity} gives at least
$c/\omega_K$ times near $t_*$ with $f(t)\ge cf(t_*)$.
For any interval $J\subset I_K$ with $|J|\le2q+1$, it follows that
\[
 \sum_{t\in I_K}f(t)\ge c\omega_K^{-1}f(t_*),\qquad
 \frac{\sum_{t\in J}f(t)}{\sum_{t\in I_K}f(t)}
 \le\min\{1,c_1(q+1)\omega_K\}.
\]
Summing over the remaining times gives the same bound
for the fraction of the total weight with
$|t_{i,e}-t_{i,f}|\le q$, or with $t_{i,e}$ within $q$
of an endpoint of $I_K$. By
\eqref{eq:gaussian-tree-approximation}, the bounds also
hold with $F_{\mathfrak t}$ in place of $\varphi_{\mathfrak t}$,
up to a factor $1+O(\varepsilon_{\mathrm{gauss}})$.

\step{Step 3: expansion over spanning trees.}
For a realization of the bridges, let $\mathcal G$ be
their intersection graph and put
\[
 N_e=\sum_{t,r\in I_K}\mathbf1_{\{X_i(t)=X_j(r)\}}
 \quad(e=\{i,j\}).
\]
Let $\tau_{\mathrm{sp}}(\mathcal G)$ be the number of
spanning trees of $\mathcal G$. To count each connected
realization once, we use the identity
\begin{equation}\label{eq:finite-component-witness-weight}
 \mathbf1_{\{\mathcal G\text{ connected}\}}
 =\sum_{\mathfrak t\subset\mathcal G}
   \sum_{\substack{\mathbf t\in I_K^{2m-2}\\
          X_i(t_{i,e})=X_j(t_{j,e}),\ e=\{i,j\}\in\mathfrak t}}
   \frac1{\tau_{\mathrm{sp}}(\mathcal G)\prod_{e\in\mathfrak t}N_e}.
\end{equation}
Each inner sum has $\prod_eN_e$ terms, and the outer sum
is empty when $\mathcal G$ is disconnected. Write
$w_{\mathfrak t}=(\tau_{\mathrm{sp}}(\mathcal G)
\prod_{e\in\mathfrak t}N_e)^{-1}$ when
$\mathfrak t\subset\mathcal G$, and $w_{\mathfrak t}=0$
otherwise. Thus $0\le w_{\mathfrak t}\le1$.

A set of marks $M=(\mathfrak t,\mathbf t,\mathbf z)$
consists of a tree, a meeting time for each incidence
and an intersection position $z_e$ for each edge.
Cut each walk at its marked times, assigning position
$z_e$ to the two cuts associated with edge $e$.
Let $\mathfrak B(M)$ be the resulting $3m-2$ segments,
with durations $n_{\mathfrak b}$ and endpoints
$x_{\mathfrak b},y_{\mathfrak b}$. The Markov property gives
\[
 W_s(M)=\prod_{\mathfrak b\in\mathfrak B(M)}
       q_{n_{\mathfrak b}}^s(x_{\mathfrak b},y_{\mathfrak b}),
 \qquad q_0^s(x,y)=\mathbf1_{\{x=y\}}.
\]
For $W_s(M)>0$, let $\mathbb P_s(\cdot\mid M)$ be
the conditional product law of these bridges, and let
$\mathbb E_s[\cdot\mid M]$ be its expectation.
Omitting zero terms, we have
\[
 \begin{aligned}
 Z_s&=\sum_{\mathfrak t}\sum_{\mathbf t\in I_K^{2m-2}}
             \sum_{\mathbf z\in\Lambda_s^{m-1}}W_s(M)
     =\sum_{\mathfrak t,\mathbf t}F_{\mathfrak t}^s(\mathbf t),\\
 F_s&=\sum_M W_s(M)\,\mathbb E_s[w_{\mathfrak t}\mid M].
 \end{aligned}
\]
For a set $B$ of marks, $Z_s(B)$ denotes the first sum
restricted to $M\in B$.

\step{Step 4: restricting the marks.}
Let $\mathscr B_1,\mathscr B_2,\mathscr B_3$ be the sets of
marks satisfying, respectively,
\[
\begin{array}{ll}
\mathscr B_1:&
 |t_{i,e}-t_{i,f}|<k\text{ for some }i\text{ and distinct }e,f\ni i,\\
 &\text{or }\operatorname{dist}(t_{i,e},\{\ell,K-\ell\})\le n_{\mathrm c}
             \text{ for some }(i,e);\\
\mathscr B_2:& |z_e-a_1|>c_{\mathrm{win}}H\text{ for some }e;\\
\mathscr B_3:& |z_e-z_f|\le8n_{\mathrm c}\text{ for some }e\ne f.
\end{array}
\]
We show that the total weight of these marks is
$Z_s(\mathscr B_1\cup\mathscr B_2\cup\mathscr B_3)
=O(K^{-\eta})Z_s$. Call the times good when $M\notin\mathscr B_1$.

\emph{(a) Times.} Step~2 gives
\[
 \frac{Z_s(\mathscr B_1)}{Z_s}
 \le c_{1,m_0}(k+n_{\mathrm c}+1)(\ell^{-1}+H^2\ell^{-2})
 =O(K^{-4\sigma}).
\]

\emph{(b) Positions outside the window.}
Put $\beta_m=(2m-1)d/2$. The two end segments of each
walk have duration at least $\ell$. The segment adjacent
to $a_1$ and all internal segments form a tree rooted at
$a_1$. The other $2m-1$ kernels are at most
$c_1\ell^{-d/2}$. Summing the kernels of the rooted tree
over the intersection positions gives
\[
 \sum_{\mathbf z}W_s(M)\le c_{1,m_0}\ell^{-\beta_m},
 \qquad Z_s\le c_{1,m_0}K^{2m-2}\ell^{-\beta_m}.
\]
For a lower bound, fix a tree and choose the times in
intervals of length $c_{m_0}K$, separated from one another
and from $0,K$ by $c_{m_0}K$. Choose the positions in
disjoint balls of radius $c_{m_0}\sqrt K$ at distance
at most $c_{1,m_0}\sqrt K$ from $a_1$. Each kernel is
at least $c_{m_0}K^{-d/2}e^{-c_{1,m_0}H^2/K}$, so
\begin{equation}\label{eq:finite-component-central-lower}
 Z_s\ge c_{m_0}K^{2m-2-\beta_m}e^{-c_{1,m_0}H^2/K}.
\end{equation}
Along a path of the tree rooted at $a_1$, the total
duration is at most $mK$. The exponential Markov inequality and
\eqref{eq:finite-component-central-lower} therefore give
\[
 \frac{Z_s(\mathscr B_2)}{Z_s}
 \le c_{1,m_0}(K/\ell)^{\beta_m}
   e^{-(c_{m_0}c_{\mathrm{win}}^2-c_{1,m_0})H^2/K}
 =O(e^{-c_{m_0}K^{2\sigma}}).
\]
Here $c_{\mathrm{win}}$ is fixed sufficiently large,
with the same value for both lattices.

\emph{(c) Nearby intersections.}
For good times, every segment has duration at least $k$.
Inside the window, \eqref{eq:scalar-gaussian-kernel}
approximates each kernel by its Gaussian density with
relative error
\[
 \varepsilon_{\mathrm{pos}}
 =O_{m_0}(k^{-1}+H^4/k^3)=O(K^{-1+28\sigma});
 \qquad c_{\mathrm{win}}H=o(k^{5/8}).
\]
With the original endpoints fixed, normalize the product
of Gaussian kernels over $\mathbf z\in\mathbb R^{d(m-1)}$.
Write $\varphi_{\mathbf t}^{\mathrm{pos}}$ for this density,
with mean $\mathbf m$ and covariance $\mathsf V$.
Its precision is $\mathsf L\otimes I_d$, where
$\mathsf L$ is the Dirichlet Laplacian on the internal
vertices, with conductances $2d/n_{\mathfrak b}$.
Since this tree has bounded size and
$k\le n_{\mathfrak b}\le K$, we have
\[
 c_{m_0}kI\le\mathsf V\le c_{1,m_0}KI.
\]
Each mean position lies in the convex hull of the original
endpoints. Poisson summation and Gaussian tail bounds give
\[
 \begin{aligned}
 \sum_{\mathbf z\in\Lambda_s^{m-1}}
       \varphi_{\mathbf t}^{\mathrm{pos}}(\mathbf z)
 &=1+O_{m_0}(e^{-c_{m_0}k}),\\
 \sum_{\max_e|z_e-a_1|>c_{\mathrm{win}}H}
       \varphi_{\mathbf t}^{\mathrm{pos}}(\mathbf z)
 &=O(e^{-c_{m_0}K^{2\sigma}}).
 \end{aligned}
\]
The first bound is uniform in the mean and $O\in O(d)$,
since $\Lambda_s^*=\Lambda_s$ has covolume one.
The second follows from the covariance bounds and
$H^2/K=K^{2\sigma}$.

For $e\ne f$, the change $(z_e,z_f)\mapsto(z_e-z_f,z_f)$
preserves the lattice and its covolume. The marginal density
$\varphi_{e-f}$ of $z_e-z_f$ is at most
$c_{1,m_0}k^{-d/2}$, and the conditional covariance of
the remaining coordinates is at least $c_{m_0}kI$. Poisson summation
for these conditional densities gives
\[
 \begin{aligned}
 \sum_{|z_e-z_f|\le8n_{\mathrm c}}
       \varphi_{\mathbf t}^{\mathrm{pos}}(\mathbf z)
 &=(1+O(e^{-c_{m_0}k}))
       \sum_{\substack{h\in\Lambda_s\\|h|\le8n_{\mathrm c}}}
                       \varphi_{e-f}(h)\\
 &\le c_{1,m_0}(n_{\mathrm c}+1)^d k^{-d/2}.
 \end{aligned}
\]
Combining these bounds with the kernel approximation
inside the window and part~(b) gives
\[
 \frac{Z_s(\mathscr B_3\setminus\mathscr B_1)}{Z_s}
 \le c_{1,m_0}(n_{\mathrm c}+1)^d k^{-d/2}
      +O(K^{-1+28\sigma})+O(e^{-c_{m_0}K^{2\sigma}}).
\]
Thus the excluded marks contribute $O(K^{-\eta})Z_s$
to both $Z_s$ and $F_s$, since $0\le w_{\mathfrak t}\le1$.

\step{Step 5: the local intersection factor.}
Fix $M\notin\mathscr B_1\cup\mathscr B_2\cup\mathscr B_3$.
For each incidence $(i,e)$, let
$J_{i,e}=[t_{i,e}-n_{\mathrm c},t_{i,e}+n_{\mathrm c}]\cap\mathbb Z$.
These intervals lie in $I_K$ and are disjoint on each walk.
Let $\mathcal E_{\mathrm{ext}}$ be the event that
\[
 \exists i<j,\ t,r\in I_K:\quad
 X_i(t)=X_j(r),\qquad
 (t,r)\notin
 \bigcup_{\substack{e=\{i,j\}\in\mathfrak t}}
                      J_{i,e}\times J_{j,e}.
\]
Conditional on $M$, the segments are independent bridges
whose displacements divided by their durations are at most
$c_{1,m_0}H/k=o(1)$. For segments $U,V$ on distinct
original walks, write $n,n'$ for their durations and
$p\in[0,n]$, $q\in[0,n']$ for the times measured from
their respective starting points. Put
$v(p)=\min(p,n-p)$, $w(q)=\min(q,n'-q)$.
By \eqref{eq:finite-component-bridge-point-density},
\[
 \mathbb P_s(U_p=V_q\mid M)
 \le c_{1,m_0}(1+v(p)+w(q))^{-d/2}.
\]
If $v(p),w(q)\le n_{\mathrm c}$, both points are within
$n_{\mathrm c}$ steps of marked intersections: times in
$I_K$ are at least $\ell>n_{\mathrm c}$ steps from $0$ and $K$.
Distinct
marks give $|U_p-V_q|>8n_{\mathrm c}-2n_{\mathrm c}>0$;
the same mark puts the meeting in $J_{i,e}\times J_{j,e}$.
Thus a meeting in $\mathcal E_{\mathrm{ext}}$ requires
$\max\{v(p),w(q)\}>n_{\mathrm c}$.
Summing the point probability bound gives
\begin{equation}\label{eq:finite-component-extra-contact}
 \mathbb P_s(\mathcal E_{\mathrm{ext}}\mid M)
 \le c_{1,m_0}\sum_{\substack{a,b\ge0\\\max(a,b)>n_{\mathrm c}}}
           (1+a+b)^{-d/2}
 \le c_{1,m_0}n_{\mathrm c}^{-(d-4)/2}.
\end{equation}

For $e=\{i,j\}$, put
$N_{n_{\mathrm c},e}=\sum_{t\in J_{i,e},\,r\in J_{j,e}}
\mathbf1_{\{X_i(t)=X_j(r)\}}$.
On $\mathcal E_{\mathrm{ext}}^c$, we have
$\mathcal G=\mathfrak t$, $\tau_{\mathrm{sp}}(\mathcal G)=1$
and $N_e=N_{n_{\mathrm c},e}$. Since
$0\le w_{\mathfrak t}\le\prod_eN_{n_{\mathrm c},e}^{-1}\le1$,
\[
 0\le\mathbb E_s\left[\prod_eN_{n_{\mathrm c},e}^{-1}
                         -w_{\mathfrak t}\mid M\right]
 \le c_{1,m_0}n_{\mathrm c}^{-(d-4)/2}.
\]

Read the $n_{\mathrm c}$ steps on either side of each
marked time away from the intersection. This gives four
arms from each $z_e$. Relative to the product law of
independent $Q_s$-walks of length $n_{\mathrm c}$ from
these positions, their law conditional on $M$ has density
\[
 \prod_{\mathfrak b\in\mathfrak B(M)}
 \frac{q_{n'_{\mathfrak b}}^s(x'_{\mathfrak b},y'_{\mathfrak b})}
      {q_{n_{\mathfrak b}}^s(x_{\mathfrak b},y_{\mathfrak b})}
\]
where primes denote the durations and endpoints of
the portions left after removing the arms. For one ratio, write $n'=n-r$ and
$y'-x'=z+\delta$, where $z=y-x$. Then
$|\delta|,r\le2n_{\mathrm c}$, $n-r\ge k/2$, $|z|\le c_{m_0}H$, and
\[
 \left|\frac{|z+\delta|^2}{n-r}-\frac{|z|^2}n\right|
 \le c_{m_0}\left(\frac{n_{\mathrm c}H+n_{\mathrm c}^2}k
                 +\frac{n_{\mathrm c}H^2}{k^2}\right).
\]
Since $r/n\le2n_{\mathrm c}/k$, it follows from
\eqref{eq:scalar-gaussian-kernel} that
the density is $1+O(\varepsilon_{\mathrm{loc}})$, uniformly
over the arm paths, where
\[
 \varepsilon_{\mathrm{loc}}
 =k^{-1}+H^4/k^3+n_{\mathrm c}H/k+n_{\mathrm c}^2/k
                    +n_{\mathrm c}H^2/k^2=O(K^{-c}).
\]

Let $S,\widetilde S$ be independent walks on
$[-n_{\mathrm c},n_{\mathrm c}]$, each formed from two
independent arms with kernel $Q_s$ from $0$, and define
\[
 N_{n_{\mathrm c}}=\sum_{|r|,|t|\le n_{\mathrm c}}
       \mathbf1_{\{S_r=\widetilde S_t\}},\qquad
 \chi_{d,n_{\mathrm c}}=\mathbb E(N_{n_{\mathrm c}}^{-1}).
\]
Since $N_{n_{\mathrm c}}\ge1$, the heat kernel bound
and Jensen's inequality give
\[
 \mathbb E N_{n_{\mathrm c}}
 \le c_1\sum_{a,b\ge0}(1+a+b)^{-d/2}<\infty,
 \qquad c_d\le(\mathbb E N_{n_{\mathrm c}})^{-1}
                  \le\chi_{d,n_{\mathrm c}}\le1.
\]
Under $O_s^{-1}$, each arm has kernel $Q_1$, so
$\chi_{d,n_{\mathrm c}}$ is the same on both lattices.
Independence under the product law and the density
comparison give
\[
 \mathbb E_s[w_{\mathfrak t}\mid M]
 =\chi_{d,n_{\mathrm c}}^{m-1}
   +O_{m_0}\bigl(\varepsilon_{\mathrm{loc}}
                       +n_{\mathrm c}^{-(d-4)/2}\bigr).
\]
Summing over $M$ in the identity for $F_s$ in Step~3,
and including the $O(K^{-\eta})Z_s$ contribution of
the excluded marks, proves
\begin{equation}\label{eq:polynomial-window-connected-kernel}
 F_s=\chi_{d,n_{\mathrm c}}^{m-1}Z_s(1+O_{m_0}(K^{-\eta})).
\end{equation}

\step{Step 6: comparison of the lattices.}
For each tree and time tuple, the Gaussian covariance
has the form $\Gamma(\mathbf t)\otimes I_d$ and is
unchanged by a common rotation of the spatial coordinates.
We may therefore compare the two Gaussian densities
in the same physical coordinates. Their constraint
vectors satisfy $|y_s|\le c_{m_0}H$ and
$|y_2-y_1|\le c_{m_0}\log K$. Since $\Sigma\ge c_{m_0}\ell I$,
\[
 \left|\log\frac{\varphi_{\mathfrak t}^2}
                         {\varphi_{\mathfrak t}^1}\right|
 =\frac12\left|y_2^T\Sigma^{-1}y_2-y_1^T\Sigma^{-1}y_1\right|
 \le c_{m_0}\frac{H\log K+(\log K)^2}{\ell}.
\]
Together with \eqref{eq:gaussian-tree-approximation},
this yields $Z_2/Z_1=1+O_{m_0}(K^{-\eta})$.
The same endpoint comparison in
\eqref{eq:scalar-gaussian-kernel} gives
\[
 \frac{\prod_iq_K^2(a_i^2,b_i^2)}
      {\prod_iq_K^1(a_i^1,b_i^1)}=1+O_{m_0}(K^{-\eta}).
\]
Combining these estimates with
\eqref{eq:polynomial-window-connected-kernel} proves the theorem.
\end{proof}

\subsection{Point probabilities at middle times}
\label{sec:middle-point}

We next bound the probability that a bridge visits a given
vertex at a middle time, conditional on its group being
connected. The bound will control intersections between
distinct connected groups in the proof of
Theorem~\ref{thm:partition-source-coupling}.

\begin{lemma}[Conditional point probability bound]
\label{lem:middle-point-density}
Let $A$ be a group of $m=|A|\le m_0$ bridges whose
endpoints have diameter at most $H$. Fix $s\in\{1,2\}$
and write $\mu=\mu_A^s$, omitting the lattice index
from the bridge notation. Then
\[
 \sup_{i\in A,\;t\in[\ell,K-\ell],\;z\in\Lambda_s}
 \mu\{X_i(t)=z\mid\mathcal C_A\}\le c_{1,m_0}\ell^{-d/2}.
\]
When $m=1$, the same bound holds without conditioning.
\end{lemma}

\begin{proof}
For $m=1$, the bound follows from
\eqref{eq:finite-component-bridge-point-density}.
For $m\ge2$, identify $A$ with $\{1,\ldots,m\}$ and fix
a spanning tree and its marked times. Use the independent
walks $S_j$ and the endpoint and meeting constraints
$\mathsf Y=y$ from Step~1 of the proof of
Theorem~\ref{thm:finite-component-rotation}.
For fixed $i\in A$ and $t\in[\ell,K-\ell]$, add
$Z=S_i(t)-a_i$. The first and last $\ell$ increments
of walk $j$ have coefficient vectors
$(e_j,\mathsf Ce_j,\mathbf1_{\{j=i\}})$ and $(e_j,0,0)$
in $(\mathsf Y,Z)$. These $2m$ vectors form a basis of
$\mathbb Z^{2m}$, since $\det\binom{\mathsf C}{e_i^T}=\pm1$.
Thus $(\mathsf Y,Z)$ satisfies the hypotheses of
Lemma~\ref{lem:tilted-llt} with
$D'=2m$, $N=mK$, $N_0=\ell$ and $\rho=c_{m,d}H$.

Let $\theta_y$ be the tilt for $\mathsf Y$ from
Lemma~\ref{lem:tilted-llt}(b). Under the tilt $(\theta_y,0)$,
write $\Sigma_y$ and $\widehat\Sigma_y$ for the covariances
of $\mathsf Y$ and $(\mathsf Y,Z)$. Since
$|\theta_y|=O(H/\ell)=o(1)$, part~(a) of
Lemma~\ref{lem:tilted-llt} gives
$\widehat\Sigma_y\ge c_{m,d}^{-1}\ell I$.
Write
\[
 \widehat\Sigma_y=
 \begin{pmatrix}\Sigma_y&\mathsf B\\
                 \mathsf B^T&\mathsf D\end{pmatrix},
 \qquad \mathsf S_y=\mathsf D-\mathsf B^T\Sigma_y^{-1}\mathsf B.
\]
The Schur complement identity \cite[Section~0.8.5]{HornJohnson}
gives $\det\widehat\Sigma_y=\det\Sigma_y\det\mathsf S_y$,
and, for $v\in\mathbb R^d$,
\[
 v^T\mathsf S_yv
 =\inf_w\binom{w}{v}^{\!T}\widehat\Sigma_y\binom{w}{v}
 \ge c_{m,d}^{-1}\ell|v|^2.
\]
The tilt leaves the conditional law given $\mathsf Y=y$
unchanged. The joint point bound in
Lemma~\ref{lem:tilted-llt}(a) and the lower bound at the
mean in part~(b) give
\[
 \mathbb P(Z=z\mid\mathsf Y=y)
 =\frac{\mathbb P_{\theta_y}(\mathsf Y=y,Z=z)}
        {\mathbb P_{\theta_y}(\mathsf Y=y)}
 \le c_{m,d}(\det\mathsf S_y)^{-1/2}
 \le c_{m,d}\ell^{-d/2}.
\]
We now sum over the spanning trees and marked times.
The weights in \eqref{eq:finite-component-witness-weight}
are at most one, and
\eqref{eq:polynomial-window-connected-kernel} gives
$F_s\ge c_{m_0}^{-1}Z_s$. Thus
\[
 \mu\{X_i(t)=z\mid\mathcal C_A\}
 \le\frac{\sum_{\mathfrak t,\mathbf t}
       \mathbb P(\mathsf Y=y,Z=z-a_i)}{F_s}
 \le c_{m,d}\ell^{-d/2}\frac{Z_s}{F_s}
 \le c_{1,m_0}\ell^{-d/2},
\]
where $\mathsf Y,y$ correspond to $(\mathfrak t,\mathbf t)$.
\end{proof}

\begin{corollary}[Intersections between groups]
\label{cor:between-groups}
Consider independent groups, each conditioned to be
connected, with at most $m_0$ labels in total and
endpoint diameter at most $H$ within each group.
Then the probability that bridges from two distinct
groups intersect at middle times is at most
$\zeta_K=c_{1,m_0}K^2\ell^{-d/2}$, uniformly in
the separation between the groups.
\end{corollary}

\begin{proof}
Let $\mathcal C=\bigcap_\alpha\mathcal C_{A_\alpha}$.
Conditional on $\mathcal C$, the groups remain independent.
For $i\in A_\alpha$, $j\in A_\beta$ with $\alpha\ne\beta$,
and middle times $t,t'$, Lemma~\ref{lem:middle-point-density}
gives
\[
 \begin{aligned}
 \mathbb P(X_i(t)=X_j(t')\mid\mathcal C)
 &=\sum_{z\in\Lambda_s}
   \mu_{A_\alpha}^s(X_i(t)=z\mid\mathcal C_{A_\alpha})
   \mu_{A_\beta}^s(X_j(t')=z\mid\mathcal C_{A_\beta})\\
 &\le c_{1,m_0}\ell^{-d/2}.
 \end{aligned}
\]
Summing over at most $m_0^2(K+1)^2$ choices of
$(i,j,t,t')$ gives $\zeta_K$.
\end{proof}

\subsection{Chemical lengths under intersection conditioning}
\label{sec:conditional-chemical-error}

We now bound the expected positive excess of a bridge's
chemical length over $aK$, first without intersection
conditioning and then conditional on the connectivity
of its group or on the full component partition, as
needed in Corollary~\ref{cor:selected-bridge-costs}.
The estimate for a single bridge uses
Proposition~\ref{prop:poly-prefix-tail} from
Section~\ref{sec:walk-estimates}, whose proof does not
depend on the present section.

For an unconditioned lazy walk $S$, write, as in
Section~\ref{sec:cut-increments},
\[
 \mathfrak d_N=\max_{0\le i\le j\le m\le N}
 \bigl|d_{\mathcal H_S[0,m]}(S_i,S_j)-a(j-i)\bigr|.
\]
Proposition~\ref{prop:poly-prefix-tail} with
$\delta=(d-4)/4$ gives $\gamma_{\mathrm{pr}}>0$ such that
$\mathbf P_0(\mathfrak d_n>n^{1-\gamma_{\mathrm{pr}}})
\le c_1n^{-(d-4)/4}$.
Set $\gamma_{\mathrm{chem}}
=\min\{\gamma_{\mathrm{pr}},(d-4)/4\}$.
Since $D_n-an\le\mathfrak d_n$ and $D_n\le n$,
\begin{equation}\label{eq:ordinary-positive-chemical-input}
 \mathbf E_0(D_n-an)_+
 \le n^{1-\gamma_{\mathrm{pr}}}
     +n\mathbf P_0(D_n-an>n^{1-\gamma_{\mathrm{pr}}})
 \le c_1n^{1-\gamma_{\mathrm{chem}}}.
\end{equation}
To obtain the corresponding bound for a bridge, we compare
each short block of its increments with unconditioned
walk increments.

\begin{proposition}[Chemical length of a bridge]
\label{prop:bridge-chemical-upper}
For every fixed $c_2<\infty$, there exist $\eta_0>0$
and $c_1<\infty$ such that, for all sufficiently large
$K$, we have
\[
 \mathbf E_{0,x}^{Q_s,n}(D_n-an)_+\le c_1nK^{-\eta_0}
 \qquad(k\le n\le K,\ x\in\Lambda_s,\ |x|\le c_2H),
\]
uniformly in $O\in O(d)$ and $s\in\{1,2\}$.
\end{proposition}

\begin{proof}
By the isometry $O_s^{-1}$, it suffices to work with $Q=Q_1$.

\step{Step 1: comparison of increment laws.}
For $1\le r\le n/2$, let $\nu_r$ be the law of the first
$r$ increments under $\mathbf P_{0,x}^{Q,n}$ and put
$\nu_r^0=Q(0,\cdot)^{\otimes r}$.
Since $|x|/n\le c_2H/k=o(1)$, choose $\theta$ with
$\nabla\Lambda(\theta)=x/n$ and $|\theta|\le c_1|x|/n$.
For $\nu_r^\theta=Q_\theta(0,\cdot)^{\otimes r}$,
Pinsker's inequality \cite[Lemma~2.5]{Tsybakov} gives
$d_{\mathrm{TV}}(\nu_r^\theta,\nu_r^0)
\le c_1\sqrt r\,|\theta|$.
Conditioning the tilted walk on $S_n=x$ gives the same
bridge law, so $d\nu_r/d\nu_r^\theta=g(S_r)$, where
$g(z)=q_{n-r}^\theta(x-z)/q_n^\theta(x)$.

Let $V_\theta=\nabla^2\Lambda(\theta)$, so
$c_1^{-1}I\le V_\theta\le c_1I$.
Away from the mean, the cubic term in the Fourier argument
need not cancel. Bounding it in absolute value in the proof
of Lemma~\ref{lem:tilted-llt}(b) gives, uniformly in
$w\in\mathbb Z^d$ and small $\theta$,
\[
 \bigl|q_j^\theta(w)-\varphi_{jV_\theta}(w-jx/n)\bigr|
 \le c_1\int_{\mathbb R^d}
          j|t|^3e^{-c_1^{-1}j|t|^2}\,dt+c_1e^{-c_1^{-1}j}
 \le c_1j^{-(d+1)/2}.
\]
For $j=n$, this gives $q_n^\theta(x)\ge c_1^{-1}n^{-d/2}$.
For $j=n-r\ge n/2$, it then gives, uniformly in $z$,
\[
 \begin{aligned}
 g(z)&=\left(\frac n{n-r}\right)^{d/2}
       e^{-h^TV_\theta^{-1}h/(2(n-r))}+O(n^{-1/2}),
       \qquad h=z-rx/n,\\
 |g(z)-1|&\le c_1\bigl(r/n+|h|^2/n+n^{-1/2}\bigr).
 \end{aligned}
\]
Since $\mathbf E_0^{Q_\theta}|S_r-rx/n|^2\le c_1r$,
\[
 d_{\mathrm{TV}}(\nu_r,\nu_r^\theta)
 =\tfrac12\mathbf E_0^{Q_\theta}|g(S_r)-1|
 \le c_1(r/n+n^{-1/2})\le c_1\sqrt{r/n}.
\]
Thus $d_{\mathrm{TV}}(\nu_r,\nu_r^0)
\le c_1(\sqrt{r/n}+\sqrt r\,|x|/n)$.
The bridge increments are exchangeable, so the same bound
holds for every block of $r$ consecutive increments.

\step{Step 2: summing the block costs.}
Divide the increments into blocks of length
$r=\lfloor K^{1/4}\rfloor$ and a final shorter block.
Let $D_{\mathfrak b}$ be the distance between the endpoints
of a full block $\mathfrak b$, measured in its trace.
Concatenating paths within the block traces gives
$(D_n-an)_+\le\sum_{\mathfrak b\text{ full}}
(D_{\mathfrak b}-ar)_++r$.
Each summand lies in $[0,r]$. The estimate for a walk in
\eqref{eq:ordinary-positive-chemical-input} and the total
variation bound from Step~1 therefore give
\begin{align*}
 \mathbf E_{0,x}^{Q,n}(D_n-an)_+
 &\le c_1n\left(r^{-\gamma_{\mathrm{chem}}}
        +\sqrt{r/n}+\sqrt r\,H/n\right)+r\\
 &\le c_1n\left(K^{-\gamma_{\mathrm{chem}}/4}
        +K^{-(3/8-9\sigma)}\right),
\end{align*}
using $k\le n\le K$ in the last line.
Choosing $0<\eta_0<\min\{\gamma_{\mathrm{chem}}/4,3/8-9\sigma\}$
proves the proposition.
\end{proof}

We next prove the same type of bound under conditioning
on the connectivity of a group or on the full component
partition.

\begin{theorem}[Chemical length under conditioning]
\label{thm:partition-chemical-upper}
Fix $s\in\{1,2\}$ and write $q=q_s$,
$\delta=\delta_s$ and $\mathcal R=\mathcal R_s$.
Let $A$ be a group of $m=|A|\le m_0$ bridges on
$\Lambda_s$ whose endpoints have diameter at most $H$.
There exist $\eta_1>0$ and $c_{1,m_0}<\infty$ such that,
under the product bridge law, every $i\in A$ satisfies
\[
 \mathbb E[(D_K^i-aK)_+\mid\mathcal C_A]
 \le c_{1,m_0}K^{1-\eta_1}.
\]
When $m=1$, the same bound holds without conditioning.

Suppose, moreover, that $\mathfrak r$ is an admissible
partition of the entire bridge collection and
$q+m_0\delta+\zeta_K\le1/2$.
Conditional on $\{\mathcal R=\mathfrak r\}$, the same
bound with twice the constant holds for $i\in A$ whenever
$A\in\mathfrak r$, and for every unlisted label whose
endpoint displacement is at most $c_1H$.
\end{theorem}

\begin{proof}
Set $G_i=(D_K^i-aK)_+$.
\step{Connected groups.}
For $m\ge2$, use $M,W_s(M),w_{\mathfrak t}$ and
$\mathbb E_s[\cdot\mid M]$ from Step~3 of the proof of
Theorem~\ref{thm:finite-component-rotation}, and put
$F=F_s$, $Z=Z_s$.
Let $\mathscr B=\mathscr B_1\cup\mathscr B_2\cup\mathscr B_3$
be the exceptional marks from Step~4 of that proof.
The bounds proved there and
\eqref{eq:polynomial-window-connected-kernel} give
\[
 Z_s(\mathscr B)\le c_{1,m_0}K^{-\eta}Z,
 \qquad F\ge c_{m_0}^{-1}Z.
\]
For $M\notin\mathscr B$, the pieces of bridge $i$ under
$\mathbb P_s(\,\cdot\mid M)$ are bridges with durations
$n_j\ge k$, displacements at most $2c_{\mathrm{win}}H$,
and $\sum_jn_j=K$. Let $D_{n_j}^{i,j}$ be the distance between
the endpoints of piece $j$, measured in its trace.
Subadditivity and Proposition~\ref{prop:bridge-chemical-upper}
with $c_2=2c_{\mathrm{win}}$ give
\[
 \mathbb E_s[G_i\mid M]
 \le\sum_j\mathbb E_s[(D_{n_j}^{i,j}-an_j)_+\mid M]
 \le c_{1,m_0}K^{1-\eta_0}.
\]
Since $0\le G_i\le K$ and $0\le w_{\mathfrak t}\le1$,
\begin{align*}
 F\mathbb E(G_i\mid\mathcal C_A)
 &=\sum_M W_s(M)\mathbb E_s[w_{\mathfrak t}G_i\mid M]\\
 &\le KZ_s(\mathscr B)+c_{1,m_0}K^{1-\eta_0}Z
 \le c_{1,m_0}(K^{1-\eta}+K^{1-\eta_0})Z.
\end{align*}
Dividing by $F\ge c_{m_0}^{-1}Z$ gives the result for
$0<\eta_1\le\min\{\eta,\eta_0\}$.
For $m=1$, Proposition~\ref{prop:bridge-chemical-upper}
with $n=K$ gives the same bound.

\step{Complete partitions.}
Let $\mathfrak r=\{A_1,\ldots,A_j\}$,
$\mathcal C=\bigcap_\alpha\mathcal C_{A_\alpha}$, and
let $\mathcal N$ be the event that no middle intersections
occur except within a listed group.
Then $\{\mathcal R=\mathfrak r\}=\mathcal C\cap\mathcal N$.
Step~1 of the proof of Theorem~\ref{thm:partition-source-coupling}
gives $\mathbb P(\mathcal N\mid\mathcal C)
\ge1-q-m_0\delta-\zeta_K\ge1/2$.
Since $G_i\ge0$ and conditioning on $\mathcal C$ preserves
independence between the listed groups and the unlisted
bridges, we obtain
\[
 \mathbb E(G_i\mid\mathcal R=\mathfrak r)
 \le2\mathbb E(G_i\mid\mathcal C)
 =\begin{cases}
  2\mathbb E(G_i\mid\mathcal C_{A_\alpha}),&i\in A_\alpha,\\
  2\mathbb E G_i,&i\notin\bigcup_\alpha A_\alpha.
 \end{cases}
\]
The first case follows from the bound for connected groups,
and the second from Proposition~\ref{prop:bridge-chemical-upper}
with $n=K$.
\end{proof}

\section{Walk estimates and excursions}
\label{sec:walk-estimates}

To follow a geodesic by trajectory intervals, we need to know how
long these intervals are and how often the geodesic changes trajectory.
In this section, we prove the corresponding estimates inside a single
ball. 

We begin with the basic tool of the section,
Proposition~\ref{prop:poly-prefix-tail}, which gives uniform
quantitative control of the chemical distance along a single walk.
In Section~\ref{sec:port-product}, we decompose trajectories into
excursions through the ball of radius of order $L$.
We show that, given their
entrance and exit vertices, these excursions are independent.
We then prove three estimates
conditionally on these vertices. First,
Lemma~\ref{lem:conditional-core-lower} shows that a typical excursion is
\emph{short}, of duration at most of order $L^2\log L$, and
\emph{good}, meaning that chemical distances along it in the core of
the ball are at least $a$ times the elapsed time, up to a small error,
where $a$ is the chemical speed of \eqref{eq:lazy-chemical-speed}.
Second, Theorem~\ref{thm:conditional-port-crossing} shows that, with
high probability, paths crossing the core have many edges. Third,
Theorem~\ref{thm:conditional-port-switches} shows that such paths
rarely change excursion, and hence rarely change trajectory.
We work on the source
lattice $\mathbb Z^d$, since the estimates transfer to the target lattice
$\Lambda_2$ by rotation.

\subsection{Uniform estimates for the chemical distance along one walk} \label{sec:cut-increments}

For the lazy random walk, \eqref{eq:lazy-chemical-speed} implies that
the chemical distance $D_n=d_{\mathcal H_S[0,n]}(S_0,S_n)$ grows
linearly in $n$, at the chemical speed $a$.
We next give a quantitative version of this for a lazy random walk $S$
with law $\mathbf{P}_0$, uniformly over pairs of times and over the
trace in which distances are measured. Let
\[
 \mathfrak d_N=\max_{0\le i\le j\le m\le N}
 \bigl|d_{\mathcal H_S[0,m]}(S_i,S_j)-a(j-i)\bigr|.
\]

\begin{proposition}[Chemical distance along one walk]\label{prop:poly-prefix-tail}
For every $\delta>0$ there exist $\gamma_{\mathrm{pr}}>0$ and $c<\infty$
such that, for all $N\ge2$,
\begin{equation}\label{eq:poly-prefix-tail}
 \mathbf{P}_0(\mathfrak d_N>N^{1-\gamma_{\mathrm{pr}}})\le cN^{-(d-4)/2+\delta}.
\end{equation}
\end{proposition}

The idea of the proof is to decompose the walk at its cut times. 
At a cut time, a single edge separates the past and future traces of the walk, so the chemical distance is a sum of increments, each determined by the walk between consecutive cut times. Since cut times are ``frequent'', meaning that long gaps between them are unlikely, the increments are ``almost local''.

\begin{proof}
Let us extend $S$ to a two-sided lazy random walk, and let
\[
 \mathcal T=\{k:S(-\infty,k]\cap S[k+1,\infty)=\varnothing\}
\]
be its set of cut times. 
Erasing the holding steps gives the cut times of
simple random walk, which have positive density
\cite[Lemmas~2.1--2.2]{Croydon}. Since each simple step corresponds on
average to two lazy steps, $\mathcal T$ also has positive stationary
density.  Write
$\eta_{\mathrm{cut}}=(d-4)/2$, let $t_-(k)=\max(\mathcal T\cap(-\infty,k])$
and $t_+(k)=\min(\mathcal T\cap(k,\infty))$ be the cut times around $k$, and
define the increments
\[
 \Delta_k=d_{\mathcal H_S[t_-(k),t_+(k)]}(S_{t_-(k)},S_{k+1})
          -d_{\mathcal H_S[t_-(k),t_+(k)]}(S_{t_-(k)},S_k).
\]

In general, since both distances are measured in the same graph containing the edge $\{S_k,S_{k+1}\}$ whenever $S_k\neq S_{k+1}$,  we have $|\Delta_k|\leq 1$. At a holding
step, $\Delta_k=0$, while at a cut time $k$ we have $t_-(k)=k$ and
$S_{k+1}\ne S_k$, so $\Delta_k=1$. By stationarity, the cut-time formula of
\cite[Lemmas~2.1--2.2]{Croydon} and \eqref{eq:lazy-chemical-speed} give
$\mathbb E\Delta_k=a$.

We compare $\Delta_k$ with the local increments
\[
 \Delta_k^{(h)}=d_{\mathcal H_S[k-h,k+h+1]}(S_{k-h},S_{k+1})
                -d_{\mathcal H_S[k-h,k+h+1]}(S_{k-h},S_k),
\]
which depend only on a window of radius $h+1$ around $k$.
Finally, let $\mathfrak g_N$ be one plus the length of the longest interval
in $[0,N]$ without cut times, including the intervals at the two ends.

We claim that, for a fixed $q_{\log}\ge\eta_{\mathrm{cut}}+1$,
\begin{gather}
 \mathbb E|\Delta_k-\Delta_k^{(h)}|\le ch^{-\eta_{\mathrm{cut}}}(\log(2+h))^{q_{\log}},
 \label{eq:poly-tail-local-increments}\\
 \mathbb P(\mathfrak g_N>r)\le c(N/r+1)r^{-\eta_{\mathrm{cut}}}(\log(2+r))^{q_{\log}},
 \label{eq:poly-tail-cut-gap}\\
 \max_{i\le j\le m\le N}
 \left|d_{\mathcal H_S[0,m]}(S_i,S_j)-\sum_{k=i}^{j-1}\Delta_k\right|
 \le4\mathfrak g_N.\label{eq:cut-distance-error}
\end{gather}
%These make the heuristic above precise: The first says that increments are ``almost local'', the second that cut times are ``frequent'', and the third that distances are sums of increments, up to the two ends.

Let us prove
\eqref{eq:poly-tail-local-increments}--\eqref{eq:cut-distance-error}.
We start by showing that cut times are ``frequent'', in the sense of~\eqref{eq:poly-tail-cut-gap}. The key observation is that whether $k$ is a cut time can be decided, up to a small error, from the walk in a window around $k$.
Let $\mathcal T_h=\{k:S[k-h,k]\cap S[k+1,k+h+1]=\varnothing\}$ be the cut
times seen from a window of radius $h$. Then $\mathcal T\subset\mathcal T_h$,
and a union bound over $S_{k-i}=S_{k+1+j}$ with $\max(i,j)>h$ gives
\begin{equation}\label{eq:window-cut-discrepancy}
 \mathbb P(k\in\mathcal T_h\setminus\mathcal T)
 \le\sum_{\max(i,j)>h}q_{i+j+1}(0,0)
 \le c\sum_{s\ge h}(1+s)^{1-d/2}
 \le ch^{-\eta_{\mathrm{cut}}}.
\end{equation}
Let $|I|=r$, $p=\mathbb P(0\in\mathcal T)$,
$n_r=\lceil c_2\log(2+r)\rceil$ and
$h_r=\lfloor r/(c_1\log(2+r))\rfloor$, with $c_2\ge\eta_{\mathrm{cut}}/p$ and
$c_1\ge4c_2$. Then $I$ contains $n_r$ disjoint windows of radius $h_r$, with
centres $k_l$, and the events $\{k_l\in\mathcal T_{h_r}\}$ are independent
with probability at least $p$. Since $\{\mathcal T\cap I=\varnothing\}$ is
contained in the union of $\{k_l\notin\mathcal T_{h_r}\ \forall l\}$ and the
events $\{k_l\in\mathcal T_{h_r}\setminus\mathcal T\}$,
\eqref{eq:window-cut-discrepancy} gives
\begin{equation}\label{eq:cut-gap-tail}
 \mathbb P(\mathcal T\cap I=\varnothing)
 \le(1-p)^{n_r}+cn_rh_r^{-\eta_{\mathrm{cut}}}
 \le cr^{-\eta_{\mathrm{cut}}}(\log(2+r))^{\eta_{\mathrm{cut}}+1},
\end{equation}
and \eqref{eq:poly-tail-cut-gap} follows by a union bound over $O(N/r+1)$
intervals.

Now we show that increments are ``almost local''. 
If both $[k-h,k]$ and
$[k+1,k+h]$ contain cut times, then $\Delta_k^{(h)}=\Delta_k$: every path
crossing a cut time uses its cut edge, so in both definitions the distances
to $S_k$ and $S_{k+1}$ split at $S_{t_-(k)}$, the common part cancels, and
what remains is measured in $\mathcal H_S[t_-(k),t_+(k)]$. Since
$|\Delta_k-\Delta_k^{(h)}|\le2$, \eqref{eq:cut-gap-tail} gives
\eqref{eq:poly-tail-local-increments}.

Next we show~\eqref{eq:cut-distance-error}. Fix $i\le j\le m$. Each block
between consecutive cut times in $[i,j]$ lies in the trace
$\mathcal H_S[0,m]$, and every path from $S_i$ to $S_j$ crosses the cut
edges in order. Hence the distance telescopes between the first and the
last cut time in $[i,j]$, and the two end pieces cost at most
$4\mathfrak g_N$. This is \eqref{eq:cut-distance-error}.

Finally, we verify that
\eqref{eq:poly-tail-local-increments}--\eqref{eq:cut-distance-error} imply
the proposition. By stationarity,
$\mathbb E\Delta_k^{(h)}=\mathbb E\Delta_0^{(h)}$ for all $k$, so for
$0\le i\le j\le m\le N$,
\begin{equation}\label{eq:four-term-decomposition}
\begin{aligned}
 d_{\mathcal H_S[0,m]}(S_i,S_j)-a(j-i)
 &=\Bigl(d_{\mathcal H_S[0,m]}(S_i,S_j)-\sum_{k=i}^{j-1}\Delta_k\Bigr)
  +\sum_{k=i}^{j-1}\bigl(\Delta_k-\Delta_k^{(h)}\bigr)\\
 &\quad+\sum_{k=i}^{j-1}\bigl(\Delta_k^{(h)}-\mathbb E\Delta_k^{(h)}\bigr)
  +(j-i)\bigl(\mathbb E\Delta_0^{(h)}-a\bigr).
\end{aligned}
\end{equation}
The four terms on the right are, respectively, the error in
\eqref{eq:cut-distance-error}, the locality error, the fluctuation and the
centring error.

We bound the four terms of \eqref{eq:four-term-decomposition} in turn. We begin with the centring error.
By \eqref{eq:poly-tail-local-increments},
\begin{equation}\label{eq:centring-bound}
 \bigl|(j-i)(\mathbb E\Delta_0^{(h)}-a)\bigr|
 \le N\,\mathbb E|\Delta_0^{(h)}-\Delta_0|
 \le cNh^{-\eta_{\mathrm{cut}}}(\log(2+h))^{q_{\log}}.
\end{equation}
Next, for the fluctuation term, note that 
the variables $\Delta_k^{(h)}$ satisfy
$|\Delta_k^{(h)}|\le1$ and are independent within each residue class modulo
$2h+2$. Hoeffding's maximal inequality in each class and a union bound over
the $2h+2$ classes give
\begin{equation}\label{eq:fluctuation-bound}
 \mathbb P\Bigl(\max_{0\le i\le j\le N}
 \Bigl|\sum_{k=i}^{j-1}\bigl(\Delta_k^{(h)}-\mathbb E\Delta_k^{(h)}\bigr)\Bigr|
 >\varepsilon N\Bigr)
 \le ch\,e^{-c_1\varepsilon^2N/h}.
\end{equation}
Since $\bigl|\sum_{k=i}^{j-1}(\Delta_k-\Delta_k^{(h)})\bigr|
\le\sum_{k=0}^{N-1}|\Delta_k-\Delta_k^{(h)}|$ for $j\le N$, Markov's inequality and
\eqref{eq:poly-tail-local-increments} give
\begin{equation}\label{eq:locality-bound}
 \mathbb P\Bigl(\sum_{k=0}^{N-1}\bigl|\Delta_k-\Delta_k^{(h)}\bigr|
 >\varepsilon N\Bigr)
 \le\frac{N\,\mathbb E|\Delta_0-\Delta_0^{(h)}|}{\varepsilon N}
 \le c\varepsilon^{-1}h^{-\eta_{\mathrm{cut}}}(\log(2+h))^{q_{\log}}.
\end{equation}
By \eqref{eq:cut-distance-error} and
\eqref{eq:poly-tail-cut-gap} with $r=\varepsilon N/4$,
\begin{equation}\label{eq:end-bound}
 \mathbb P(4\mathfrak g_N>\varepsilon N)
 \le c\varepsilon^{-(\eta_{\mathrm{cut}}+1)}N^{-\eta_{\mathrm{cut}}}
 (\log(2+N))^{q_{\log}}.
\end{equation}
Altogether, if the right-hand side of \eqref{eq:centring-bound} is at most
$\varepsilon N$, then
\begin{align}
 \mathbb P(\mathfrak d_N>c\varepsilon N)
 &\le c\varepsilon^{-1}h^{-\eta_{\mathrm{cut}}}(\log(2+h))^{q_{\log}}
       +ch \, e^{-c_1\varepsilon^2N/h}\notag\\
 &\quad+c\varepsilon^{-(\eta_{\mathrm{cut}}+1)}N^{-\eta_{\mathrm{cut}}}
                 (\log(2+N))^{q_{\log}}.\label{eq:poly-prefix-explicit}
\end{align}

Choose $\gamma_{\mathrm{pr}}>0$ with
$2(3\eta_{\mathrm{cut}}+1)\gamma_{\mathrm{pr}}
<\min\{\eta_{\mathrm{cut}},\delta/2\}$, and take
$\varepsilon=N^{-2\gamma_{\mathrm{pr}}}$ and
$h=\lfloor N^{1-6\gamma_{\mathrm{pr}}}\rfloor$. Then the centring
error in~\eqref{eq:centring-bound} is $o(\varepsilon N)$, the right-hand side of
\eqref{eq:poly-prefix-explicit} is at most $cN^{-\eta_{\mathrm{cut}}+\delta}$,
and $c\varepsilon N\le N^{1-\gamma_{\mathrm{pr}}}$ for large $N$. This
proves the claimed result.
\end{proof}

%%%%%%%%%%%%%%

\subsection{Excursions and their conditional independence}
\label{sec:port-product}

%\subgoal Define excursions and the retained record $\mathcal S$, and prove Proposition~\ref{prop:port-global-product}: given $\mathcal S$, the excursions are independent with explicit laws. We use this conditional independence in
%Section~\ref{sec:spatial-estimates} to control bad excursions
%along the source path. Such excursion decompositions are standard
%\cite{SznitmanDecoupling,PT}.

We decompose each trajectory of the interlacement into its excursions
through a given ball and the pieces it spends away from the ball.
The
interlacement has a spatial Markov property: given the latter, the
former are independent random walk paths conditioned on where they
begin and end. In this subsection we set up the notation needed to
state this precisely in Proposition~\ref{prop:port-global-product}.
Decompositions of this kind are standard for random interlacements;
see, e.g., \cite{SznitmanDecoupling,PT}.

\begin{definition}[Excursions]\label{def:excursions}
Let $A\subset\mathcal D$ be finite. An \emph{excursion} from $A$ to
$\mathcal D^c$ is a chronological interval of a trajectory from an
entrance into $A$ to the next exit from $\mathcal D$. Its first and
last vertices are its \emph{entrance} and \emph{exit vertices}, and
$\tau(W)$ denotes the duration of an excursion $W$. As for bridges, we
distinguish between different occurrences. A vertex $y$ is \emph{attainable} from
$x\in\mathcal D$ if
$\mathbf{P}_x^{\mathsf p}(S_{\tau_{\mathcal D}}=y)>0$, and the
\emph{excursion law} is then
\[
 \mathbf{P}_{x,y}^{\mathsf p,\mathcal D}
 =\mathbf{P}_x^{\mathsf p}\bigl((S_0,\ldots,S_{\tau_{\mathcal D}})\in\cdot
   \bigm| S_{\tau_{\mathcal D}}=y\bigr).
\]
\end{definition}

\begin{figure}[!htbp]
\centering
\begin{tikzpicture}[x=1cm,y=1cm,font=\footnotesize,line cap=round,line join=round,>=Stealth]
\fill[black!6] (0,0) circle (3.2);
\draw[black!55,line width=.7pt] (0,0) circle (3.2);
\draw[black!70,line width=.8pt,dashed] (0,0) circle (1.1);
\fill[spBlue!12] (0,0) circle (.55);
\draw[spBlue,line width=.8pt] (0,0) circle (.55);
\fill (0,0) circle (1.2pt) node[below right=-1pt] {$x_z$};

\draw[->,black!50] (2.7,-2.6) node[right,black] {outer ball $B(x_z,m_{\mathrm b}L)$} -- (2.15,-2.25);
\draw[->,black!50] (1.9,1.9) node[right,black] {entrance ball $B(x_z,L)$} -- (.8,.78);
\draw[->,black!50] (-2.2,1.6) node[left,spBlue] {core $B(x_z,L/2)$} -- (-.4,.38);
% an excursion
\draw[spRed,line width=1pt]
  (-4.3,-.9)--(-3.2,-.5)--(-2.3,-.75)--(-1.6,-.2)--(-1.06,-.3);
\draw[orange!85!black,line width=1.2pt]
  (-1.06,-.3)--(-.7,.1)--(-.2,-.25)--(.25,.2)--(.1,.55)--(.7,.6)
  --(1.3,.2)--(1.9,.9)--(1.6,1.6)--(2.3,1.9)--(2.55,1.95);
\draw[spRed,line width=1pt]
  (2.55,1.95)--(3.1,2.5)--(3.9,2.6);
\fill[orange!85!black] (-1.06,-.3) circle (1.6pt);
\fill[orange!85!black] (2.55,1.95) circle (1.6pt);
\node[below left=-1pt,orange!85!black] at (-1.06,-.32) {$x$};
\node[above left=-2pt,orange!85!black] at (2.58,2.02) {$y$};
\node[spRed] at (-3.9,-.4) {retained};
\node[orange!85!black,align=center] at (.2,-1.65) {erased excursion\\law $\mathbf P^{Q,B(x_z,m_{\mathrm b}L)}_{x,y}$};
\end{tikzpicture}
\caption{Excursion geometry at a centre $x_z$. An excursion starts at
its entrance $x$ into $B(x_z,L)$ and ends at its exit $y$ from
$B(x_z,m_{\mathrm b}L)$. The record $\mathcal S$ keeps $x$, $y$ and
the rest of the trajectory; given $\mathcal S$, the erased pieces are
independent excursions (Proposition~\ref{prop:port-global-product}).
Estimates on chemical distances concern the trace in the core
$B(x_z,L/2)$.}
\label{fig:excursion-balls}
\end{figure}
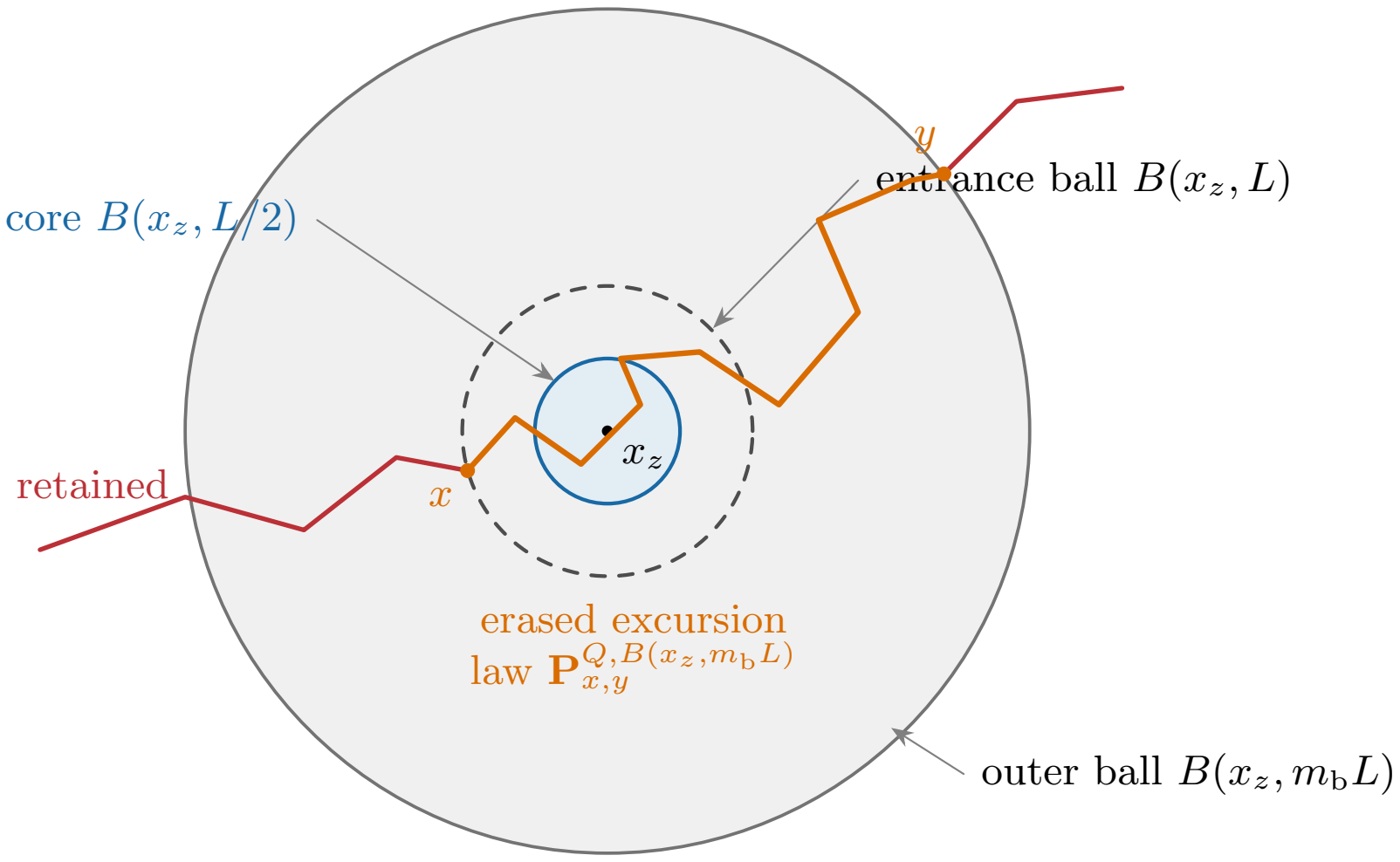

We use excursions at a scale $L$ with a fixed buffer factor
$m_{\mathrm b}\ge4$. At a centre $x_z$, the \emph{entrance ball},
\emph{outer ball} and \emph{core} are
\[
 B(x_z,L),\qquad B(x_z,m_{\mathrm b}L),\qquad B(x_z,L/2)
\]
(See Figure~\ref{fig:excursion-balls}).

A countable family of centres is
\emph{separated} if its outer balls are at pairwise distance greater
than $2$. Fix a separated family, and consider the interlacement trajectories of
$\operatorname{PRM}(2u\nu_Q)$. 
For each centre $x_z$ and each
trajectory, erase the excursion from its first entrance into the
entrance ball $B(x_z,L)$ to its next exit from the outer ball $B(x_z,m_{\mathrm b}L)$, except for its
entrance and exit vertices, and repeat after each later return to the
entrance ball. 
Let $m_z$ be the total number of excursions erased at $x_z$.
The excursions erased at $x_z$ contain every visit to its
entrance ball, hence every traversal of an edge with an endpoint in
its core. 
The
\emph{retained record} $\mathcal S$ consists of the remaining pieces of
each trajectory, as paths without time indices, in their order along
the trajectory. Thus $\mathcal S$ determines $m_z$ and the entrance
and exit vertices of every erased excursion, but, crucially, not its duration.

\begin{proposition}[Conditional excursion laws]\label{prop:port-global-product}
Almost surely, $m_z<\infty$ for every $z$. Conditionally on
$\mathcal S$, the erased excursions are independent, and an excursion
erased at $x_z$ with entrance vertex $x$ and exit vertex $y$ has the
excursion law $\mathbf{P}_{x,y}^{Q,B(x_z,m_{\mathrm b}L)}$.
Hence, resampling the erased excursions from these laws,
independently given $\mathcal S$, gives a process with law
$\operatorname{PRM}(2u\nu_Q)$.
\end{proposition}

\begin{proof}
Almost surely only finitely many interlacement trajectories meet
$B(x_z,L)$, and each of them visits this finite ball finitely often;
so $m_z<\infty$.

For the conditional statement, write
$\mathcal D_z=B(x_z,m_{\mathrm b}L)$ and
$F=\mathbb Z^d\setminus\bigcup_z\mathcal D_z$. We first describe how
excursions can be replaced.
A path is \emph{admissible} for an
excursion erased at $x_z$ if it starts at its entrance vertex, ends at
its exit vertex, and all its vertices lie in $\mathcal D_z$, except
for the last one.
Since the outer balls are separated, exit vertices lie in $F$, and
such a path does not meet the other outer balls.
Hence replacing erased excursions of a trajectory by admissible paths
changes neither its remaining pieces nor its visits to $F$, and the
new paths are the erased excursions of the new trajectory.

Consider now a single trajectory. Recall from
Section~\ref{sec:prelim-interlacements} the intensity measure $\nu_Q$
of the interlacements with the lazy kernel $Q$, and the first-entrance
measure $Q_A^Q$. Every trajectory visits $F$, at
arbitrarily early and arbitrarily late times, since it leaves
each outer ball that it visits through a vertex of $F$. Enumerate
$F=\{v_1,v_2,\ldots\}$, and let $W_j^*$ be the set of trajectories
that visit $v_j$ but none of $v_1,\ldots,v_{j-1}$. These sets
partition $W_Q^*$, and
$\nu_Q(W_j^*)\le\operatorname{cap}_Q(\{v_j\})<\infty$. By
\eqref{eq:time-blocking-entrance} with $A=\{v_j\}$, the restriction of
$\nu_Q$ to $W_j^*$ is the image of $Q_{\{v_j\}}^Q$ restricted to the
paths that avoid $v_1,\ldots,v_{j-1}$. Under this measure, consider
the event that prescribes the path on a finite time interval
containing $0$ whose two end vertices lie in $F$. 
Since its end vertices lie outside every outer ball, such an interval
does not cut an excursion, so the prescribed segment alone determines the
excursions erased inside it.
By the Markov
property, and by the symmetry of $Q$ for the steps at negative times,
the mass of this event is the product of $Q$ over the prescribed
steps, times a factor that depends only on the two end vertices and on
the sequence of prescribed visits to $F$. By the replacement property
above, replacing erased excursions in this interval by admissible
paths changes only the first product.

Consequently, for finitely many erased excursions $W^1,\ldots,W^n$ of
a trajectory, with centres $x_{z_i}$, entrance vertices $x_i$ and exit
vertices $y_i$, their conditional law given its remaining pieces and
its other erased excursions is proportional to
\[
 \prod_{i=1}^n\prod_{k<\tau(W^i)}Q(W^i_k,W^i_{k+1})
\]
on the product of their sets of admissible paths. The sum of the
$i$-th factor over the admissible paths is
$\mathbf{P}_{x_i}(S_{\tau_{\mathcal D_{z_i}}}=y_i)$, so this law is
$\bigotimes_{i=1}^n\mathbf{P}_{x_i,y_i}^{Q,\mathcal D_{z_i}}$. It does
not depend on the other excursions. Hence, given its remaining pieces,
the erased excursions of a trajectory are independent with these laws.

Now we consider all trajectories.
Let $\mu$ be the image of $\nu_Q$ under the
map that sends a trajectory to its remaining pieces $s$, and let
$\kappa(s,\cdot)$ be the product of the excursion laws determined by
$s$. By the previous paragraph, the image of $\nu_Q$ under the map that
sends a trajectory to its remaining pieces and its erased excursions
is $\mu(ds)\kappa(s,\cdot)$. By the Poisson marking theorem, conditionally on $\mathcal S$, the erased excursions of
distinct trajectories are independent, and those of a trajectory with
remaining pieces $s$ have law $\kappa(s,\cdot)$. This proves the
conditional statement. 

Since a trajectory is a measurable function of its remaining pieces
and its erased excursions, the last statement follows.
\end{proof}

%%%%%%%%%%

\subsection{A conditional chemical lower bound}
\label{sec:conditional-core-chemical}

We now show that a typical excursion is short and good, in the sense
described at the beginning of this section.
For an unconditioned random walk, this follows from
Proposition~\ref{prop:poly-prefix-tail}.
An excursion, however, is a random walk conditioned on its exit vertex.
We will see that this conditioning changes the law of the walk only by
a bounded factor, as long as the walk is in the entrance ball.

\begin{lemma}[Good excursions]
\label{lem:conditional-core-lower}
Fix $\delta>0$. There are $\gamma_0>0$, $c>0$ and $c_2<\infty$ such
that, for $r\ge2$, $x\in\partial_{\mathrm{in}}B(0,r)$ and attainable
$y\in\partial_{\mathrm{out}}B(0,m_{\mathrm b}r)$,
\begin{equation} \label{eq:conditional-core-lower-1}
 \mathbf{P}_{x,y}^{Q,B(0,m_{\mathrm b}r)}
 (\tau_{B(0,m_{\mathrm b}r)}>t)\le c_2e^{-ct/r^2},
 \qquad t\ge c_2r^2.
\end{equation}
Moreover, for every sufficiently large $c_{\mathrm{dur}}$ there is
$c_1<\infty$ with the following property. Set
$N=\lceil c_{\mathrm{dur}}r^2\log r\rceil$ and
$\mathcal H_m=\mathcal H_S[0,m]$, and let
\[
 \mathcal E_r=\left\{\exists i\le j\le m\le\tau_{B(0,m_{\mathrm b}r)}:
 S_i,S_j\in B(0,r/2),\quad
 d_{\mathcal H_m|_{B(0,r/2)}}(S_i,S_j)
 <a(j-i)-c_1r^{2-\gamma_0}\right\}.
\]
Then
\begin{equation} \label{eq:conditional-core-lower-2}
 \mathbf{P}_{x,y}^{Q,B(0,m_{\mathrm b}r)}
 (\tau_{B(0,m_{\mathrm b}r)}>N\text{ or }\mathcal E_r)
 \le c_1r^{4-d+\delta}.
\end{equation}
\end{lemma}

\begin{proof}
Write $\mathcal D=B(0,m_{\mathrm b}r)$ and $\tau=\tau_{\mathcal D}$, and
let $h_y(z)=\mathbf{P}_z(S_\tau=y)$. Let $\varsigma$ be a stopping time and let
$A\subset\{\varsigma<\tau\}$ be an event determined by the walk up to
time $\varsigma$. By the strong Markov property,
\begin{equation}\label{eq:excursion-doob}
 \mathbf{P}_{x,y}^{Q,\mathcal D}(A)
 =\frac{\mathbf{E}_x\bigl[\mathbf1_A\,h_y(S_\varsigma)\bigr]}{h_y(x)},
\end{equation}
so the excursion law is Doob's transform of the walk by $h_y$.
Since $h_y$ is positive and harmonic in $\mathcal D$, and $B(0,r)$ is
at distance of order $r$ from the complement of $\mathcal D$,
Harnack's inequality \cite[Theorem~6.3.9]{LL} gives
\begin{equation}\label{eq:port-core-harnack}
 c^{-1}\le \frac{h_y(v)}{h_y(v')}\le c,
 \qquad v,v'\in B(0,r),
\end{equation}
uniformly in $y$.
Hence conditioning on the exit vertex changes the
probability of $A$ by at most a constant factor if, on $A$, the walk
is in $B(0,r)$ at time $\varsigma$. This fails near $y$, where $h_y$
is much larger than $h_y(x)$.

For the duration, take $\varsigma=t$ and $A=\{\tau>t\}$ in
\eqref{eq:excursion-doob}:
\begin{equation}\label{eq:duration-doob}
 \mathbf{P}_{x,y}^{Q,\mathcal D}(\tau>t)
 =\frac1{h_y(x)}\sum_{z\in\mathcal D}q_{\mathcal D,t}(x,z)\,h_y(z).
\end{equation}
At time $t$ the walk may be close to $y$, so we cannot use
\eqref{eq:port-core-harnack}.
Instead we use that, for
$t\ge r^2$ and $z\in\mathcal D$,
\begin{equation}\label{eq:conditional-core-lower-3bounds}
 q_{\mathcal D,t}(x,z)\le cr^{-d}e^{-ct/r^2},\qquad
 \sum_{w\in\mathcal D}h_y(w)\le cr,\qquad
 h_y(x)\ge cr^{1-d};
\end{equation}
that is, the surviving walk is spread over $\mathcal D$, and $h_y$ is
on average of the same order as $h_y(x)$. These bounds and
\eqref{eq:duration-doob} give \eqref{eq:conditional-core-lower-1}, with constants
independent of $\delta$ and $c_{\mathrm{dur}}$.

The first two bounds in~\eqref{eq:conditional-core-lower-3bounds} rest on the martingale $|S_n|^2-n/2$, for which
optional stopping gives
\begin{equation}\label{eq:exit-time-identity}
 \mathbf{E}_w\tau=2\bigl(\mathbf{E}_w|S_\tau|^2-|w|^2\bigr),
 \qquad w\in\mathcal D.
\end{equation}
As $|S_\tau|\le m_{\mathrm b}r+1$, this yields
$\sup_w\mathbf{E}_w\tau\le cr^2$, and Markov's inequality and the
Markov property give $\sup_w\mathbf{P}_w(\tau>s)\le ce^{-cs/r^2}$ for
$s\ge0$. Now, to be at $z$ at time $t$ without having left
$\mathcal D$, the walk must stay in $\mathcal D$ up to time
$\lfloor t/2\rfloor$ and then reach $z$ in the remaining steps.
Whatever its position at time $\lfloor t/2\rfloor$, the latter has
probability at most $ct^{-d/2}\le cr^{-d}$ by the heat kernel bound,
which proves the first bound. For the second bound, we decompose the walk at
its last step before the exit:
$h_y(w')=\sum_{w\in\mathcal D}G_{\mathcal D}^Q(w',w)Q(w,y)$. Since
$G_{\mathcal D}^Q$ is symmetric and
$\sum_{w'}G_{\mathcal D}^Q(w,w')=\mathbf{E}_w\tau$,
\[
 \sum_{w'\in\mathcal D}h_y(w')
 =\sum_{w\in\mathcal D}Q(w,y)\,\mathbf{E}_w\tau.
\]
Only the neighbours $w$ of $y$ contribute, and from such a vertex the
walk leaves $\mathcal D$ quickly: as $|w|>m_{\mathrm b}r-1$,
\eqref{eq:exit-time-identity} gives
$\mathbf{E}_w\tau\le2[(m_{\mathrm b}r+1)^2-(m_{\mathrm b}r-1)^2]
=8m_{\mathrm b}r$. Finally, the harmonic measure estimate for balls
\cite[Lemma~6.3.7]{LL}, which is unaffected by holding steps, gives
$h_y(0)\ge cr^{1-d}$, and \eqref{eq:port-core-harnack} transfers this
to $x$, which is the third bound in \eqref{eq:conditional-core-lower-3bounds}.

We turn to the event $\mathcal E_r$. Here the Harnack inequality
applies directly, because the event is detected while the walk is in
the core. Let $\varsigma$ be the first time $m$ for
which there are $i\le j\le m$ with $S_i,S_j\in B(0,r/2)$ and
$d_{\mathcal H_m|_{B(0,r/2)}}(S_i,S_j)<a(j-i)-c_1r^{2-\gamma_0}$, so
that $\mathcal E_r=\{\varsigma\le\tau\}$. Then
$S_\varsigma\in B(0,r/2)$: either $j=\varsigma$, or the pair $(i,j)$
did not have this property at time $\varsigma-1$, in which case
the step at time $\varsigma$ has changed the graph
$\mathcal H_m|_{B(0,r/2)}$, that is, it has traversed an edge with
both endpoints in the core. In particular $\varsigma\ne\tau$, and
\eqref{eq:excursion-doob} and \eqref{eq:port-core-harnack} give
\[
 \mathbf{P}_{x,y}^{Q,\mathcal D}(\varsigma<\tau,\ \varsigma\le N)
 \le c\,\mathbf{P}_x(\varsigma\le N).
\]
We have thus reduced the problem to the unconditioned walk, to which
Proposition~\ref{prop:poly-prefix-tail} applies. Removing the
restriction to the core can only decrease distances, so on
$\{\varsigma\le N\}$ we have
$d_{\mathcal H_m}(S_i,S_j)<a(j-i)-c_1r^{2-\gamma_0}$ for some
$i\le j\le m\le N$, and hence $\mathfrak d_N>c_1r^{2-\gamma_0}$. Apply
the proposition with parameter $\delta/4$, let $\gamma_{\mathrm{pr}}$
be the resulting exponent, and fix
$0<\gamma_0<\min\{2\gamma_{\mathrm{pr}},1\}$; this choice depends on
$\delta$ only. For $c_{\mathrm{dur}}\ge2$ we have
$r^2\le N\le2c_{\mathrm{dur}}r^2\log r$, so
$N^{1-\gamma_{\mathrm{pr}}}\le c_1r^{2-\gamma_0}$ for $c_1$ large,
depending on $c_{\mathrm{dur}}$. As the law of $\mathfrak d_N$ does
not depend on the starting point,
\[
 \mathbf{P}_x(\varsigma\le N)
 \le\mathbf{P}_0(\mathfrak d_N>N^{1-\gamma_{\mathrm{pr}}})
 \le cN^{-(d-4)/2+\delta/4}\le c_1r^{4-d+\delta},
\]
after increasing $c_1$ if necessary. Increasing $c_1$ only makes
$\mathcal E_r$ smaller, so the two requirements on $c_1$ are
compatible.

It remains to combine the two estimates. On
$\mathcal E_r\cap\{\tau\le N\}$ we have $\varsigma<\tau\le N$. For
$c_{\mathrm{dur}}$ large we also have $N\ge c_2r^2$, so the duration
bound applies with $t=N$, and
\[
 \mathbf{P}_{x,y}^{Q,\mathcal D}(\tau>N\text{ or }\mathcal E_r)
 \le\mathbf{P}_{x,y}^{Q,\mathcal D}(\tau>N)
   +\mathbf{P}_{x,y}^{Q,\mathcal D}(\varsigma<\tau,\ \varsigma\le N)
 \le c_2r^{-cc_{\mathrm{dur}}}+c_1r^{4-d+\delta}.
\]
The first term is at most $r^{4-d}$ once $cc_{\mathrm{dur}}\ge d-4$,
and doubling $c_1$ gives \eqref{eq:conditional-core-lower-1}.
\end{proof}

\subsection{Crossings and changes of trajectory}\label{sec:conditional-crossings}

We turn to paths that may use several excursions. By
Proposition~\ref{prop:port-global-product}, conditionally on
$\mathcal S$ the excursions through a ball are independent, so
throughout this subsection we consider $m$ independent excursions
$W^1,\ldots,W^m$ from $\partial_{\mathrm{in}}B(0,L)$ to
$\partial_{\mathrm{out}}B(0,m_{\mathrm b}L)$, with fixed entrance and
exit vertices. Their \emph{core trace} is the union of the graphs
$\mathcal H_{W^i}[0,\tau(W^i)]|_{B(0,L/2)}$, that is, the graph formed
by the edges that the excursions traverse inside the core. We study
paths in this graph.
For such a path, a \emph{carrier assignment} chooses for
each edge an excursion that traverses it, and a \emph{switch} is a change
of carrier between consecutive edges.

The guiding heuristic is that a path crossing the core either follows
one excursion over a macroscopic distance, which is expensive by
Proposition~\ref{prop:poly-prefix-tail}, or passes through
intersections between excursions that spread across the core, which
is unlikely when $L$ is below the typical distance $u^{-1/2}$ between
trajectories.

\begin{lemma}[Short crossings of one excursion]\label{lem:first-detection-ports}
Fix $\varrho,\delta>0$. There is $c_\varrho>0$ such that, under
$\mathbf{P}_{x,y}^{Q,B(0,m_{\mathrm b}L)}$ and uniformly in $x,y$, the
probability that the core trace contains a path of fewer than
$c_{\varrho}L^2/\log L$ edges between two vertices at distance at
least $\varrho L$ is at most $c_{1,\varrho,\delta}L^{4-d+\delta}$.
\end{lemma}

\begin{proof}
Write $\tau=\tau_{B(0,m_{\mathrm b}L)}$ and $q=c_\varrho L^2/\log L$.
Apply Lemma~\ref{lem:conditional-core-lower} with $r=L$ and a fixed
admissible $c_{\mathrm{dur}}$, and let $N$, $\mathcal E_L$, $\gamma_0$
and $c_1$ be as there. Outside an event of probability
$c_1L^{4-d+\delta}$, we have $\tau\le N$ and $\mathcal E_L$ does not
occur. Suppose that, on the complement of this event, the core trace
contains a path of fewer than $q$ edges between two vertices at
distance at least $\varrho L$. These vertices are $S_i$ and $S_j$ for
some $i\le j<\tau$, and the definition of $\mathcal E_L$ with $m=\tau$
gives, for $L$ large,
\[
 a(j-i)\le d_{\mathcal H_\tau|_{B(0,L/2)}}(S_i,S_j)+c_1L^{2-\gamma_0}
 <q+c_1L^{2-\gamma_0}\le2q.
\]
So the excursion moves a distance at least $\varrho L$ between two
visits to the core that are fewer than $n=2q/a$ steps apart. Let
$\varsigma$ be the first time at which such a pair of visits is
completed. Then $S_\varsigma\in B(0,L/2)$, so
\eqref{eq:excursion-doob}, \eqref{eq:port-core-harnack} and the
maximal inequality give
\[
 \mathbf{P}_{x,y}^{Q,B(0,m_{\mathrm b}L)}(\varsigma<\tau,\ \varsigma\le N)
 \le c\,\mathbf{P}_x(\varsigma\le N)
 \le cN\,\mathbf{P}_0\Bigl(\max_{k\le n}|S_k|\ge\varrho L\Bigr)
 \le cNL^{-ca\varrho^2/(2c_\varrho)}.
\]
For $c_\varrho$ small, depending on $\varrho$ only, this is at most
$L^{4-d}$. Bounded values of $L$ are covered by the constant
$c_{1,\varrho,\delta}$.
\end{proof}

Next we control how different excursions meet in the core.
\begin{lemma}[Core occupation and intersections]\label{lem:ports-occupation-intersection}
Let $S$ and $S'$ be independent excursions as above, with durations
$\tau$ and $\tau'$. Uniformly in their entrance and exit vertices:
\begin{enumerate}
\item[(a)] $N_{\mathrm{core}}=\#\{n<\tau:S_n\in B(0,L/2)\}$ satisfies, for every $c_{\mathrm{dur}}>0$,
    \[
    \mathbb P(N_{\mathrm{core}}>c_{\mathrm{dur}}L^2\log L)
  \le c_1L^{-cc_{\mathrm{dur}}};
    \]
\item[(b)] $J_{\mathrm{core}}=\#\{(n,n'):n<\tau,\ n'<\tau',\
  S_n=S'_{n'}\in B(0,L/2)\}$ satisfies, for $t\ge1$,
  \[ 
    \mathbb P(J_{\mathrm{core}}>t)\le c_1L^{4-d}e^{-c\sqrt t};
  \] 
\item[(c)] for fixed $\varrho>0$, the common core range of $S$ and
  $S'$, that is, the set of core vertices visited by both, has
  diameter at least $\varrho L$ with probability at most
  $c_{1,\varrho}L^{8-2d}$.
\end{enumerate}
\end{lemma}

\begin{proof}
Part (a) follows from $N_{\mathrm{core}}\le\tau$ and \eqref{eq:conditional-core-lower-1} within Lemma~\ref{lem:conditional-core-lower}; when \eqref{eq:conditional-core-lower-1} does not apply, the bound is trivial for $c_1$ large.

For (b) and (c), let $z_1,\ldots,z_k\in B(0,L/2)$ and let $z_0=x$ be
the entrance vertex of $S$. The expected number of times
$n_1\le\cdots\le n_k<\tau$ with $S_{n_l}=z_l$ for all $l$ is at most
\begin{equation}\label{eq:excursion-chain}
 c\prod_{l=1}^k2g(z_{l-1},z_l),
\end{equation}
with $c$ independent of $k$. Indeed, by \eqref{eq:excursion-doob} at
time $n_k$, it equals a product of killed Green functions, which are
at most $2g$ by \eqref{eq:lazy-potential-identities}, times
$h_y(z_k)/h_y(x)$, which is bounded by \eqref{eq:port-core-harnack}
with $r=L$.

To prove (b), expand $J_{\mathrm{core}}^k$ as a sum over
$z_1,\ldots,z_k$ and sort the $k$ visit times of each excursion, in at
most $k!$ orders. By \eqref{eq:excursion-chain} and the
Cauchy--Schwarz inequality in $(z_1,\ldots,z_k)$,
\[
 \mathbb EJ_{\mathrm{core}}^k
 \le c(k!)^2\sum_{z_1,\ldots,z_k\in B(0,L/2)}
       \prod_{l=1}^k4g(z_{l-1},z_l)^2
 \le c(k!)^2c^kL^{4-d}.
\]
For the last step, sum over $z_k,z_{k-1},\ldots$ in turn: each sum
except the first is at most $4\sum_zg(0,z)^2<\infty$, as $d\ge5$, and
$g(x,z)\le cL^{2-d}$ on the core, since the entrance vertex is at
distance at least $L/2-1$ from it. Markov's inequality with $k$ of
order $\sqrt t$ gives (b).

For (c), \eqref{eq:excursion-chain} with $k=2$ and both orders of the
visits shows that an excursion visits two given core vertices $z,z'$
with probability at most $cL^{2-d}g(z,z')$. By independence and a
union bound, the probability in (c) is at most
\[
 cL^{4-2d}\sum_{z\in B(0,L/2)}\ \sum_{z':|z-z'|\ge\varrho L}g(z,z')^2
 \le c_{1,\varrho}L^{8-2d}.
\qedhere
\]
\end{proof}

For $m$ independent excursions, join two of them when their traces
intersect in $B(0,L/2)$. We consider distinct occurrences as distinct vertices of
this graph, even if they belong to the same trajectory. The next lemma bounds the probability of a large intersection
component in terms of $m$ and $L$.

\begin{lemma}[Intersection components of excursions]\label{lem:port-component-size}
For fixed $m_\star\ge1$ and $c_{\mathrm{dur}}>0$, the probability that
some component contains more than $m_\star$ excursions is at most
\[
 c_1mL^{-cc_{\mathrm{dur}}}+c_{1,m_\star}m(c_1c_{\mathrm{dur}}mL^{4-d}\log L)^{m_\star}.
\]
\end{lemma}
\begin{proof}
Let $M=c_{\mathrm{dur}}L^2\log L$. By
Lemma~\ref{lem:ports-occupation-intersection}(a), every excursion
visits at most $M$ core vertices, except with probability
$c_1mL^{-cc_{\mathrm{dur}}}$. By \eqref{eq:excursion-chain} with $k=1$
and a union bound, an excursion visits a given set
$F\subset B(0,L/2)$ with probability at most $cL^{2-d}|F|$.

A component with more than $m_\star$ excursions contains distinct
excursions $W^{i_0},\ldots,W^{i_{m_\star}}$, each of which, after the
first, visits a core vertex visited by an earlier one. Reveal them in
this order. If the first $k$ visit at most $M$ core vertices each,
the next one meets them with conditional probability at most
$ckML^{2-d}$. Multiplying over $k$ and summing over the at most
$m^{m_\star+1}$ choices of labels gives the second term,
$m^{m_\star+1}\prod_{k=1}^{m_\star}ckML^{2-d}
=m_\star!\,m\,(cc_{\mathrm{dur}}mL^{4-d}\log L)^{m_\star}$.
\end{proof}

We now combine these lemmas. The number of excursions in a typical box
is of order $uL^{d-2}$ (Section~\ref{sec:global-overload-gff}), and
the theorem applies under this assumption. It is a version,
conditional on the excursion endpoints, of the local lower bound of
\cite{HPR}.

\begin{theorem}[Long core crossings]\label{thm:conditional-port-crossing}
Fix $\xi\in(2/d,1/2)$ and $c_{\mathrm{occ}}<\infty$, and let
$L=\lceil u^{-\xi}\rceil$. There are $c,c_1,\kappa>0$ such that, for
$m\le c_{\mathrm{occ}}uL^{d-2}$ independent excursions with arbitrary
entrance and exit vertices, with probability at least $1-c_1u^\kappa$
every path in their core trace from $B(0,L/8)$ to
$B(0,L/2)\setminus B(0,L/4)$ has at least $cL^2/\log L$ edges.
\end{theorem}

\begin{proof}
A crossing travels a distance at least $L/8$. We show that, with high
probability, it is carried by few excursions, and that these meet
only in small regions. It must then follow a single excursion over a
distance of order $L$, which takes many edges by
Lemma~\ref{lem:first-detection-ports}.

Fix $\delta>0$ with $1-\xi(2+\delta)>0$ and an integer $m_\star\ge2$
with $1-\xi(d-2)+m_\star(1-2\xi)>0$, and put $p=\binom{m_\star}{2}$
and $\varrho=1/(40(p+1))$. Consider the following events.
\begin{enumerate}
\item[(i)] Every intersection component has at most $m_\star$
  excursions.
\item[(ii)] The common core range of every pair of excursions has
  diameter less than $\varrho L$.
\item[(iii)] In the core trace of each excursion, every path between
  two vertices at distance at least $\varrho L$ has at least
  $c_\varrho L^2/\log L$ edges.
\end{enumerate}
By Lemma~\ref{lem:port-component-size} with $c_{\mathrm{dur}}$ large,
Lemma~\ref{lem:ports-occupation-intersection}(c) and
Lemma~\ref{lem:first-detection-ports}, with union bounds over the
pairs and over the excursions, these events fail with probabilities
at most
\[
 cuL^{d-2}\bigl(L^{-cc_{\mathrm{dur}}}+(cuL^2\log L)^{m_\star}\bigr),
 \qquad cu^2L^4,\qquad cuL^{2+\delta},
\]
respectively. Since $L=\lceil u^{-\xi}\rceil$ with $\xi<1/2$, the
choices of $c_{\mathrm{dur}}$, $m_\star$ and $\delta$ make each of
them at most $c_1u^\kappa$ for some $\kappa>0$.

Suppose now that (i)--(iii) hold, and let $(z_0,\ldots,z_n)$ be a
crossing with a carrier assignment. At a switch the two carriers
visit the same core vertex, so all carriers lie in one intersection
component. By (i) and (ii), every switch vertex therefore lies in one
of at most $p$ sets of diameter less than $\varrho L$. Project onto
the unit vector $\mathbf e$ in the direction of $z_n-z_0$. The
projections of $z_0$ and $z_n$ are at least $L/8$ apart, and those of
the $p$ sets have total length less than $p\varrho L<L/40$. Hence
there is an interval $I$ between the projections of $z_0$ and $z_n$,
of length at least $L/(10(p+1))=4\varrho L$, that contains the
projection of no switch vertex. Choose levels $v<w$ in $I$ with
$w-v=\varrho L$, at distance at least $\varrho L\ge1$ from the ends
of $I$. Let $z_j$ be the first vertex of the crossing with
$z_j\cdot\mathbf e\ge w$, and $z_i$ the last vertex before it with
$z_i\cdot\mathbf e\le v$. The vertices $z_i,\ldots,z_j$ have
projections in $[v-1,w+1]\subset I$, so the subpath from $z_i$ to
$z_j$ contains no switch and is carried by a single excursion. Its
endpoints are at distance at least $\varrho L$, so by (iii) it has at
least $c_\varrho L^2/\log L$ edges. This proves the theorem with
$c=c_\varrho$.
\end{proof}

\begin{theorem}[Changes of excursion and trajectory]\label{thm:conditional-port-switches}
Under the assumptions of Theorem~\ref{thm:conditional-port-crossing},
for every $\beta_{\mathrm e}>0$, outside an event of probability at
most $c_{1,\beta_{\mathrm e}}u^{\beta_{\mathrm e}}$, every
vertex-simple core path has at most
$c_{1,\beta_{\mathrm e}}(\log L)^2$ switches, for every carrier
assignment. The same holds for changes of the trajectory carrying the
path.
\end{theorem}

\begin{proof}
Fix a vertex-simple core path with a carrier assignment. At a switch
the two carriers visit the same core vertex. Hence all carriers lie in
one intersection component, and, the path being vertex-simple,
distinct switches occur at distinct vertices. So if every component
has at most $m_\star$ excursions and every pair of excursions has at
most $t$ common core vertices, then there are at most
$\binom{m_\star}{2}t$ switches.

By Lemma~\ref{lem:port-component-size}, the first condition fails
with probability at most
\[
 cuL^{d-2}\bigl(L^{-cc_{\mathrm{dur}}}
 +(cc_{\mathrm{dur}}uL^2\log L)^{m_\star}\bigr).
\]
The number of common
core vertices of a pair is at most $J_{\mathrm{core}}$, so by
Lemma~\ref{lem:ports-occupation-intersection}(b) and a union bound
over the pairs, the second condition with
$t=c_{\mathrm{sw}}(\log L)^2$ fails with probability at most
$cu^2L^{d-c\sqrt{c_{\mathrm{sw}}}}$. Since
$L=\lceil u^{-\xi}\rceil$ with $\xi<1/2$, choosing
$c_{\mathrm{dur}}$, then $m_\star$ and $c_{\mathrm{sw}}$, large
enough depending on $\beta_{\mathrm e}$ makes both probabilities at
most $c_{1,\beta_{\mathrm e}}u^{\beta_{\mathrm e}}$.

For trajectories, choose for each edge an excursion of its assigned
trajectory that traverses it. Every change of trajectory is then a
switch.
\end{proof}

Since every core edge belongs to an erased excursion, the failure
events of the last two theorems in different boxes are conditionally
independent given $\mathcal S$. We record this as a stochastic
domination, which is the form used in
Section~\ref{sec:spatial-estimates}.

\begin{corollary}[Bernoulli domination]\label{cor:conditional-good-box-envelope}
Consider a countable family of centres with separated outer balls as
in Section~\ref{sec:port-product}. On an extension of the probability
space, the indicators of short crossings in boxes with
$m_z\le c_{\mathrm{occ}}uL^{d-2}$ are dominated by i.i.d.\
Bernoulli$(c_1u^\kappa)$ variables independent of $\mathcal S$. For
every $\beta_{\mathrm e}>0$, the indicators of failure of the switch
bound are dominated in the same way, with parameter
$c_{1,\beta_{\mathrm e}}u^{\beta_{\mathrm e}}$.
\end{corollary}

\begin{proof}
Let $I_z$ indicate that $m_z\le c_{\mathrm{occ}}uL^{d-2}$ and that the
box at $x_z$ has a short crossing, and let $\bar q=c_1u^\kappa$ be
the bound of Theorem~\ref{thm:conditional-port-crossing}. The core at
$x_z$ is traversed only by excursions erased at $x_z$, and by
Proposition~\ref{prop:port-global-product} these are independent with
the excursion laws given $\mathcal S$. Hence the $I_z$ are
conditionally independent given $\mathcal S$, and
$p_z=\mathbb P(I_z=1\mid\mathcal S)\le\bar q$. Let $(V_z)$ be
independent uniform variables on $[0,1]$, independent of everything
else, and put $U_z=p_zV_z$ if $I_z=1$ and $U_z=p_z+(1-p_z)V_z$
otherwise. Given $\mathcal S$, the $U_z$ are independent and uniform,
hence independent of $\mathcal S$, and $I_z=1$ implies
$U_z\le p_z\le\bar q$. So the variables
$\mathbf1_{\{U_z\le\bar q\}}$ are i.i.d.\ Bernoulli$(\bar q)$,
independent of $\mathcal S$, and dominate the $I_z$. The same argument
applies to the switch bound, with
$\bar q=c_{1,\beta_{\mathrm e}}u^{\beta_{\mathrm e}}$ from
Theorem~\ref{thm:conditional-port-switches}.
\end{proof}
%%%%%%%%%%%%%%%%%%%%%%%%%
%%%%%%
\section{Spatial estimates and repairs}
\label{sec:spatial-estimates}
In this section we turn the estimates for one ball of
Section~\ref{sec:walk-estimates} into bounds that hold
\emph{simultaneously} along all paths, since the geodesic is chosen
after the interlacements are revealed. On the source side, we bound the
number of boxes visited by a path in terms of its length
(Theorem~\ref{thm:global-covering-budget}) and show that atypical boxes
are rarer than any power of $u$
(Proposition~\ref{prop:two-scale-amplification}); these give the cover
of Theorem~\ref{thm:source-chronological-cover}. On the target side, we
bound the total cost of repair paths
(Corollary~\ref{cor:connector-cost-envelope}) and the cost of repairing
all intervals that meet exceptional boxes
(Lemma~\ref{lem:exception-endpoint-charge}).

% The source estimates use boxes of size $L<u^{-1/2}$, where few
% trajectories are present; the repair estimates use boxes of size
% $R>u^{-1/2}$, where many are present.
The source estimates use boxes of radius $L$ with $uL^2\ll1$:
a typical excursion in such a box rarely intersects other
interlacement trajectories. Repairs use the larger scale $R$,
with $uR^2\gg1$, at which local connectivity estimates provide
short paths joining the required endpoints.

Both rest on the same mechanism. In each box we identify a ``bad''
event of small probability, use the conditional independence of
excursions (Proposition~\ref{prop:port-global-product}) or a
finite-range decomposition to dominate the bad indicators by a field
with little dependence, and then use a greedy lattice animal bound
to control the number of bad boxes along every connected set of boxes
at once.

\emph{Conventions.} All auxiliary random variables introduced in this
section are sampled conditionally on the interlacements; they change
neither the marginal laws nor the coupling of
Sections~\ref{sec:skeleton-coupling}--\ref{sec:contact-partitions}.
At scale $r\ge1$ the \emph{grid} on $\Lambda_s$ has mesh
$s_r=\max\{1,\lfloor r/(32\sqrt d)\rfloor\}$, centres
$x_z=s_rO_sz$ for $z\in\mathbb Z^d$, and cells
$Q_z=\Lambda_s\cap(x_z+O_s[-s_r/2,s_r/2)^d)$. The lattice and the
scale are specified at each use; box indices always lie in
$\mathbb Z^d$.

\subsection{Lattice animal bounds}
\label{sec:bad-excursion-envelope}
% \subgoal Prove the tools used throughout this section:
% Lemma~\ref{lem:binomial-domination} (domination of conditionally
% independent bad events by independent ones),
% Lemma~\ref{lem:greedy-animals} (greedy lattice animal bounds),
% Lemma~\ref{lem:residue-classes} (splitting a grid into classes with
% separated boxes) and Lemma~\ref{lem:packing} (a path visits few boxes
% that are expensive to cross).
In this section we aim to bound the number of bad boxes a geodesic
can visit; since the geodesic depends on the interlacement configuration,
we prove a bound that holds simultaneously for all finite connected
sets of boxes containing the origin.

A \emph{lattice animal} is a finite nearest-neighbour connected subset
of an index lattice $\mathbb Z^d$; it is \emph{rooted} if it contains
$0$. A random field $(X_z)_{z\in\mathbb Z^d}$ is \emph{$r$-dependent}
if its restrictions to two sets at $\ell^\infty$-distance greater than
$r$ are independent.

Recall (see Section \ref{sec:port-product}) that $\mathcal S$ records the retained trajectory pieces and
the entrance--exit pairs, labels and order of the erased excursions,
thus fixing their counts $m_z$, while omitting their interiors,
durations and absolute time indices.
\begin{lemma}[Binomial domination]\label{lem:binomial-domination}
Fix a separated family of outer balls, indexed by
$z\in\mathcal Z\subseteq\mathbb Z^d$, and use the excursion
decomposition of Proposition~\ref{prop:port-global-product}.
Write $W_{z,1},\ldots,W_{z,m_z}$ for the excursions in ball $z$.
The counts $m_z$ are $\mathcal S$-measurable, and, conditional on
$\mathcal S$, all these excursions are independent.

Let $h\ge1$ be an integer and $q\in[0,1]$. Suppose that whether
$W_{z,i}$ is bad depends only on $W_{z,i}$ and $\mathcal S$, and that
\[
 \mathbb P(W_{z,i}\text{ is bad}\mid\mathcal S)\le q
 \qquad\text{on }\{i\le m_z\le h\}.
\]
By adding auxiliary randomness, one can construct variables
$(Y_z)_{z\in\mathcal Z}$ such that, almost surely,
\begin{equation}\label{eq:bad-excursion-domination}
 \mathbf1_{\{m_z\le h\}}
 \sum_{i=1}^{m_z}\mathbf1_{\{W_{z,i}\text{ is bad}\}}
 \le Y_z
 \quad(z\in\mathcal Z),
 \qquad
 \mathcal L((Y_z)_{z\in\mathcal Z}\mid\mathcal S)
 =\operatorname{Bin}(h,q)^{\otimes\mathcal Z}.
\end{equation}
\end{lemma}

\begin{proof}
If $q=1$, take $Y_z=h$. Suppose $q<1$.
For $z\in\mathcal Z$ and $1\le i\le h$, set
\[
 \xi_{z,i}=
 \begin{cases}
 \mathbf1_{\{W_{z,i}\text{ is bad}\}},& i\le m_z\le h,\\
 0,&\text{otherwise},
 \end{cases}
 \qquad
 p_{z,i}=\mathbb E[\xi_{z,i}\mid\mathcal S].
\]
Conditional on $\mathcal S$, the variables $\xi_{z,i}$ are
independent and $0\le p_{z,i}\le q$. Moreover,
\[
 \sum_{i=1}^{h}\xi_{z,i}
 =\mathbf1_{\{m_z\le h\}}
   \sum_{i=1}^{m_z}\mathbf1_{\{W_{z,i}\text{ is bad}\}}.
\]

Let $U_{z,i}$ be independent uniform variables on $(0,1)$,
independent of the original configuration, and define
\[
 \eta_{z,i}
 =\xi_{z,i}+(1-\xi_{z,i})
   \mathbf1_{\left\{U_{z,i}\le
       \frac{q-p_{z,i}}{1-p_{z,i}}\right\}}.
\]
Then $\eta_{z,i}\ge\xi_{z,i}$, and
\[
 \mathbb P(\eta_{z,i}=1\mid\mathcal S)
 =p_{z,i}+(1-p_{z,i})
   \frac{q-p_{z,i}}{1-p_{z,i}}
 =q.
\]
The variables $\eta_{z,i}$ remain independent conditional on
$\mathcal S$, since each uses only $\xi_{z,i}$, $U_{z,i}$ and
$\mathcal S$. Thus $Y_z=\sum_{i=1}^{h}\eta_{z,i}$ has the required
conditional product law and dominates the number in
\eqref{eq:bad-excursion-domination}.
\end{proof}

% \begin{lemma}[Binomial domination]\label{lem:binomial-domination}
% Use the excursion decomposition of
% Proposition~\ref{prop:port-global-product} for a family of separated
% outer balls. Suppose that whether an excursion is bad is determined by
% the excursion and $\mathcal S$, and that its conditional probability
% is at most $q$ whenever $m_z\le h$. Then, on an extension,
% \begin{equation}\label{eq:bad-excursion-domination}
%  \mathbf1_{\{m_z\le h\}}\#\{\text{bad excursions in }z\}
%  \le Y_z,\qquad
%  \mathcal L((Y_z)\mid\mathcal S)
%  =\operatorname{Bin}(h,q)^{\otimes\mathbb Z^d}.
% \end{equation}
% \end{lemma}
% \begin{proof}
% Given $\mathcal S$, the excursions are independent. Increase each
% zero indicator of conditional mean $q_i<1$ to one with probability
% $(q-q_i)/(1-q_i)$, independently, and add independent Bernoulli$(q)$
% marks up to $h$.
% \end{proof}

The following bounds control the number of bad boxes in every
rooted animal $A$ by $\varepsilon|A|+Z$, with the same remainder
$Z$ for all $A$. Thus they remain valid when $A$ is chosen after
the configuration is revealed.

\begin{lemma}\label{lem:greedy-animals}
\begin{enumerate}
\item[(a)] Let $(Y_z)$ be independent and dominated by
  $\operatorname{Bin}(h,q)$ or by $\operatorname{Poisson}(hq)$, with
  $hq$ sufficiently small. There is $Z\ge0$ with
  \begin{equation}\label{eq:integer-animal-bound}
   \sum_{z\in A}Y_z\le c(hq)^{1/(2d)}|A|+Z,
   \qquad \mathbb EZ\le c(hq)^{1/2},
  \end{equation}
  simultaneously for all rooted animals $A$.
\item[(b)] Let $(X_z)$ be an $r$-dependent indicator field with
  $\mathbb P(X_z=1)\le v$. There is $Z\ge0$ with
  \begin{equation}\label{eq:finite-range-animal}
   \sum_{z\in A}X_z\le c(r+1)^{d-1}v^{1/(2d)}|A|+Z,
   \qquad \mathbb EZ\le c(r+1)^dv^{1/2},
  \end{equation}
  simultaneously for all rooted animals $A$.
\item[(c)] In (b), for a finite set $V$ and $a\in V$, there is a
  remainder $Z_{a,V}$, measurable with respect to $X|_V$ and vanishing
  if $X|_V\equiv0$, such that
  \begin{equation}\label{eq:localized-greedy-tail}
   \sum_{z\in A}X_z\le c(r+1)^{d-1}v^{1/(2d)}|A|+Z_{a,V},
   \quad
   \mathbb P(Z_{a,V}>t)\le c(r+1)^dv^{1/2}
   e^{-t/[c(r+1)^d]}
  \end{equation}
  for all animals $A$ with $a\in A\subset V$.
\end{enumerate}
\end{lemma}

These bounds only use the one-box probabilities of each field. When an
indicator is dominated by a sum of several fields, we apply the lemma
to each field and add the bounds; no independence between the fields
is needed. We use this repeatedly.

The proof follows the counting argument for greedy lattice animals
in \cite{CGGK}. We include the details to make the dependence on
$hq$, $v$ and $r$ explicit.

\begin{proof}
We first consider independent indicators $(X_z)$ with
$\mathbb P(X_z=1)\le v$, for sufficiently small $v>0$. We call a site $z\in\mathbb Z^d$ marked if $X_z=1$.
Put $\theta=v^{1/(2d)}$. For $x\in\mathbb R^d$, write
\(
 \mathfrak l_x(z_1,\ldots,z_k)
 =|z_1-x|_1+\sum_{i=2}^k|z_i-z_{i-1}|_1,
\)
and let $Z_x$ be the supremum of
$(k-\theta\mathfrak l_x)_+$ over all ordered lists of distinct
marked sites, with supremum zero if there are none.
Summing geometric series in each coordinate gives
\[
 \sum_{z\in\mathbb Z^d}e^{-\theta|z-y|_1}
 =\prod_{i=1}^d\sum_{n\in\mathbb Z}e^{-\theta|n-y_i|}
 \le\left(\frac{2}{1-e^{-\theta}}\right)^d
 \le c\theta^{-d},
\]
uniformly in $y$. A prescribed list of $k$ distinct sites is marked
with probability at most $v^k$. Thus a union bound, followed by
summation over all lists, yields
\[
\begin{aligned}
 \mathbb P(Z_x>t)
 &\le e^{-t}\sum_{k\ge1}(ev)^k
       \sum_{z_1,\ldots,z_k\in\mathbb Z^d}
       e^{-\theta\mathfrak l_x(z_1,\ldots,z_k)}\\
 &\le e^{-t}\sum_{k\ge1}(cv\theta^{-d})^k
 \le c\sqrt v\,e^{-t},\qquad t\ge0.
\end{aligned}
\]
In particular, $\mathbb EZ_x\le c\sqrt v$.

Now traverse a spanning tree of an animal $A$ from its root $x$,
listing marked vertices in order of first visit. The tour has
length $2(|A|-1)$, so the list has
$k=\sum_{z\in A}X_z$ and $\mathfrak l_x\le2|A|$. Consequently,
simultaneously for all animals rooted at $x$,
\[
 \sum_{z\in A}X_z\le2\theta|A|+Z_x.
\]

\emph{(a)}
Set $\lambda=hq$. For each $j\ge1$, mark a site $z$ if
$Y_z>j-1$. For fixed $j$, the marks are independent across sites,
and $\mathbb P(Y_z>j-1)\le v_j:=\lambda^j/j!$ by the binomial
or Poisson factorial-moment bound. Apply the preceding estimate
to these indicators with $v=v_j$. Let $Z_j$ be its remainder at root $0$ and put
$Z=\sum_{j\ge1}Z_j$. Since
$Y_z\le\sum_{j\ge1}\mathbf1_{\{Y_z>j-1\}}$,
\[
 \sum_{z\in A}Y_z
 \le2|A|\sum_{j\ge1}v_j^{1/(2d)}+Z
 \le c\lambda^{1/(2d)}|A|+Z,
 \qquad
 \mathbb EZ\le c\sum_{j\ge1}\sqrt{v_j}\le c\sqrt\lambda.
\]
This proves (a), including almost-sure finiteness of $Z$.

\emph{(b)}
Put $m=\lfloor r\rfloor+1$ and fix a root $a\in\mathbb Z^d$.
Within each residue class $b+m\mathbb Z^d$, the field is
independent. Rescale that class by $z\mapsto(z-b)/m$ and apply
the marked-list estimate with root $(a-b)/m$.
A tour of $A$ induces in each class a marked list of rescaled
length at most $2|A|/m$. Summing the $m^d$ class remainders gives
a variable $Z^{(a)}$ such that
\[
\begin{gathered}
 \sum_{z\in A}X_z
 \le2m^{d-1}\theta|A|+Z^{(a)}
 \qquad\text{for every animal }A\ni a,\\
 \mathbb EZ^{(a)}\le cm^d\sqrt v,
 \qquad
 \mathbb P(Z^{(a)}>t)\le cm^d\sqrt v\,e^{-t/m^d}.
\end{gathered}
\]
The last inequality is a union bound over the class remainders
at threshold $t/m^d$; independence between classes is unnecessary.
Taking $a=0$ and using $m\le r+1$ proves (b).

For (c), take the local remainder
\[
 Z_{a,V}
 =\max_{\substack{A\ \mathrm{an\ animal}\\a\in A\subseteq V}}
 \left(\sum_{z\in A}X_z-2m^{d-1}\theta|A|\right)_+.
\]
It depends only on $X|_V$, vanishes when $X|_V\equiv0$, and is
bounded by $Z^{(a)}$, giving the required tail bound.

The zero-parameter cases are immediate. For $v$ bounded away
from zero, (b) and (c) hold with zero remainder after increasing
$c$, since $\sum_{z\in A}X_z\le|A|$.
\end{proof}

The excursion decomposition of Section~\ref{sec:port-product} requires
the outer balls to be separated, which neighbouring boxes of a grid are
not. We therefore split a grid into finitely many classes of boxes
with separated outer balls, apply the decomposition in each class, and
add. The next lemma shows that animal bounds survive this splitting.

\begin{lemma}[Residue classes]\label{lem:residue-classes}
Let $r\ge1$ be an integer and $a\in\{0,\ldots,r-1\}^d$. For every
rooted animal $A\subset\mathbb Z^d$ there is a rooted animal $A_a$ with
$|A_a|\le|A|+d$ and $\{j:a+rj\in A\}\subset A_a$. Consequently, if for
every $a$ the nonnegative field $(Y_{a+rj})_{j\in\mathbb Z^d}$ satisfies
$\sum_{j\in A'}Y_{a+rj}\le\varepsilon|A'|+Z_a$ for all rooted animals
$A'$, then
\[
 \sum_{z\in A}Y_z\le r^d\varepsilon(|A|+d)+\sum_aZ_a
 \qquad\text{for all rooted animals }A.
\]
\end{lemma}
\begin{proof}
Let $f_a(z)=\lfloor(z-a)/r\rfloor$ coordinatewise. Adjacent vertices
map to equal or adjacent vertices, so $f_a(A)$ is connected, has size
at most $|A|$, contains $f_a(a+rj)=j$ for every $a+rj\in A$, and
contains $f_a(0)\in\{-1,0\}^d$. Adding a coordinate path of at most $d$
edges from $f_a(0)$ to $0$ gives $A_a$.
\end{proof}

The second tool is deterministic. If crossing a typical box costs many
edges, a path cannot visit many typical boxes cheaply. Recall that a
grid at scale $r$ has cells $Q_z\subset B(x_z,r/8)$ for large $r$.

\begin{lemma}[Packing]\label{lem:packing}
Let $G\subset\mathbb Z^d$ be a set of indices of the scale-$r$ grid and
$q>0$, and suppose that for every $z\in G$ every path in the trace
inside $B(x_z,r/2)$ from $B(x_z,r/8)$ to
$B(x_z,r/2)\setminus B(x_z,r/4)$ has at least $q$ edges. Then every
finite path $\pi$ in the trace satisfies
\[
 \#\{z\in G:\pi\text{ visits }Q_z\}\le c_d(1+|\pi|/q),
\]
where $c_d$ depends only on $d$.
\end{lemma}
\begin{proof}
If $\pi$ stays in $B(x_z,r/4)$ for one of the cells $Q_z$ it visits,
it meets a bounded number of cells. Otherwise, for each visited cell
$Q_z$ with $z\in G$ choose a vertex of $\pi$ in $Q_z$ and follow $\pi$
from it, in a direction in which it leaves $B(x_z,r/4)$, up to the
first exit. This subpath lies in $B(x_z,r/2)$, starts in
$B(x_z,r/8)$, and so has at least $q$ edges. Each centre has at most
$c_d$ centres within distance $r+2$, so a greedy selection keeps a
fraction $1/c_d$ of these cells with disjoint balls $B(x_z,r/2)$; their
subpaths are edge-disjoint, so their number is at most $|\pi|/q$.
\end{proof}

\subsection{Excursion counts}
\label{sec:global-overload-gff}
In this section we show that boxes with
too many excursions are sparse along every connected set of boxes.

The crossing estimates of Section~\ref{sec:conditional-crossings}
apply in boxes with $m_z\le cuL^{d-2}$. We control $m_z$ by comparison
with the occupation time, whose tail we bound using Sznitman's
isomorphism theorem~\cite[Theorem~0.1]{SznitmanIso}.

Use centres $x_z=s_{\mathrm{sep}}z$, where the integer mesh satisfies
$s_{\mathrm{sep}}\asymp L$ and $s_{\mathrm{sep}}>2m_{\mathrm b}L+2$, so
that the outer balls are separated. Put
\[
 \mu_L=uL^{d-2},\qquad v_u=\min(u^2L^d,uL^{d-2}),\qquad
 b_u=v_u/(1+\log L)^4 .
\]

\begin{theorem}[Excursion counts]\label{thm:global-weighted-overload}
For some fixed $c_{\mathrm{occ}}$ and sufficiently large $b_u$, there
is $Z_u\ge0$, measurable with respect to $(m_z)$, such that
simultaneously for every finite connected $A\subset\mathbb Z^d$
containing $0$,
\begin{equation}\label{eq:weighted-overload-global}
 \sum_{z\in A}\mathbf1_{\{m_z>c_{\mathrm{occ}}\mu_L\}}
 \le c(1+\log L)e^{-cb_u}|A|+Z_u,
 \qquad \mathbb EZ_u\le c(1+\log L)e^{-cb_u}.
\end{equation}
For $L=\lceil u^{-\xi}\rceil$ with $\xi>2/d$, both bounds are smaller
than any prescribed power of $u$ for small $u$. The same estimate
holds with outer balls $B(x_z,2L)$, as needed on the repair grid.
\end{theorem}

We bound the number of boxes with too many excursions simultaneously
over all rooted animals, since the boxes visited by the geodesic depend
on the configuration. An excursion at $z$ runs from an entrance into
$B(x_z,L)$ to the next exit from $B(x_z,m_{\mathrm b}L)$. The outer
ball has mean occupation time $uv_L$, where
$v_L=|B(0,m_{\mathrm b}L)|\asymp L^d$. Even with its endpoints
prescribed, each excursion has probability at least $p_*>0$ of
spending at least $c_*L^2$ time there; call such an excursion long.
Thus, if $m_z$ is much larger than $uv_L/L^2\asymp\mu_L$, either the
occupation time is unusually large or too few excursions are long.
Conditional independence controls the latter event. For the former,
we use Sznitman's isomorphism and apply the lattice animal bound at
each scale of the Gaussian free field decomposition.

\begin{proof}
\step{Step 1: reduction to occupation time.}
Attach an independent exponential holding time of mean $1/2$ to each
lazy visit in \eqref{eq:lazy-representation}, and let $L_{x,u}$ be the
sum of these times at $x$. Between successive jumps, the number of
lazy visits is geometric with mean two, so their total holding time
is exponential with mean one. Thus $(L_{x,u})_x$ is the usual
continuous-time interlacement occupation field, with $\mathbb E L_{x,u}=u$.

Write $v_L=|B(0,m_{\mathrm b}L)|$, fix $c_{1,0}>1$, and put
\[
 \mathcal O_z=
 \left\{\sum_{x\in B(x_z,m_{\mathrm b}L)}L_{x,u}>c_{1,0}uv_L\right\}.
\]
The mean occupation time of the outer ball is
$uv_L\asymp uL^d=\mu_L L^2$. Each excursion, from its entrance into
$B(x_z,L)$ to its next exit from $B(x_z,m_{\mathrm b}L)$, has
probability at least $p_*>0$ of contributing at least $c_*L^2$ to
this occupation, uniformly in its endpoints; see
\eqref{eq:overload-bridge-duration} below. Call such an excursion
long. If $m_z>c_{\mathrm{occ}}\mu_L$, then either $\mathcal O_z$
occurs or too few excursions are long. More precisely, let
$J_z^{\mathrm{dur}}$ indicate that $m_z>c_{\mathrm{occ}}\mu_L$ and
fewer than $p_*m_z/2$ excursions are long. Step~6 proves that, for
$c_{\mathrm{occ}}$ sufficiently large,
\begin{equation}\label{eq:overload-event-domination}
 \mathbf1_{\{m_z>c_{\mathrm{occ}}\mu_L\}}
 \le \mathbf1_{\mathcal O_z}+J_z^{\mathrm{dur}}.
\end{equation}
We bound the first term using the Gaussian free field and the second
using conditional independence of the excursions. Both bounds must
hold simultaneously over all rooted animals.

\step{Step 2: the occupation-time isomorphism.}
By Sznitman's isomorphism \cite[Theorem~0.1]{SznitmanIso}, we may
couple the occupation field with two centred Gaussian free fields
$\varphi,\psi$ of covariance $g$, with $\varphi$ independent of the
occupation field, so that almost surely
$L_{x,u}+\varphi_x^2/2=(\psi_x+\sqrt{2u})^2/2$ for every $x$.
For a field $f$, write
\[
 \mathcal P_z(f)=\frac1{v_L}\sum_{x\in B(x_z,m_{\mathrm b}L)}f_x,
 \qquad
 \mathcal Q_z(f)=\mathcal P_z(f^2)-g(0,0).
\]
Averaging the identity over the outer ball gives
\begin{equation}\label{eq:overload-isomorphism-centered}
 \frac1{v_L}\sum_{x\in B(x_z,m_{\mathrm b}L)}(L_{x,u}-u)
 =\tfrac12\mathcal Q_z(\psi)-\tfrac12\mathcal Q_z(\varphi)
       +\sqrt{2u}\,\mathcal P_z(\psi).
\end{equation}

\step{Step 3: finite-range decomposition.}
For each $f\in\{\varphi,\psi\}$, use the decomposition
$f=\sum_{j\ge0}\xi_j$ of \cite[Theorem~1.1]{BGM} into independent
centred Gaussian fields. For a fixed sufficiently large dyadic
integer $b_2$ and $r_j=b_2^j$, the covariance
$\Gamma_j(h)=\mathbb E[\xi_j(x)\xi_j(x+h)]$ satisfies
\begin{equation}\label{eq:overload-frd-covariance}
 |\Gamma_j(h)|\le c r_j^{2-d}\mathbf1_{\{|h|\le c_0r_j\}}.
\end{equation}
We sample the summands of each field given their sum; the
decompositions of $\varphi$ and $\psi$ need not be independent.
For $\Phi_{<j}=\sum_{i<j}\xi_i$, summing
\eqref{eq:overload-frd-covariance} over $i<j$ gives
\begin{equation}\label{eq:overload-partial-green}
 \big|\mathbb E[\Phi_{<j}(x)\Phi_{<j}(y)]\big|
 \le c(1+|x-y|)^{2-d}\mathbf1_{\{|x-y|\le c_0r_j\}}.
\end{equation}
Define
\[
 \mathcal Q_{j,z}(f)
 =\mathcal P_z\bigl(2\Phi_{<j}\xi_j+\xi_j^2-\Gamma_j(0)\bigr),
 \qquad
 \mathcal P_{j,z}(f)=\mathcal P_z(\xi_j).
\]
Since $2\Phi_{<j}\xi_j+\xi_j^2=(\Phi_{<j}+\xi_j)^2-\Phi_{<j}^2$,
telescoping gives
$\mathcal Q_z(f)=\sum_{j\ge0}\mathcal Q_{j,z}(f)$ and
$\mathcal P_z(f)=\sum_{j\ge0}\mathcal P_{j,z}(f)$ almost surely.
For fixed $j$ and $f$, each of these fields indexed by $z$ is
$c(1+r_j/L)$-dependent: it uses only the summands through scale $r_j$
inside $B(x_z,m_{\mathrm b}L)$, and the grid mesh is comparable to $L$.

\step{Step 4: fluctuations at one scale.}
Fix $j,z,f$. By diagonalization,
$\mathcal Q_{j,z}(f)=\sum_\ell\lambda_\ell(N_\ell^2-1)$ in law,
where the $N_\ell$ are independent standard normals. Applying
\cite[Lemma~1]{LM} separately to the positive and negative
eigenvalues gives, for $t>0$,
\begin{equation}\label{eq:overload-quadratic-tail}
 \mathbb P\bigl(|\mathcal Q_{j,z}(f)|>t\bigr)
 \le4\exp\{-c\min(t^2/\mathfrak h_j,t/\mathfrak o_j)\},
\end{equation}
where $\mathfrak h_j\ge\sum_\ell\lambda_\ell^2$ and
$\mathfrak o_j\ge\max_\ell|\lambda_\ell|$. We may take
\begin{equation}\label{eq:overload-quadratic-parameters}
 \begin{array}{c|cc}
 &r_j\le L&r_j\ge L\\ \hline
 \mathfrak h_j&cL^{-d}r_j^{4-d}&c(Lr_j)^{2-d}\\
 \mathfrak o_j&cL^{-d}r_j^2&c(Lr_j)^{1-d/2}.
 \end{array}
\end{equation}

Indeed, let $G,\Gamma$ be the covariance matrices of
$\Phi_{<j},\xi_j$ on the outer ball, and put
$\varrho=\min(r_j,L)$. By
\eqref{eq:overload-frd-covariance}--\eqref{eq:overload-partial-green},
\[
 \sup_x\sum_y|G_{xy}|\le c\varrho^2,\qquad
 \sup_x\sum_y|\Gamma_{xy}|
 \le c r_j^{2-d}\varrho^d\le c\varrho^2.
\]
Independence and the Gaussian fourth-moment identity give
\[
 \sum_\ell\lambda_\ell^2
 =\tfrac12\operatorname{Var}(\mathcal Q_{j,z}(f))
 =v_L^{-2}\sum_{x,y}\bigl(2G_{xy}\Gamma_{xy}+\Gamma_{xy}^2\bigr)
 \le cL^{-d}r_j^{2-d}\varrho^2.
\]
This proves the first row of \eqref{eq:overload-quadratic-parameters}.
For $r_j\ge L$, its square root bounds $\max_\ell|\lambda_\ell|$.
For $r_j\le L$, both covariance matrices have operator norm at most
$cr_j^2$. In standard Gaussian coordinates the matrix of the
quadratic form has diagonal blocks $0,\Gamma/v_L$ and off-diagonal
blocks $G^{1/2}\Gamma^{1/2}/v_L$ and its transpose. Its operator
norm is therefore at most $cL^{-d}r_j^2$, proving the second row.
Finally, the row-sum bound for $\Gamma$ gives
\begin{equation}\label{eq:overload-linear-variance}
 \operatorname{Var}(\mathcal P_{j,z}(f))
 =v_L^{-2}\sum_{x,y}\Gamma_{xy}
 \le
 \begin{cases}
 cL^{-d}r_j^2,&r_j\le L,\\
 cr_j^{2-d},&r_j\ge L.
 \end{cases}
\end{equation}

\step{Step 5: boxes with large occupation time.}
Choose $w_j=c_w(j+1)^{-2}$ with $\sum_jw_j=1$. By
\eqref{eq:overload-isomorphism-centered}, on $\mathcal O_z$ at least
one of the following events occurs for some $j$:
\begin{equation}\label{eq:overload-scale-flags}
 |\mathcal Q_{j,z}(\varphi)|>cuw_j,\qquad
 |\mathcal Q_{j,z}(\psi)|>cuw_j,\qquad
 |\mathcal P_{j,z}(\psi)|>c\sqrt u\,w_j,
\end{equation}
where we may take $c=(c_{1,0}-1)/3$ in this display.

Put $N=\lceil\log_{b_2}L\rceil$ and $\kappa=(d-2)/4$. Let $p_j$
be the supremum over $z$ of the largest of the three probabilities
in \eqref{eq:overload-scale-flags}. We claim that
\begin{equation}\label{eq:overload-scale-probability}
 p_j\le c\exp\{-c b_u b_2^{\kappa(j-N)_+}\}.
\end{equation}
For $j\le N$, we have $r_j\le b_2L$. Since $d\ge5$,
\eqref{eq:overload-quadratic-parameters} and
\eqref{eq:overload-linear-variance} give
$\mathfrak h_j\le cL^{-d}$,
$\mathfrak o_j\le cL^{2-d}$ and
$\operatorname{Var}(\mathcal P_{j,z}(f))\le cL^{2-d}$.
Thus the exponents in \eqref{eq:overload-quadratic-tail} and in the
Gaussian tail for the linear term are at least
\[
 \frac{c\min(u^2L^d,uL^{d-2})}{(N+1)^4}\ge c b_u.
\]
For $j=N+k$, $k\ge1$, substitute $r_j\asymp Lb_2^k$ in the same
bounds. Since $\mu_L=uL^{d-2}\ge1$, all three exponents are at least
\[
 \frac{c\mu_L b_2^{2\kappa k}}{(N+k+1)^4}
 \ge \frac{c\mu_L}{(N+1)^4}\,b_2^{\kappa k}
 \ge c b_u b_2^{\kappa k},
\]
where we used $(k+1)^4\le c b_2^{\kappa k}$. This proves
\eqref{eq:overload-scale-probability}.

Apply \eqref{eq:finite-range-animal} separately to the three
indicator fields in \eqref{eq:overload-scale-flags} and sum over $j$.
Their dependence ranges are at most $c(1+r_j/L)$, and
\[
 \sum_{j\ge0}(1+r_j/L)^d p_j^{1/(2d)}
 \le c(1+N)e^{-cb_u}.
\]
Indeed, the first $N+1$ ranges are bounded, while for $j>N$ the
exponential in \eqref{eq:overload-scale-probability} absorbs the
factor $b_2^{d(j-N)}$. Consequently, simultaneously for all rooted
animals $A$,
\begin{equation}\label{eq:overload-occupation-animal}
 \sum_{z\in A}\mathbf1_{\mathcal O_z}
 \le\delta_{\mathrm{occ}}|A|+Z^{\mathrm{occ}},\qquad
 \delta_{\mathrm{occ}}+\mathbb E Z^{\mathrm{occ}}
 \le c(1+\log L)e^{-cb_u}.
\end{equation}
The same argument bounds the two-sided event
$|\mathcal P_z(L_{\cdot,u})-u|>\varepsilon u$ for every fixed
$\varepsilon>0$, also when the average is over a ball of radius
equal to any fixed positive multiple of $L$.

\step{Step 6: excursions with short occupation times.}
Fix an entrance vertex $x$ of $B(x_z,L)$ and an attainable exit
vertex $y$ of the outer ball. Write
$\tau=\tau_{B(x_z,m_{\mathrm b}L)}$ for the first exit time in lazy
steps and $\tau^{\mathrm{ct}}$ for the sum of the holding times
before $\tau$. We first show that, uniformly in $x,y$,
\begin{equation}\label{eq:overload-bridge-duration}
 \mathbf P_x^Q\bigl(\tau^{\mathrm{ct}}\ge c_*L^2\mid S_\tau=y\bigr)
 \ge p_*>0,
\end{equation}
where the probability also averages over the holding times.

Take $n=\lfloor c_0L^2\rfloor$ with $c_0$ small. By the maximal
inequality, a free lazy walk from $x$ stays in $B(x,L/4)$ for $n$
steps with probability bounded below. On this event the density
under exit conditioning is $h_y(S_n)/h_y(x)$, where
$h_y(w)=\mathbf P_w^Q(S_\tau=y)$. This ratio is bounded below by
Harnack's inequality \cite[Theorem~6.3.9]{LL}, since $B(x,L/4)$
lies a distance of order $L$ from the outer boundary. Independently,
the first $n$ holding times sum to at least $n/4$ with probability
bounded below. This proves \eqref{eq:overload-bridge-duration}.

Let $Y_{z,i}$ indicate that the $i$-th excursion at $z$ is long, and
write
\[
 \mathcal E_z^{\mathrm{dur}}
 =\left\{\sum_{i=1}^{m_z}Y_{z,i}<p_*m_z/2\right\},
 \qquad
 J_z^{\mathrm{dur}}
 =\mathbf1_{\{m_z>c_{\mathrm{occ}}\mu_L\}}
  \mathbf1_{\mathcal E_z^{\mathrm{dur}}}.
\]
Conditional on $\mathcal S$, the excursions in the separated balls
are independent by Proposition~\ref{prop:port-global-product}, and
their holding times are independent. Hence Chernoff's inequality gives
$\mathbb P(\mathcal E_z^{\mathrm{dur}}\mid\mathcal S)\le e^{-cm_z}$.
The $J_z^{\mathrm{dur}}$ are therefore conditionally independent with
conditional probabilities at most $e^{-c\mu_L}$. Dominating them by
independent Bernoulli$(e^{-c\mu_L})$ variables and applying
\eqref{eq:integer-animal-bound} gives, simultaneously for all rooted
animals $A$,
\begin{equation}\label{eq:overload-shortfall-animal}
 \sum_{z\in A}J_z^{\mathrm{dur}}
 \le\delta_{\mathrm{dur}}|A|+Z^{\mathrm{dur}},\qquad
 \delta_{\mathrm{dur}}+\mathbb E Z^{\mathrm{dur}}\le ce^{-c\mu_L}.
\end{equation}

It remains to verify \eqref{eq:overload-event-domination}. On each
trajectory the excursion intervals are disjoint in time, and visits
by different trajectories are counted separately. Thus their
occupation times add, even when their spatial traces overlap. On
$\{m_z>c_{\mathrm{occ}}\mu_L,\ J_z^{\mathrm{dur}}=0\}$,
\[
 \sum_{x\in B(x_z,m_{\mathrm b}L)}L_{x,u}
 \ge c_*L^2\sum_{i=1}^{m_z}Y_{z,i}
 \ge \tfrac12 c_*p_*L^2m_z
 >c_{1,0}uv_L
\]
for $c_{\mathrm{occ}}$ sufficiently large, since
$L^2\mu_L=uL^d\asymp uv_L$. Hence $\mathcal O_z$ occurs, as claimed.

\step{Step 7: conclusion.}
Set $\delta=\delta_{\mathrm{occ}}+\delta_{\mathrm{dur}}$ and take
\[
 Z_u=\sup_{A\text{ rooted}}
 \left(\sum_{z\in A}\mathbf1_{\{m_z>c_{\mathrm{occ}}\mu_L\}}
                  -\delta|A|\right)_+ .
\]
This is measurable with respect to $(m_z)$. By
\eqref{eq:overload-event-domination}, \eqref{eq:overload-occupation-animal}
and \eqref{eq:overload-shortfall-animal},
$Z_u\le Z^{\mathrm{occ}}+Z^{\mathrm{dur}}$. Since $\mu_L\ge b_u$,
\[
 \delta+\mathbb E Z_u\le c(1+\log L)e^{-cb_u},
\]
which proves \eqref{eq:weighted-overload-global}. The proof also
applies to outer radius $2L$: the volume remains comparable to $L^d$
and the entrance vertices remain a distance of order $L$ from the
outer boundary.

Finally, if $L=\lceil u^{-\xi}\rceil$ with $\xi>2/d$, then
$d\xi-2>0$ and $(d-2)\xi-1>0$ because $d\ge5$. Thus both $u^2L^d$
and $uL^{d-2}$ grow as positive powers of $u^{-1}$, so
$b_u/\log(1/u)\to\infty$. The stated bound is therefore smaller
than every prescribed power of $u$.
\end{proof}
\subsection{The number of boxes visited by a path}
\label{sec:covering-path-budget}

We bound the number of \emph{distinct} cells visited by a path in
terms of its length. A path can enter a new cell in a single step.
The useful observation is that, once the path visits a cell, leaving
a larger ball around that cell usually costs at least $cL^2/\log L$
edges. Since these balls have bounded overlap, each edge of the path
is counted only a bounded number of times.

Fix $2/d<\xi<1/2$ and put $L=\lceil u^{-\xi}\rceil$. On the scale-$L$
grid, the cell $Q_z$ has centre $x_z=s_Lz$ and satisfies
$Q_z\subset B(x_z,L/8)$. For a path $\pi=(\pi_0,\ldots,\pi_n)$, write
\[
 |\pi|=n,\qquad
 A(\pi)=\{z:\pi_i\in Q_z\text{ for some }0\le i\le n\}.
\]
Let $q_{\mathrm{cross}}=cL^2/\log L$, with $c$ from
Theorem~\ref{thm:conditional-port-crossing}. Call $z$ \emph{bad} if
the interlacement graph inside $B(x_z,L/2)$ contains a path of fewer
than $q_{\mathrm{cross}}$ edges from $B(x_z,L/8)$ to
$B(x_z,L/2)\setminus B(x_z,L/4)$. Denote the set of bad indices by
$\mathcal B_L$. Badness is a property of the interlacement graph:
it means that a short crossing exists, whether or not $\pi$ uses it.

\begin{theorem}[Visited boxes]
\label{thm:global-covering-budget}
There are $\eta>0$ and $c_1<\infty$ such that, for all sufficiently
small $u$, there is $Z_u\ge0$ with $\mathbb E Z_u\le c_1u^\eta$
satisfying
\begin{equation}\label{eq:global-canonical-bad-count}
 |A\cap\mathcal B_L|\le c_1u^\eta|A|+Z_u
 \qquad\text{for every rooted animal }A.
\end{equation}
Consequently, with the same $Z_u$, every finite path $\pi$ of
traversed interlacement edges starting in $Q_0$ satisfies
\begin{equation}\label{eq:global-distinct-box-budget}
 |A(\pi)|\le c_1\frac{|\pi|\log L}{L^2}+c_1(1+Z_u).
\end{equation}
The same assertions hold with any other deterministic cell as root,
with a remainder satisfying the same expectation bound.
\end{theorem}

\begin{proof}
\emph{Good cells cost edges.}
First fix a path $\pi$. If $\pi$ is contained in $B(x_z,L/4)$ for
some visited cell $Q_z$, then it visits at most $c_d$ cells, since
$s_L\asymp L$. Otherwise, for each visited good cell $Q_z$, start at
a visit to $Q_z$ and follow $\pi$, forward or backward, until it
first leaves $B(x_z,L/4)$. This segment starts in $B(x_z,L/8)$ and
stays in $B(x_z,L/2)$, including its last step. Since $z$ is good,
the segment has at least $q_{\mathrm{cross}}$ edges.

Each step of $\pi$ belongs to at most $c_d$ balls $B(x_z,L/2)$.
Summing the segment lengths therefore gives the packing bound of
Lemma~\ref{lem:packing}:
\[
 |A(\pi)\setminus\mathcal B_L|
 \le c_d\bigl(1+|\pi|/q_{\mathrm{cross}}\bigr).
\]
It remains to bound the bad cells in $A(\pi)$. We do this for
\emph{every} rooted animal so that $\pi$ may be chosen after the
interlacements are revealed.

\emph{Bad cells are sparse.}
Let $m_z$ count the excursions from $B(x_z,L)$ to the next exit
from $B(x_z,m_{\mathrm b}L)$. Split the indices into classes
$b+r\mathbb Z^d$, choosing $r$ so that the outer balls in each
class are separated. Since $s_L\asymp L$, $r$ is independent of $u$.
Within each class, Corollary~\ref{cor:conditional-good-box-envelope}
gives independent Bernoulli variables $Y_z$ of parameter at most
$cu^\kappa$ such that
\[
 \mathbf1_{\{z\in\mathcal B_L\}}
 \le Y_z+\mathbf1_{\{m_z>c_{\mathrm{occ}}uL^{d-2}\}}.
\]
Indeed, when the excursion count is below the threshold, the
corollary controls short crossings; above the threshold, the second
indicator bounds the bad-cell indicator regardless of the crossing.

On each class, indexed by $j\mapsto b+rj$, apply
\eqref{eq:integer-animal-bound} to $Y_{b+rj}$ with $h=1$ and
$q=cu^\kappa$. This gives coefficient $cu^{\kappa/(2d)}$ and
expected remainder at most $cu^{\kappa/2}$. For the excursion-count
indicator, Theorem~\ref{thm:global-weighted-overload} gives a
coefficient and expected remainder smaller than any power of $u$,
since $\xi>2/d$. By Lemma~\ref{lem:residue-classes}, the indices of
a rooted animal $A$ in each class are covered, after reindexing,
by a rooted animal of size at most $|A|+d$. Summing over the
fixed $r^d$ classes proves \eqref{eq:global-canonical-bad-count}
with $\eta=\kappa/(2d)$.

Finally, a nearest-neighbour path starting in $Q_0$ visits a
connected set of cells containing the root. Applying
\eqref{eq:global-canonical-bad-count} to $A(\pi)$ and adding the
packing bound yields
\[
 (1-c_1u^\eta)|A(\pi)|
 \le c_d\bigl(1+|\pi|/q_{\mathrm{cross}}\bigr)+Z_u.
\]
For small $u$, the factor on the left is at least $1/2$.
Substituting $q_{\mathrm{cross}}=cL^2/\log L$ proves
\eqref{eq:global-distinct-box-budget}.
\end{proof}

\subsection{Crossings at two scales}
\label{sec:two-scale-switches}
In this section we show that boxes
with a short crossing or with too many switches are rarer than any
prescribed power of $u$, uniformly along all connected sets.

Theorem~\ref{thm:global-covering-budget} gives only a density $u^\eta$
of atypical boxes; we gain any power of $u$ by looking at two scales. A
short crossing of a box of size $L$ must visit many boxes of the finer
size $L_f=\lceil u^{-(\vartheta-\upsilon)}\rceil$ and be short in a
positive fraction of them, and the local version of the animal bound
makes this very unlikely. Recall $L=\lceil u^{-\vartheta}\rceil$, so
$L/L_f\asymp u^{-\upsilon}$.

\begin{proposition}[Two-scale amplification]\label{prop:two-scale-amplification}
For every $q_0>0$ there are $c,c_{q_0}>0$ with the following property.
On the $L$-grid, call $z$ \emph{exceptional} if the traversed trace in
$B(x_z,L/2)$ contains either a path from $B(x_z,L/8)$ to
$B(x_z,L/2)\setminus B(x_z,L/4)$ with fewer than $cLL_f/\log L$ edges,
or a vertex-simple path with more than $c_{q_0}(\log L)^2$ switches,
for some carrier assignment; here the excursions run from $B(x_z,L)$
to the next exit from $B(x_z,m_{\mathrm b}L)$. The same holds with any
fixed enlargement of these balls. The exceptional indicators are
bounded by $\sum_iY_z^{(i)}$, where each field $Y^{(i)}$ is
$\widehat r_i$-dependent with one-box probability at most
$\widehat p_i$, and
\begin{equation}\label{eq:amplified-envelope-sums}
 \sum_i(\widehat r_i+1)^{d-1}\widehat p_i^{1/(2d)}
 +\sum_i(\widehat r_i+1)^d\widehat p_i^{1/2}\le u^{q_0}.
\end{equation}
In particular, simultaneously for rooted animals on the $L$-grid,
\begin{equation}\label{eq:R-exceptional-animals}
 \#\{z\in A:z\text{ exceptional}\}\le u^{q_0}|A|+Z_{q_0},
 \qquad \mathbb EZ_{q_0}\le u^{q_0}.
\end{equation}
\end{proposition}
\begin{proof}
\step{Fine-scale fields.} Write $s=L/L_f\asymp u^{-\upsilon}$. For a
coarse centre $x_z=s_Lz$, let $a_z\in\mathbb Z^d$ be a nearest
fine-grid index, so $|s_{L_f}a_z-x_z|\le\sqrt d\,s_{L_f}/2$, and set
$V_z=B_\infty(a_z,c_3s)\subset\mathbb Z^d$ with a large fixed $c_3$.
Let $\mathcal B_z$ be the short-crossing (``bad'') event of
Theorem~\ref{thm:global-covering-budget} at scale $L_f$. Its proof,
together with \eqref{eq:overload-scale-probability}, gives
$\mathbf1_{\mathcal B_z}\le\sum_iX_z^{(i)}$, where the fields
$X^{(i)}$ on the fine grid have dependence ranges $r_i$ and one-box
probabilities $p_i$ (with $b_u$ evaluated at $L=L_f$) of two kinds:
finitely many bounded-range fields with probability at most
$cu^\kappa$, $\kappa>0$, and fields indexed by scales $j$ with
\begin{equation}\label{eq:two-scale-envelope-assumption}
 r_j=c_2b_2^{(j-n)_+},\qquad
 p_j\le c\exp\{-c_1b_u b_2^{\beta_2(j-n)_+}\},\qquad
 n\le c\log(1/u),\quad b_u\ge u^{-\beta_1},
\end{equation}
for fixed $b_2>1$ and $\beta_1,\beta_2>0$, with a bounded number of
fields per scale. These come from the occupation and short-duration
indicators, in each of the finitely many classes of disjoint buffers
(Lemma~\ref{lem:residue-classes}); we enlarge the dependence bounds if
necessary.

\step{A short coarse crossing has many bad fine boxes.} For a path
$\pi$ in an enlarged $L$-box, let $A$ be the set of fine boxes it
visits, $\mathcal B=\{z:\mathcal B_z\text{ occurs}\}$, and
$q_f=cL_f^2/\log L_f$. Lemma~\ref{lem:packing} at scale $L_f$ gives
\begin{equation}\label{eq:local-fine-cost-charge}
 q_f\bigl(|A|-\#(A\cap\mathcal B)-c\bigr)\le c|\pi|.
\end{equation}
An $L$-crossing visits at least $c_1s$ fine
boxes, so if its length is less than $c_2q_fs$ with $c_2$ small, a
fixed fraction of these boxes is bad. Call this event in $V_z$
$\mathcal E_z^{\mathrm{cross}}$.

\step{Amplified fields.} Attach the witness animal to $a_z$ by a
coordinate path; since the witness has at least $c_1s$ sites, this
multiplies its size by a bounded factor. Put
$\varepsilon_{\mathrm f}=c\sum_i(r_i+1)^{d-1}p_i^{1/(2d)}=o(1)$, and let
$Z_{i,z}=Z^{(i)}_{a_z,V_z}$ be the local remainder of
\eqref{eq:localized-greedy-tail} for $X^{(i)}$. Then, for small $u$,
$\mathcal E_z^{\mathrm{cross}}\subset\{\sum_i Z_{i,z}\ge c_4s\}$.
Order the fields by increasing scale, choose
$w_i\asymp(i+1)^{-2}$ with $\sum_iw_i=1$, and define
\[
 Y_z^{(i)}=
 \begin{cases}
 \mathbf1_{\{Z_{i,z}>c_4sw_i/2\}},&r_i\le s^{1/(2d)},\\
 \mathbf1_{\{X^{(i)}\ne0\text{ in }V_z\}},
       &r_i>s^{1/(2d)}.
 \end{cases}
\]
Then $\mathbf1_{\mathcal E_z^{\mathrm{cross}}}\le\sum_iY_z^{(i)}$ and
$\widehat r_i\le c(1+r_i/s)$. In the first case,
$j\le n+c+(2d)^{-1}\log_{b_2}s$, so there are $O(\log(1/u))$ such
indices, and by \eqref{eq:localized-greedy-tail}
$\widehat p_i\le cs^{1/2} \exp\{-c_5\sqrt{s}/\log^2(1/u)\}$. In the
second case $\widehat p_i\le cs^dp_i$ and $b_2^{j-n}\ge c_6s^{1/(2d)}$,
and the exponential in \eqref{eq:two-scale-envelope-assumption}
absorbs every range factor. So both sums in
\eqref{eq:amplified-envelope-sums}, restricted to crossings, are
smaller than any power of $u$.

\step{Switches.} Apply Theorem~\ref{thm:conditional-port-switches} at
scale $L$ in each class of disjoint buffers
(Lemma~\ref{lem:residue-classes}). Off overloaded boxes, the
conditional failure probabilities are at most $cu^{q_1}$ for arbitrary
$q_1$. Add their independent dominating fields
(Corollary~\ref{cor:conditional-good-box-envelope}) and the overload
indicators to the preceding family. Choosing $q_1$ large proves
\eqref{eq:amplified-envelope-sums}, and summing
\eqref{eq:finite-range-animal} over the fields proves
\eqref{eq:R-exceptional-animals}.
\end{proof}
\subsection{Connections inside a box}
\label{sec:metric-auxiliary}
When we transfer a geodesic to the rotated lattice, a source segment
may have no target counterpart, or the coupling may fail to join two
successive target segments. A \emph{repair} is a path that fills such
a gap using only edges already traversed by the target interlacements.
Since the two vertices to be joined depend on the geodesic and the
coupling, we need a distance bound that holds simultaneously for all
pairs of trace vertices in $B(x,R)$.

Prescribe the entrance and exit vertices of $m\asymp uR^{d-2}$
target excursions. With high probability, any two vertices of their
trace in $B(x,R)$ can be
joined by at most $cR^2$ traversed edges in a fixed enlargement of
the ball. For a fixed pair, we build two sets, one reachable from
each vertex in $O(R^2)$ steps. Following \cite{RathSapozhnikov}, we
enlarge these sets using successive groups of the given excursions
until both have capacity of order $R^{d-2}$. Each excursion in the
last group then has probability bounded away from zero of hitting
both sets within $O(R^2)$ steps; the segment between the hits
completes the repair. For separated outer balls the excursion
interiors are independent given the exterior data $\mathcal S$.
Together with the excursion count estimates, this controls the number
of failed boxes in every rooted lattice animal.

Throughout this subsection we assume $u\le1$ and $uR^2\ge R^\eta$ for
a fixed $\eta>0$; constants may depend on $d$, $\eta$ and the error
exponents.

The next lemma gives the hitting estimate used at each growth step:
an excursion hits $A$ with probability at least
$cR^{2-d}\operatorname{cap}(A)$, uniformly in its prescribed endpoints.
After the hit, Harnack's inequality controls the law of the walk while
it remains well inside the outer ball.

\begin{lemma}[Excursions hitting a set]
\label{lem:connector-bridge-trial}
For each fixed $b_0$ there are $b_1>8b_0$, $c,c_1>0$ and $c_{1,d}$,
the last depending only on $d$, with the following property. Let $W$ be
an excursion from $B(0,b_1R)$ to the next exit from $B(0,2b_1R)$, with
arbitrary entrance vertex $x$ and attainable exit vertex $y$, and let
$A\subset B(0,b_0R)$ be nonempty. Let $E_A$ be the event that $W$ hits
$A$ within $c_1R^2$ steps and that the next $2\lfloor R^2\rfloor$ steps
stay within distance $c_{1,d}R$ of the hitting point.
\begin{enumerate}
\item[(a)] $\mathbb P(E_A)\ge c\operatorname{cap}(A)R^{2-d}$.
\item[(b)] Conditional on $E_A$ and on the hitting point $z$, the law
  of the next $2\lfloor R^2\rfloor$ steps has density at most $c_1$
  with respect to the law of a $Q$-walk from $z$ conditioned to stay
  within distance $c_{1,d}R$ of $z$; this conditioning event has
  probability at least $3/4$.
\item[(c)] For $A,A'\subset B(0,b_0R)$, $W$ hits both $A$ and $A'$
  within $c_1R^2$ steps with probability at least
  $c\operatorname{cap}(A)\operatorname{cap}(A')R^{4-2d}$.
\end{enumerate}
\end{lemma}
\begin{proof}
\step{Free walks.} For $z\in B(0,b_0R)$, the ball centred at $z$ with
radius $(3b_1/2-b_0)R$ lies in $B(0,3b_1R/2)$ and contains
$B(0,b_1R)$ at a fixed distance from its boundary. Domain
monotonicity, \cite[Proposition~6.3.5]{LL} and the free heat kernel
bound \cite[Theorem~2.1.1]{LL} give, for $v\in B(0,b_1R)$,
\[
 G_{B(0,3b_1R/2)}^Q(v,z)\ge cR^{2-d},\qquad
 \sum_{n>t}Q^n(v,z)\le ct^{1-d/2}.
\]
Thus, for a sufficiently large fixed $c_{1,1}$,
\[
 \mathbf{E}_v\sum_{n<c_{1,1}R^2\wedge\tau_{B(0,3b_1R/2)}}e_A(S_n)
 \ge c\operatorname{cap}(A)R^{2-d}.
\]
After the first hit of $A$, the unrestricted expected sum is at most
two by \eqref{eq:lazy-potential-identities}, so
\[
 \mathbf{P}_v(H_A<c_{1,1}R^2\wedge\tau_{B(0,3b_1R/2)})
 \ge c\operatorname{cap}(A)R^{2-d}.
\]
By the maximal inequality we may choose $c_{1,d}$ so that a free walk
stays within $c_{1,d}R$ of its starting point for $2\lfloor R^2\rfloor$
steps with probability at least $3/4$. Take $b_1$ so large that
$B(z,c_{1,d}R)\subset B(0,3b_1R/2)$ for all $z\in B(0,b_0R)$, and let
$E_A'\subset E_A$ be the event that, in addition, $A$ is hit before the
exit from $B(0,3b_1R/2)$. We have shown
$\mathbf P_x(E_A')\ge c\operatorname{cap}(A)R^{2-d}$, and on $E_A'$ the
whole path up to the end of the $2\lfloor R^2\rfloor$ steps, a
stopping time $\sigma_A$, lies in $B(0,3b_1R/2)$. For two sets, apply
the same hitting bound to $A'$ from the hitting point of $A$; the time
bounds add.

\step{Exit conditioning.} Let
$h_y(z)=\mathbf{P}_z(S_{\tau_{B(0,2b_1R)}}=y)$. Up to a stopping time
$\sigma<\tau_{B(0,2b_1R)}$, the exit-conditioned law has density
$h_y(S_\sigma)/h_y(x)$ with respect to $\mathbf P_x$ (Doob's
transform). By the Harnack inequality \cite[Theorem~6.3.9]{LL}, this
density lies in $[c,c^{-1}]$ on paths that stay in $B(0,3b_1R/2)$.
Applied at $\sigma_A$ on $E_A'$ (and at the second hitting time for
two sets), this gives (a) and (c) from the free-walk bounds.
For (b), the strong Markov property at the hitting time shows that,
under $\mathbf P_x$ and given $E_A$ and the hitting point $z$, the next
$2\lfloor R^2\rfloor$ steps are a free walk from $z$ conditioned to
stay within $c_{1,d}R$ of $z$; the density bounds turn this into the
claimed bound with $c_1=c^{-2}$.
\end{proof}

\begin{theorem}[Connections conditional on excursion endpoints]
\label{thm:ports-conditional-connectors}
There is $b_1=b_1(d,\eta)$ such that, for all $0<c_-<c_+<\infty$ and
$h_0<\infty$, the following holds for sufficiently large $R$. Let
$m$ independent excursions have arbitrary entrance vertices in
$\partial_{\mathrm{in}}B(0,b_1R)$ and attainable exit vertices in
$\partial_{\mathrm{out}}B(0,2b_1R)$, with
$c_-uR^{d-2}\le m\le c_+uR^{d-2}$. Then, with conditional probability
at least $1-c_1R^{-h_0}$, every two vertices of their trace in
$B(0,R)$ are joined by a path of at most $c_1R^2$ traversed edges of
their union, lying in $B(0,2b_1R)$. The constant $c_1$ may also depend
on $c_-,c_+,h_0$.
\end{theorem}
\begin{proof}
Put $j_\star=\lceil2d/\eta\rceil+2$, $b_0=2+j_\star c_{1,d}$ and
choose $b_1$ from Lemma~\ref{lem:connector-bridge-trial} for this
$b_0$. Fix $h_1>h_0+4d$. All probabilities below are conditional on
the prescribed excursion endpoints.

\step{First visits.} Fix $v,w\in B(0,R)$ and excursion indices $i,k$,
possibly equal. Use the first visit of $i$ to $v$ and of $k$ to $w$.
From each visit take the next $N=\lfloor R^2/(c_{\mathrm{time}}\log R)\rfloor$
steps. For a free $Q$-walk $S$ from $v$, except with probability
$c_1R^{-h_1}$, this range stays in $B(v,R)$ and has capacity at least
$cR^2/(\log R)^2$. Indeed, the maximal displacement bound is
$c_1e^{-cR^2/N}\le c_1 R^{-h_1}$ for $c_{\mathrm{time}}$ large.
Since $d\ge5$,
$\sup_x\mathbf E_x^Q\sum_{j\ge0}g(0,S_j)\le2\sum_z g(0,z)^2<\infty$.
Khas'minskii's lemma \cite{Khasminskii}, applied to the forward and
reversed increments at each $s\le N$, gives
$\max_{s\le N}\sum_{t=0}^N g(S_s,S_t)\le c_{h_1}\log R$ except
with probability $c_1R^{-h_1}$. By \eqref{eq:capacity-variational}
the capacity of the range is then at least $(N+1)/(c_{h_1}\log R)$.

At the first hit of $v$, apply the strong Markov property. Up to
$N\wedge\tau_{B(v,R)}$ the exit-conditioned density is bounded by
Harnack's inequality, since $B(v,R+1)$ lies well inside $B(0,2b_1R)$.
Thus the probability that $i$ hits $v$ but fails either bound is at
most $c_1R^{-h_1}$. Apply this separately to $(w,k)$, even if $i=k$.
Now expose the assigned excursions. If both ranges exist and satisfy
the bounds, we use the remaining, independent excursions as follows.

\step{Growing the sets.} Split the remaining indices into $2j_\star+1$
groups of size $\asymp m$: $j_\star$ for each initial range and one
to join them. Given the current set $A\subset B(0,b_0R)$, divide
the next group into $\lceil c_{h_1}\log R\rceil$ subgroups of size
$\asymp m/\log R$. Each excursion succeeds if $E_A$ occurs, with
probability at least $cR^{2-d}\operatorname{cap}(A)$ by
Lemma~\ref{lem:connector-bridge-trial}(a). By independence and the
binomial tail bound, if $u\operatorname{cap}(A)\ge c_{h_1}'\log R$,
a subgroup has probability at least $1/2$ of at least
$r=\lfloor c u\operatorname{cap}(A)/\log R\rfloor\ge1$ successes,
for $c$ small enough.

On this event keep the first $r$ successes in increasing index order.
Conditional on the success indicators and their hitting points, the
retained continuations $S^1,\ldots,S^r$ are independent; by part~(b)
of the lemma each has bounded density relative to a free $Q$-walk.
With $n=\lfloor R^2\rfloor$ put
\[
 \mu=\sum_{a=1}^r\sum_{t=n+1}^{2n}\delta_{S^a_t},
 \qquad A_+=A\cup\operatorname{supp}\mu,\qquad \mu(\mathbb Z^d)=rn.
\]
Under this conditional law,
\[
 \mathbb E\sum_{x,y}\mu(x)g(x,y)\mu(y)
 \le c\bigl(rn+r^2n^{3-d/2}\bigr).
\]
For independent simple walks this is
\cite[Lemma~4.1, eq.~(4.1)]{RathSapozhnikov}. For free $Q$-walks,
$2g=\sum_{\ell\ge0}Q^\ell$ and the heat kernel estimate bound the
expected summand by $c(1+|t-s|)^{1-d/2}$ on one walk and by
$c(1+s+t)^{1-d/2}$ on two independent walks. Sum over $n<s,t\le2n$,
using $d\ge5$; the density comparison costs only a constant per
summand.

By Markov's inequality and \eqref{eq:capacity-variational}, with
conditional probability at least $1/2$,
\[
 \operatorname{cap}(A_+)
 \ge \frac{(rn)^2}{2c(rn+r^2n^{3-d/2})}
 \ge c'\min\{uR^2\operatorname{cap}(A)/\log R,\,R^{d-2}\}.
\]
Keep the first subgroup attaining this bound. Each does so with
probability at least $1/4$, independently given $A$; all fail with
probability at most $R^{-h_1}$ for $c_{h_1}$ large. Every new vertex
lies within $c_{1,d}R$ of $A$ and is joined to $A$ by at most $2n$
steps of its excursion after the hit.

Initially $u\operatorname{cap}(A)\ge cR^\eta/(\log R)^2$, and the
sets only increase. Since $c'uR^2/\log R\ge R^{\eta/2}$, each round
with the stated bound multiplies capacity by at least $R^{\eta/2}$ or
attains $c'R^{d-2}$. Thus $j_\star$ rounds suffice on each side, and
the choice of $b_0$ keeps all sets in $B(0,b_0R)$.

\step{Joining and counting pairs.} Given the resulting sets $A,A'$,
part~(c) of Lemma~\ref{lem:connector-bridge-trial} gives each reserved
excursion probability at least
$c R^{4-2d}\operatorname{cap}(A)\operatorname{cap}(A')\ge c'>0$
of hitting both within $c_1R^2$ steps. The probability that none does
is at most $e^{-cm}\le c_1R^{-h_1}$, since
$m\ge cR^{d-4+\eta}$. The segment between the hits and the two
routes back to $v,w$ give a path in $B(0,2b_1R)$ of length at most
$2N+4j_\star n+c_1R^2\le c_2R^2$.

For fixed $(v,w,i,k)$ the probability that both assigned visits occur
but no such path exists is therefore at most $c_1R^{-h_1}$. Every
pair in the trace has such indices. There are at most
$|B(0,R)|^2m^2\le cR^{4d-4}$ choices since $u\le1$; our choice of
$h_1$ gives the claim.
\end{proof}

\paragraph{Excursion counts on the repair grid.}
Use the scale-$R$ grid, with centres $x_z=s_RO_sz$. At each centre the
core, entrance ball and outer ball are now $B(x_z,R)$, $B(x_z,b_1R)$
and $B(x_z,2b_1R)$, with $b_1$ from
Theorem~\ref{thm:ports-conditional-connectors}. That theorem requires
a lower bound on the number of excursions, and
Theorem~\ref{thm:global-weighted-overload} gives the upper bound. The
lower bound follows from the same occupation argument.

\begin{lemma}[Too few excursions]
\label{lem:connector-lowercount-envelope}
For one family of centres with disjoint buffers, inner radius
$b_1R$, outer radius $2b_1R$ and grid spacing comparable to $R$, let
$m_z$ be the number of erased excursions. Put $\mu_R=uR^{d-2}$ and
$b_R=\min(u^2R^d,uR^{d-2})/(1+\log R)^4$. For a sufficiently small
fixed $c_->0$ there are $\delta$ and $Z^-$ such that, for every rooted
animal $A$,
\[
 \sum_{z\in A}\mathbf1_{\{m_z<c_-\mu_R\}}\le\delta|A|+Z^-,
 \qquad\delta+\mathbb E Z^-\le c_1(1+\log R)e^{-cb_R}.
\]
\end{lemma}
\begin{proof}
Write $\mathscr L_z=\sum_{x\in B(x_z,R)}L_{x,u}
=\sum_{i=1}^{m_z}\mathscr L_{z,i}$, where $\mathscr L_{z,i}$ is the
core occupation of excursion $i$ in the clock of
Section~\ref{sec:global-overload-gff}. Boxes with
$\mathscr L_z<u|B(x_z,R)|/2$ are covered by the two-sided occupation
estimate \eqref{eq:overload-occupation-animal}, with $L=R$,
$\varepsilon=1/2$, and averaging over the core ball.

After the first core visit, Harnack's inequality bounds the
conditioned Green function on the core by $c g$. Since
$\sup_{a\in B(0,R)}\sum_{b\in B(0,R)}g(a,b)\le cR^2$,
Khas'minskii's lemma \cite{Khasminskii} gives
$\mathbb E[\exp(t\mathscr L_{z,i}/R^2)\mid\mathcal S]\le c_1$ for
some $t>0$, uniformly in the prescribed endpoints. By conditional
independence and Markov's inequality, on $\{m_z<c_-\mu_R\}$,
\[
 \mathbb P\bigl(\mathscr L_z\ge u|B(x_z,R)|/2\mid\mathcal S\bigr)
 \le c_1^{m_z}\exp\{-tu|B(x_z,R)|/(2R^2)\}
 \le e^{-c\mu_R}
\]
for $c_-$ small. Given $\mathcal S$, the counts are fixed and the
core occupations in the separated family are independent. Thus the
indicators of low count and occupation at least $u|B(x_z,R)|/2$ are
dominated by independent Bernoulli$(e^{-c\mu_R})$ variables. Apply
\eqref{eq:integer-animal-bound} and use $\mu_R\ge b_R$.
\end{proof}

\begin{theorem}[Connection failures along paths]
\label{thm:connector-allbox-envelope}
Let $J_z^{\mathrm{con}}$ indicate that the conclusion of
Theorem~\ref{thm:ports-conditional-connectors} fails at $z$. For every
$h_2<\infty$, simultaneously over rooted animals $A$ on the full
radius-$R$ grid,
\[
 \sum_{z\in A}J_z^{\mathrm{con}}\le\delta_R|A|+Z,
 \qquad\delta_R+\mathbb E Z\le c_1R^{-h_2}
       +c_1(1+\log R)e^{-cb_R}.
\]
\end{theorem}
\begin{proof}
On $\{c_-\mu_R\le m_z\le c_+\mu_R\}$ the conditional failure probability
is at most $c_1R^{-h_0}$. The product law of excursions in disjoint
buffers and auxiliary uniforms give a domination by i.i.d.\
Bernoulli$(c_1R^{-h_0})$ variables independent of $\mathcal S$, and
\eqref{eq:integer-animal-bound} gives coefficient $c_1R^{-h_0/(2d)}$
and mean remainder $c_1R^{-h_0/2}$. Take $h_0>2d(h_2+1)$. Low counts
are handled by Lemma~\ref{lem:connector-lowercount-envelope} and high
counts by Theorem~\ref{thm:global-weighted-overload}. For the full
grid, split it into a fixed number of classes with disjoint buffers and
combine the bounds with Lemma~\ref{lem:residue-classes}.
\end{proof}

\subsection{Repair costs}
\label{sec:conditional-connector-envelope}
The cost of a repair is the number of target edges it uses. If the
connection bound fails in a radius-$R$ core, we apply it to larger
cores containing the same endpoints, of radii $2R,4R,\ldots$.
If $w_z$ repairs are assigned to box $z$, each with both endpoints
in its core, we can carry them out at total cost at most $w_z$ times
the largest target chemical distance between occupied vertices of the
core. We bound the sum of these costs for all
assignments at once, since both the boxes and the number of repairs
in each box depend on the geodesic and the coupling.

Work on the target grid with $R=\lceil u^{-1/2-\zeta}\rceil$,
$\zeta>0$ fixed, and centres $x_z=s_RO_2z$. Let
\[
 \mathcal W_z=\max_{v,w\in\mathcal I^{2,u}\cap B(x_z,R)}d_{2,u}(v,w),
 \qquad \max\varnothing=0.
\]
The distance is taken in the full target graph: the path may leave
$B(x_z,R)$. Since this graph is connected and the ball is finite,
$\mathcal W_z$ is almost surely finite.

\begin{corollary}[Repair costs]
\label{cor:connector-cost-envelope}
Fix $\beta_{\mathrm e}>0$ and $q_0\ge0$. For all sufficiently small
$u$, there is a random variable $Z_{\beta_{\mathrm e}}\ge0$ such that,
almost surely, for every rooted lattice animal $A$ and all weights
$0\le w_z\le u^{-q_0}$,
\begin{equation}\label{eq:weighted-repair-cost}
 \sum_{z\in A}w_z\mathcal W_z
 \le cR^2\sum_{z\in A}w_z+u^{\beta_{\mathrm e}}|A|+Z_{\beta_{\mathrm e}},
 \qquad \mathbb E Z_{\beta_{\mathrm e}}\le u^{\beta_{\mathrm e}}.
\end{equation}
Taking $w_z=\mathbf1_{\{z\in S\}}$ gives the bound for one repair
in each box of a selected set $S\subseteq A$.
\end{corollary}

\begin{proof}
Put $R_j=2^jR$ and choose $n>d+2$ with
$(1/2+\zeta)(n-2)>\beta_{\mathrm e}+q_0$.
For $r\ge R$, we have $ur^2\ge r^\eta$ with
$\eta=4\zeta/(1+2\zeta)$. Hence
$b_r=ur^{d-2}/(1+\log r)^4\ge r^{d-4+\eta}/(1+\log r)^4$.
Theorem~\ref{thm:connector-allbox-envelope} therefore applies at every
$R_j$ with the same length constant $c_0=c_0(n)$. Write
$J^{\mathrm{con}}_{j,y}$ for failure of its $c_0R_j^2$ connection
bound at $s_{R_j}O_2y$. For every rooted animal $D$ on that grid,
\[
 \sum_{y\in D}J^{\mathrm{con}}_{j,y}\le\delta_j|D|+Z_j,
 \qquad \delta_j+\mathbb E Z_j\le c_n R_j^{-n}.
\]

Let $\operatorname{pr}_j(z)$ be the index of the scale-$R_j$ cell
containing $x_z$. At $j=0$ this is $z$; for $j\ge1$ the cell centre
is within $\sqrt d\,s_{R_j}/2\le R_j/64$ of $x_z$ and $R\le R_j/2$.
Thus its radius-$R_j$ ball contains $B(x_z,R)$. In particular,
$\mathcal W_z>c_0R_j^2$ implies
$J^{\mathrm{con}}_{j,\operatorname{pr}_j(z)}=1$. Splitting lengths
above $c_0R^2$ into intervals $(c_0R_j^2,c_0R_{j+1}^2]$ gives
\[
 (\mathcal W_z-c_0R^2)_+
 \le 3c_0\sum_{j\ge0} R_j^2 J^{\mathrm{con}}_{j,\operatorname{pr}_j(z)}.
\]

The map $\operatorname{pr}_j$ rounds $(s_R/s_{R_j})z$ coordinatewise
to the nearest integer, with ties rounded upwards. Since $s_R\le s_{R_j}$,
adjacent sites map to equal or adjacent sites, so $\operatorname{pr}_j(A)$
is a rooted animal of size at most $|A|$. Each coarse cell contains at
most $(1+s_{R_j}/s_R)^d\le c2^{jd}$ base centres. Consequently,
\[
 \sum_{z\in A}w_z(\mathcal W_z-c_0R^2)_+
 \le c_1u^{-q_0}\sum_{j\ge0}2^{jd}R_j^2
                  \bigl(\delta_j|A|+Z_j\bigr).
\]
Take $Z_{\beta_{\mathrm e}}$ to be the sum of the terms containing
$Z_j$ on the right. Both its expectation and the coefficient of $|A|$
are at most
\[
 c_n u^{-q_0}R^{2-n}\sum_{j\ge0}2^{-j(n-d-2)}
 \le u^{\beta_{\mathrm e}}
\]
for small $u$, by the choice of $n$. Adding
$c_0R^2\sum_{z\in A}w_z$ proves \eqref{eq:weighted-repair-cost}.
\end{proof}

\subsection{Endpoints and exceptional intervals}
\label{sec:anchors-and-exceptions}
To repair a missing source interval from $a$ to $b$, we join the
nearest occupied target vertices $[a]_{2,u}$ and $[b]_{2,u}$.
Even if $a,b$ lie in one repair box, their projections may lie
outside it. We extend the weighted repair bound to these projections,
sum the costs of intervals with an endpoint in an exceptional box,
and attach the target path to $[0]_{2,u}$ and $[z]_{2,u}$.

\begin{lemma}[Projected endpoints]
\label{lem:repair-anchors}
The bound \eqref{eq:weighted-repair-cost} holds with costs
$\widehat{\mathcal W}_z$ satisfying, for all $a,b\in\mathbb R^d$
with $|a-x_z|,|b-x_z|\le R$,
\[
 d_{2,u}([a]_{2,u},[b]_{2,u})\le\widehat{\mathcal W}_z.
\]
An occupied target vertex is its own projection.
\end{lemma}
\begin{proof}
Put $r_z=2R+|[x_z]_{2,u}-x_z|$. If $|a-x_z|\le R$, nearestness
gives $|[a]_{2,u}-x_z|\le |[x_z]_{2,u}-a|+|a-x_z|\le r_z$.
Take $\widehat{\mathcal W}_z$ to be the maximum of $d_{2,u}$ over
pairs of occupied vertices in $B(x_z,r_z)$.

At scale $s=2^jR\ge4R$, let $y$ be the centre of the cell containing
$x_z$, so $|x_z-y|\le s/64$. If $B(y,s/4)$ contains an occupied
vertex, then
\[
 r_z+|x_z-y|\le 2R+s/4+2|x_z-y|<s.
\]
Hence $\widehat{\mathcal W}_z\le c_0s^2$ unless the connection bound
fails in $B(y,s)$ or $B(y,s/4)$ is empty. An empty inner ball has
zero occupation. By \eqref{eq:overload-occupation-animal} with
$\varepsilon=1/2$, its indicator satisfies the same animal bound as
the connection failure: the coefficient and mean remainder are
$O_n(s^{-n})$ for every $n$. Sum the two bounds as in
Corollary~\ref{cor:connector-cost-envelope}, starting at $4R$.
\end{proof}

The vacancy formula \cite{Sznitman} and the capacity of a lattice
ball \cite[Proposition~6.5.2]{LL} give, uniformly in deterministic
$x\in\mathbb R^d$ and $s\ge2\sqrt d$,
\begin{equation}\label{eq:projection-vacancy-tail}
 \mathbb P(\mathcal I^u\cap B(x,s)=\varnothing)
 =\exp\{-u\operatorname{cap}(B(x,s))\}
 \le \exp\{-cu s^{d-2}\}.
\end{equation}
Here $B(x,s)$ denotes the lattice sites within distance $s$ of $x$.

\begin{lemma}[Repairs of exceptional intervals]
\label{lem:exception-endpoint-charge}
Fix $\beta_{\mathrm e}>0$ and $n_0>\beta_{\mathrm e}+(d+2)(1/2+\zeta)$.
Suppose a random set $\mathcal E$ of repair cell indices satisfies,
simultaneously for every rooted animal $A$,
\[
 |A\cap\mathcal E|\le u^{n_0}|A|+Z_{n_0},
 \qquad Z_{n_0}\ge0,\quad \mathbb E Z_{n_0}<\infty.
\]
Let a source path $\pi$ of length $D$ from $[0]_u$ be covered by
chronological trajectory segments with endpoints $a_i,b_i\in\pi$.
Assume $|a_i-b_i|\le cL$ and each vertex occurs at most twice among
the endpoints, as in Theorem~\ref{thm:source-chronological-cover}.
For small $u$, the intervals with an endpoint in an exceptional
cell can be repaired at total cost
$\le u^{\beta_{\mathrm e}}D+Z_u$, where $\mathbb E Z_u<\infty$ and
$Z_u$ is common to all such covers. At either end $a$ one may use
$[a]_{2,u}$ or any occupied target vertex within distance $cL$ of $a$.
\end{lemma}
\begin{proof}
Assign each such interval once, to an exceptional cell containing an
endpoint; let $w_z$ be the resulting counts. Each ambient cell contains
at most $cR^d$ source sites, each used at most twice. Along $\pi$, one
step changes each cell coordinate by at most one. Join successive cell
indices by at most $d$ grid steps and the initial index to $0$ by a
coordinate path. The resulting rooted animal $A$ satisfies
\[
 |A|\le c(D+1+|[0]_u|),\qquad
 w_z\le cR^d,\qquad \sum_z w_z\le cR^d|A\cap\mathcal E|.
\]
The assigned endpoint lies within $R/64$ of $x_z$. Since $L=o(R)$,
the other endpoint and all allowed nearby target vertices are within
distance $R$ of $x_z$. Choose $q_0>d(1/2+\zeta)$, so
$cR^d\le u^{-q_0}$ for small $u$. Lemma~\ref{lem:repair-anchors}
and \eqref{eq:weighted-repair-cost} with exponent $\beta_{\mathrm e}+1$ give
\[
 \sum_z w_z\widehat{\mathcal W}_z
 \le \bigl(cR^{d+2}u^{n_0}+u^{\beta_{\mathrm e}+1}\bigr)|A|
      +cR^{d+2}Z_{n_0}+Z_{\beta_{\mathrm e}+1}.
\]
Since $R=\lceil u^{-1/2-\zeta}\rceil$, our choice of $n_0$ makes
the coefficient of $D$ at most $u^{\beta_{\mathrm e}}$ for small
$u$. The two remainders have finite mean, as does $|[0]_u|$ by
\eqref{eq:projection-vacancy-tail}.
\end{proof}

For exceptions on another grid, apply the lemma to the repair cells
meeting their $cL$-neighbourhood, provided these satisfy the same
animal bound. Section~\ref{sec:global-exceptions} checks this for the
exceptional sets used in the path comparison.

For the prescribed endpoints and the choice of projection norm, fix
$u>0$ and put $k=3+\sqrt d$. The chemical-distance bound of
\cite[Theorem~1.3]{CP}, in the traversed-edge version explained in
\cite[Section~1]{HPR}, gives, for $s\ge2\sqrt d$ and some $\delta(u)>0$,
\begin{equation}\label{eq:endpoint-box-diameter}
 \sup_{x\in\mathbb R^d}
 \mathbb P\bigl(\exists\,a,b\in\mathcal I^u\cap B(x,ks):
                  d_u(a,b)>c_1(u)s\bigr)
 \le c_2(u)s^d e^{-c_3(u)s^{\delta(u)}}.
\end{equation}
Indeed, for each fixed $a$, condition on $a\in\mathcal I^u$ and apply
the cited estimate to $B_\infty(a,\lceil2ks\rceil)$. Sum over the at
most $cs^d$ candidate vertices $a$.

For a prescribed endpoint $x$, put $p=[x]_{1,u}$ and $q=[x]_{2,u}$.
If both traces meet the radius-$s$ ball about $x$, then
$|p-x|,|q-x|\le s$ and $|[p]_{2,u}-x|\le |q-p|+|p-x|\le3s$.
Integrating \eqref{eq:endpoint-box-diameter} on the target lattice
and \eqref{eq:projection-vacancy-tail} on both lattices gives
$\sup_{x,O}\mathbb E d_{2,u}(q,[p]_{2,u})\le c(u)$.

\begin{lemma}[Projection convention]
\label{lem:projection-invariance}
Let $[x]_u^{(1)}$ and $[x]_u^{(2)}$ be nearest occupied vertices in
the $\ell^1$ and Euclidean norms, respectively, with fixed measurable
tie rules. For each $u>0$ and $q>0$,
\[
 \sup_{x\in\mathbb R^d}\mathbb E\Delta_u(x)^q<\infty,
 \qquad \Delta_u(x)=d_u([x]_u^{(1)},[x]_u^{(2)}).
\]
The two choices give the same directional limits in
\eqref{eq:norm-definition}, almost surely and in $L^1$.
\end{lemma}
\begin{proof}
If $B(x,s)$ is occupied, both projections lie in $B(x,\sqrt d\,s)$
since $|v|\le |v|_1\le\sqrt d\,|v|$. The tails in
\eqref{eq:projection-vacancy-tail} and \eqref{eq:endpoint-box-diameter}
therefore give every moment of $\Delta_u(x)$ uniformly in $x$.

For any deterministic sequence $x_n$, the triangle inequality gives
\[
 \left|d_u([0]_u^{(1)},[x_n]_u^{(1)})
       -d_u([0]_u^{(2)},[x_n]_u^{(2)})\right|
 \le \Delta_u(0)+\Delta_u(x_n).
\]
After division by $n$, the right side tends to zero in $L^1$ by the
first moment bound, and almost surely by the second moment bound and
Borel--Cantelli. Take $x_n=nv$ in \eqref{eq:norm-definition}.
\end{proof}

\section{Proof of the path comparison}
\label{sec:chronological-cover}\label{sec:global-transport}
Fix $O\in O(d)$ and $z\in\mathbb Z^d$. Let $\gamma$ be a source
geodesic from $[0]_{1,u}$ to $[z]_{1,u}$, chosen from the source
configuration alone, and put $D=|\gamma|$. Replace $\gamma$ by an
ordered list of trajectory intervals. On the target lattice, follow
the paired intervals, join them through bridge intersections, and
repair the gaps. If $T_G$ is the total duration in lazy steps of the
good part of the cover, the source estimate gives
$aT_G\le(1+o(1))D+Z_u$, with $Z_u$ integrable. The corresponding
target bridges cost at most $a\mathbb E T_G$ in expectation up to
lower-order terms. This common speed $a$ gives the leading coefficient
one. We use Table~\ref{tab:scales} and
$N=\lceil c_{\mathrm{dur}}L^2\log L\rceil$.

\subsection{Covering the geodesic by trajectory intervals}
\label{sec:cover}
A geodesic need not use a trajectory's edges in chronological order.
We replace it by intervals of individual trajectories, traversed in
either direction. Their number controls the cost of joining them;
their durations control the cost of following them. We use only
$\mathcal F_1=\sigma(X)$, the source trajectories without their
sampling and joining marks.

An excursion in a scale-$L$ box is \emph{bad} if $\mathcal E_L$ of
Lemma~\ref{lem:conditional-core-lower} occurs, and \emph{good} otherwise.
Put $h_0=d+3$, $h_L=\lceil c_{\mathrm{occ}}uL^{d-2}\rceil$ and
$q_L=\lfloor cLL_f/\log L\rfloor$, with $2q_L$ below the crossing
threshold in Proposition~\ref{prop:two-scale-amplification}. Call a
cell \emph{exceptional} if its core has a crossing shorter than $2q_L$
or a vertex-simple path with more than $c_{h_0}\log^2L$ changes of
carrier for some assignment, or if its excursion count exceeds $h_L$
or some excursion has duration greater than $N$.

\begin{theorem}[Source cover]\label{thm:source-chronological-cover}
Fix $\delta_0>0$ and $2/d<\vartheta-\upsilon<\vartheta<1/2$ with
$\kappa_0=1-\vartheta(2+\delta_0)>0$ and
$\upsilon<\min\{\vartheta\gamma_0,\kappa_0/(2d)\}$, where $\gamma_0$
is given by Lemma~\ref{lem:conditional-core-lower} for $\delta_0$.
Every source geodesic $\gamma$ of length $D$ from $[0]_u$ admits
a replacement with the same endpoints by $r$ chronological intervals.
Each is a single edge or a segment of an excursion of duration at
most $N$ in a ball of radius $cL$. Their endpoints occur in order on
$\gamma$; each vertex is used at most twice as an endpoint.

Write $T_G$ for the total duration of intervals from good excursions
and single edges used in exceptional boxes, and $T_B$ for the
remaining duration. The choice of intervals is measurable in
$(X,\gamma)$, and the following bounds hold simultaneously for all
such $\gamma$, with a common integrable remainder $Z_u$:
\begin{align}
 r&\le c u^{2\vartheta-\upsilon}\log^3(1/u)D+Z_u,
 \label{eq:source-cover-count}\\
 aT_G&\le D+c u^{\vartheta\gamma_0-\upsilon}\log^3(1/u)D+Z_u,
 \label{eq:source-cover-good}\\
 T_B&\le c u^{\kappa_0/(2d)-\upsilon}\log^2(1/u)D+Z_u.
 \label{eq:source-cover-bad}
\end{align}
\end{theorem}

\begin{proof}
\emph{Counts along the geodesic.} Simultaneously for all rooted animals $A$,
\begin{equation}\label{eq:source-exception-animal}
 \#\{z\in A:z\text{ exceptional}\}\le u^{h_0}|A|+Z_u.
\end{equation}
Proposition~\ref{prop:two-scale-amplification} controls crossings and
carrier changes; Theorem~\ref{thm:global-weighted-overload} controls
the excursion count. For $m_z\le h_L$, the conditional tail for each
duration is $ce^{-cN/L^2}$ by Lemma~\ref{lem:conditional-core-lower}.
Apply \eqref{eq:bad-excursion-domination} and
\eqref{eq:integer-animal-bound} within each separated class, then
Lemma~\ref{lem:residue-classes}. Choosing $c_{h_0}$ and
$c_{\mathrm{dur}}$ sufficiently large gives the stated exponent.

Let $A_\gamma^+$ be the visited cells together with a coordinate path
from the cell of $[0]_u$ to $0$. By Lemma~\ref{lem:packing}, the
number of visited nonexceptional cells is at most $c(1+D/q_L)$. Add
\eqref{eq:source-exception-animal} and the $O(1+|[0]_u|/L)$ cells
of the coordinate path and absorb $u^{h_0}|A_\gamma^+|$. This gives
\begin{equation}\label{eq:source-fixed-root-budget}
 |A_\gamma^+|\le cD/q_L+Z_u ,
\end{equation}
since $\mathbb E|[0]_u|<\infty$ by \eqref{eq:projection-vacancy-tail}.
Integrable terms at fixed $u$ are included in $Z_u$ throughout.

Given the exterior and excursion endpoints, the bad-event probability
is at most $cL^{4-d+\delta_0}$. On $\{m_z\le h_L\}$ we have
$h_LcL^{4-d+\delta_0}\le cuL^{2+\delta_0}\le cu^{\kappa_0}$.
The same binomial domination and animal bounds, applied before
restricting to nonexceptional cells, give
\begin{equation}\label{eq:source-bad-count}
 N_{\mathrm{bad}}(\gamma)\le c u^{\kappa_0/(2d)}|A_\gamma^+|+Z_u ,
\end{equation}
where $N_{\mathrm{bad}}(\gamma)$ counts bad excursion occurrences in
the visited nonexceptional cells, labelled by cell and occurrence.

\emph{Partitioning the path.} Cut $\gamma$ into blocks of $q_L$ edges
(the last may be shorter). A block starting in a nonexceptional cell
stays in its core; otherwise its initial subpath crosses from
$B(x_z,L/8)$ to $B(x_z,L/2)\setminus B(x_z,L/4)$ in at most $q_L$
edges. Assign each edge to an excursion of the cell that traverses
it, using a fixed source-measurable tie rule. Splitting at changes
of carrier gives at most $1+c_{h_0}\log^2L$ pieces per block.
For blocks starting in exceptional cells, keep one source traversal
of duration one per edge. There are at most $cL^d$ block starts per
cell by vertex simplicity. Hence the number $r_0$ of pieces satisfies
\[
 r_0\le c(1+D/q_L)\log^2L+
 c q_LL^d\bigl(u^{h_0}|A_\gamma^+|+Z_u\bigr)
 \le cD\log^2L/q_L+Z_u ,
\]
by \eqref{eq:source-fixed-root-budget} and $q_LL^du^{h_0}\le1$.

\emph{Chronological replacement.} Read the pieces in order. Keep each
exceptional single edge. For a good carrier $W$, use the segment
between the first visits in $W$ to the two endpoints, in the required
direction. For a bad carrier $W$, jump instead to the end of the last
remaining piece carried by the same occurrence of $W$, again using
the interval between first visits. Resume after that piece. This
consumes whole pieces and uses each bad occurrence at most once.

For a retained good piece of $d'$ edges with endpoints $W_i,W_j$,
the excursion bound gives
\[
 a|j-i|\le
 d_{\mathcal H_W[0,\tau(W)]|_{B(x_z,L/2)}}(W_i,W_j)
     +cL^{2-\gamma_0}
 \le d'+cL^{2-\gamma_0}.
\]
The last inequality uses the original piece, all of whose edges are
carried by $W$. A single edge costs one step and $a\le1$; a bad
interval costs at most $N$. The original pieces are disjoint in edge
indices, so
\[
 r\le r_0,\qquad aT_G\le D+cL^{2-\gamma_0}r_0,\qquad
 T_B\le N N_{\mathrm{bad}}(\gamma).
\]
Now use \eqref{eq:source-fixed-root-budget}, \eqref{eq:source-bad-count}
and
\begin{align*}
 \frac{\log^2 L}{q_L}&\le c u^{2\vartheta-\upsilon}\log^3(1/u),&
 \frac{L^{2-\gamma_0}\log^2 L}{q_L}
       &\le c u^{\vartheta\gamma_0-\upsilon}\log^3(1/u),\\
 \frac{N u^{\kappa_0/(2d)}}{q_L}
       &\le c u^{\kappa_0/(2d)-\upsilon}\log^2(1/u).
\end{align*}
These are \eqref{eq:source-cover-count}--\eqref{eq:source-cover-bad}.
\end{proof}

\subsection{Choice of parameters}\label{sec:global-parameters}
A failed junction costs $O(R^2)$ to repair. We choose the scales
so that this factor times the expected number of failures is
$o(1)\mathbb ED+c(u)$. Fix $n_0>1$ for the desired cost
$u^{n_0}D+Z_u$ of spatial exceptions.

\emph{Spatial exceptions.} Take $\zeta<1/4$. The cutoff
$Kp^{-1}u^{-1}\le cu^{-4}$ since $b\le3/4$. For a field whose mesh,
physical dependence range and enlargement are at most $cu^{-4}$,
a repair cell tests at most $cu^{-4d}$ original sites or cells,
since all meshes are at least one. If each is marked with probability at most
$h$, the resulting field has one-cell probability at most $cu^{-4d}h$
and dependence range at most $cu^{-4}$ in repair-cell units. By
\eqref{eq:finite-range-animal} and
Lemma~\ref{lem:exception-endpoint-charge}, its contribution to the
coefficient of $D$ from the exceptional-cell count is at most
\[
 cR^{d+2}u^{-4(d-1)}(u^{-4d}h)^{1/(2d)}
 \le c u^{-8(d+1)}h^{1/(2d)} .
\]
Here $R^{d+2}\le cu^{-3(d+2)/4}$; the weighted repair estimate can
be used with error exponent $n_0+1$. Fields with unbounded radii
are summed separately in Section~\ref{sec:global-exceptions}.

\emph{Bridge families.} For a fixed family of at most $cuH^d/K$ bridge occurrences
with endpoints of diameter $O(H)$ on each lattice and paired
endpoints within $c\log K$, \eqref{eq:q-delta-bounds} gives
\[
 q_s+\delta_s\le c\bigl(u^{\,2-bd(1+5\sigma)/2}
                   +u^{\,1-b(1+3d\sigma/2)}\bigr),
 \qquad s=1,2.
\]
Both exponents are positive for $b=3/(d-1)$ and $\sigma=10^{-3}$.
Choose $m_0$ so large that the bound
$c_{m_0}(q_1+\delta_1)^{m_0/2}$ in
Lemma~\ref{lem:component-intensities} is at most
$u^{2d\{n_0+8(d+1)+1\}}$ for small $u$. With this fixed cutoff,
Theorems~\ref{thm:partition-source-coupling}
and~\ref{thm:partition-chemical-upper} give $\eta_c,\eta_m>0$ such that
\begin{equation}\label{eq:global-local-errors}
 \theta_u\le c u^{\eta_c},\qquad
 \mathbb E[(D_K^i(Y)-aK)_+\mid\mathcal R_2=\mathfrak r]
 \le c K^{1-\eta_m}.
\end{equation}
Here $D_K^i(Y)$ is the distance between the endpoints of target
bridge $i$ in its own trace. The number $\theta_u$ bounds the rejection
probability conditional on any
source filling with admissible partition, and the second bound holds
for every target partition $\mathfrak r$ of positive probability
satisfying the same admissibility conditions.

\emph{Joining and source scales.} By \eqref{eq:skeleton-normalization},
$m_\infty\asymp p^{-1}$ and $\alpha\asymp up/K$, so
$\varepsilon_*=[\alpha(KL_0)^{d/2}]^{-1/2}
\asymp u^{\eta_{\rm join}}$, with
$\eta_{\rm join}=d(d-4)/(4(d-1))$. Fix $0<\eta_s<\eta_{\rm join}$
and $0<2\omega<\beta d/2-1$. Use $\epsilon_j=u^{\eta_s}2^{-\omega j}$
in Lemmas~\ref{lem:height-fluctuations} and~\ref{lem:unpaired};
then $\sum_j\epsilon_j=O(u^{\eta_s})$.

Put $\varepsilon_{\rm tr}=1-2\vartheta+\upsilon$.
Choose $2/d<\vartheta<1/2$ close enough to $1/2$ that the last
inequality below holds at $\upsilon=\zeta=0$. Next choose
$0<\delta_0<1/\vartheta-2$, take $\gamma_0>0$ from
Lemma~\ref{lem:conditional-core-lower}, and finally choose
$\upsilon,\zeta>0$ sufficiently small that $\zeta<1/4$ and
\begin{equation}\label{eq:global-exponent-choice}
 \begin{gathered}
 \vartheta-\upsilon>2/d,\qquad
 \kappa_0=1-\vartheta(2+\delta_0)>0,\qquad
 \upsilon<\min\{\vartheta\gamma_0,\kappa_0/(2d)\},\\
 \varepsilon_{\rm tr}+2\zeta<\min\{\eta_c,\eta_s,b\sigma/2,1-b\}.
 \end{gathered}
\end{equation}
Since $b(1/2+\sigma)<2/d<\vartheta-\upsilon$, this also gives
$R_0\ll H\ll L_f\ll L\ll u^{-1/2}\ll R$.

\subsection{Coupling the bridge fillings}
\label{sec:global-coupling}\label{sec:global-exceptions}
The paired skeletons specify the bridge endpoints. We now couple the
fillings to preserve the connections needed at switches and identify
the exceptional regions where this argument is unavailable.

Use the skeleton coupling of Section~\ref{sec:skeleton-coupling} at
intensity $2u/K$. Shift a grid of mesh $H/(10\sqrt d)$ uniformly in a
fundamental cell, independently of the histories. Among bridge pairs
belonging to seeds retained on both lattices, those whose source
starting vertices lie in the same cell form a \emph{family}. It is
\emph{regular} if it has at most $c\,uH^d/K$ labels, each bridge's
endpoints are at distance at most $R_0$, and paired endpoints
are within $c\log(1/u)$. Its source endpoints have diameter
$\le H/10+2R_0\le H$; admissibility therefore only requires at most
$m_0$ labels in nontrivial components.

Include the shift in $\mathscr J$. Given $\mathscr J$, apply
Theorem~\ref{thm:partition-source-coupling} independently in the
regular families; fill all remaining occurrences independently. Each
conditional marginal is its prescribed bridge product, hence gives
level-$u$ interlacements by Proposition~\ref{prop:exact-time-blocking}.
The conditional source marginal does not depend on the shift.

Enlarge the exceptional regions below by
$c(L+K+H+\log(1/u))$: an affected interval lies within $cL$ of its
endpoint, rounding adds at most $K$ steps, and a family cell has
diameter $H/10$. Paired skeleton vertices locate target exceptions
on the source side; use Lemma~\ref{lem:exceptional-seeds} with $q_*=1$
for long or badly paired seeds. Conditional on the shift, a field on
a grid of mesh at least one, with site probability $h$ and physical
dependence range $t$, marks a repair cell after enlargement by radius
$l$ with probability at most $c(l+R+1)^d h$. Its range in repair-cell
units is at most $c(1+(l+t)/s_R)$. We apply
\eqref{eq:finite-range-animal} to each field and add the bounds.

\emph{(a) Height exceptions.}
Let $h_j$ bound the probability at a site of either height exception
in \eqref{eq:joining-loss-flags}. By
\eqref{eq:skeleton-height-exceptions} and the choice of $\epsilon_j$,
\begin{equation}\label{eq:global-height-tail}
 h_j\le c\exp\{-c u^{-2(\eta_{\mathrm{join}}-\eta_s)}2^{\chi j}\},
 \qquad \chi=\beta d/2-1-2\omega>0 .
\end{equation}
On each lattice the dependence range is $2K(L_j+1)$. Mark a ball of
radius $\mathfrak n_j=(K/p)u^{-1}2^{2j}$ around every exceptional
site, with the margin above. The site in \eqref{eq:joining-loss-flags}
is the root of the selected or discarded second child. If the child
has duration at most $\mathfrak n_j$, its entire trace lies in this
ball. This covers the source charges $w_{j,i}^-$ and, by the seed
pairing, the source endpoints of the target charges $w_{j,i}^+$ in
Lemma~\ref{lem:unpaired}.

\emph{(b) Long children.}
The original and selected second chains each have the Poisson walk law
of root intensity $\alpha_j$, the latter by \eqref{eq:joining-product}
and Poisson displacement. Use these two marginal laws separately. For a chain of
duration $\tau$ in lazy steps,
$\mathbb E\exp(cp\tau/K)\le\exp(c_1 2^j)$: its pattern contains
$2^j$ independent geometric seed lengths, and its links contribute
at most $cK2^jL_0$ steps since $\beta<1$. Hence
\[
 \mathbb P(\tau>2^h\mathfrak n_j)
 \le c\exp\{-c2^hu^{-1}2^{2j}\},\qquad h\ge0 .
\]
For $\tau\in(2^h\mathfrak n_j,2^{h+1}\mathfrak n_j]$ mark the ball of
radius $2^{h+1}\mathfrak n_j$ about the root, with the same margin.
In (a) and (b), all radii and ranges are polynomial in $u^{-1},2^j,2^h$.
The exponential tails make the animal coefficients and mean remainders
summable in $j,h$, with sums smaller than any fixed power of $u$.

\emph{(c) Irregular families.}
For a ball $B$ of radius $cH$ containing the cell, the family size is
bounded by $N_B=\sum_w L_B(w)$, where $L_B(w)$ counts sampled visits
of an initial source seed $w$. Set $\lambda_0=\alpha/p\asymp u/K$.
By the heat kernel bound,
\[
 \mathfrak g_B=\sup_x\sum_{n\ge0}(1-p)^n\sum_{y\in B}Q_1^{Kn}(x,y)
 \le 1+\sum_{n\ge1}\min\{1,cH^d(Kn)^{-d/2}\}\le c(1+H^2/K).
\]
Let $w_x$ be a seed rooted at $x$ with its prescribed geometric length.
By Poisson marking and ordering the $r$ visit times,
\begin{equation}\label{eq:global-word-cumulants}
 \left.\frac{d^r}{dt^r}\log\mathbb E e^{tN_B}\right|_{t=0}
 =\alpha\sum_{x\in\Lambda_1}\mathbb E[L_B(w_x)^r]
 \le r!\lambda_0|B|\,\mathfrak g_B^{r-1},\qquad r\ge1 .
\end{equation}
Indeed, summing over the root and first ordered time gives $|B|/p$;
each further time gives at most $\mathfrak g_B$. Summing the series
at $t=(2\mathfrak g_B)^{-1}$ and applying the exponential Markov
inequality gives
\begin{equation}\label{eq:global-word-count-tail}
 \mathbb P(N_B>c_1\lambda_0H^d)
 \le e^{-c\lambda_0H^d/\mathfrak g_B},\qquad
 \lambda_0H^d/\mathfrak g_B\ge cuK^{d/2-1+(d-2)\sigma}.
\end{equation}
The exponent grows as a power of $u^{-1}$. Restricting to seeds of
duration at most $\mathfrak n_0$ decreases the count and restricts
the contributing roots to distance $\mathfrak n_0$ of $B$.
Lemma~\ref{lem:exceptional-seeds} covers the longer seeds.

Also mark the radius-$\mathfrak n_0$ ball around a short source seed's
root if any bridge moves more than $R_0/2$ from its start.
The free-walk maximal inequality and a union bound over its bridges
give probability at most $c(1+\mathfrak n_0/K)e^{-cK^\sigma}$
per short seed. Outside these and the pairing exceptions, target
endpoint displacements are at most $R_0/2+2c\log(1/u)\le R_0$.
One failed test marks the whole family cell. These bounds absorb
every polynomial enlargement cost.

\emph{(d) Large source components.}
Given $\mathscr J$, the source families are independent. In a regular
family, the probability of more than $m_0$ labels in nontrivial
components is at most $c_{m_0}(q_1+\delta_1)^{m_0/2}$ by
Lemma~\ref{lem:component-intensities}. As in
Section~\ref{sec:global-parameters}, this is at most
$u^{2d\{n_0+8(d+1)+1\}}$, uniformly in the family. Thus the cell
indicators are conditionally dominated by independent Bernoulli
variables with this deterministic parameter. The animal bound, given
the shift, absorbs the enlargement and the factor $R^{d+2}$ in
Lemma~\ref{lem:exception-endpoint-charge}.

Together (a)--(d) and that lemma give total repair cost at most
$u^{n_0}D+Z_u$, with $\mathbb EZ_u<\infty$, uniformly in the
displacement and rotation. No restriction on target component sizes
is needed: on acceptance their labels agree with the admissible
source partition, and on rejection the junctions will be repaired.

\subsection{Transferring the intervals and their junctions}
\label{sec:geodesic-transport}
Write $v_0,\ldots,v_r$ for the successive endpoints of the source
cover. We follow the paired target pieces in this order, joining
them through their contact components when possible and by repairs
otherwise. Lengths and bridge counts include multiplicities.

With $T=T_G+T_B$ and $\varepsilon_{\mathrm{tr}}=1-2\vartheta+\upsilon$,
Theorem~\ref{thm:source-chronological-cover} gives
\begin{equation}\label{eq:global-source-cover}
 \begin{gathered}
 r\le\chi_uD+Z_u,\qquad
 \chi_u=c_1u^{1-\varepsilon_{\mathrm{tr}}}\log^3(1/u),\\
 aT_G\le(1+\xi_u)D+Z_u,\qquad
 T_B\le\xi_uD+Z_u,\qquad T\le c_1D+Z_u,\qquad \xi_u\longrightarrow0.
 \end{gathered}
\end{equation}

Here $\xi_u$ is the sum of the two error coefficients in
\eqref{eq:source-cover-good} and \eqref{eq:source-cover-bad}.

\emph{Intervals.} An interval is missing if it meets a link or lies
in a seed without a surviving target partner. Let $N_{\mathrm{gap}}$
count intervals meeting links and $N_{\mathrm{sew}}$ count the other
missing intervals not already charged to a spatial exception.
Since the cover is chosen from $\mathcal F_1$ alone,
Lemmas~\ref{lem:gap-count} and~\ref{lem:unpaired} give
\begin{align}
 \mathbb E[N_{\mathrm{gap}}\mid\mathcal F_1]
 &\le c_1\bigl((p/K)T+pL_0r\bigr),\label{eq:global-gap-count}\\
 \mathbb E N_{\mathrm{sew}}
 &\le 2\mathbb E r\sum_j\epsilon_j
 \le c_1u^{\eta_s}\mathbb E r.\label{eq:global-sewing-count}
\end{align}
Omit missing and spatially exceptional intervals. Round the others
outwards to sampling times, adding at most $2K$ steps per interval.
Seed boundaries are sampling times, so each rounded interval stays
in its seed. Its target bridges concatenate in order, reversed for
an interval traversed backwards.

For intervals counted in $T_G$, the multiset $\mathcal B_G$ of rounded
target bridges has size at most $T_G/K+2r$. Let $\mathscr F$ record
$\mathscr J$ and the source fillings aligned with their skeletons,
including those of discarded seeds used in (c).
The list is $\mathscr F$-measurable: for selection we use the actual
source and history events, not their auxiliary Bernoulli bounds.
The discarded fillings are independent of the retained fillings
conditionally on $\mathscr J$. Let $D_{\mathfrak b}$
be the endpoint distance in bridge $\mathfrak b$ and
$\mathcal A_{F(\mathfrak b)}$ the acceptance event of its family.
The selected families are regular with admissible source partitions,
so Corollary~\ref{cor:selected-bridge-costs} gives
\begin{equation}\label{eq:global-selected-chemical}
 \begin{aligned}
 \mathbb E\!\left[\sum_{\mathfrak b\in\mathcal B_G}
   (D_{\mathfrak b}-aK)_+\mathbf1_{\mathcal A_{F(\mathfrak b)}}
   \,\middle|\,\mathscr F\right]
 &\le c_1K^{1-\eta_m}|\mathcal B_G|,\\
 \mathbb E\!\left[\sum_{\mathfrak b\in\mathcal B_G}
   K\mathbf1_{\mathcal A_{F(\mathfrak b)}^c}
   \,\middle|\,\mathscr F\right]
 &\le K\theta_u|\mathcal B_G|.
 \end{aligned}
\end{equation}
On acceptance use a shortest path in the target bridge; on rejection
follow the whole bridge at cost at most $K$. For intervals counted in
$T_B$, simply follow their rounded target pieces, at total cost at
most $T_B+2Kr$.

\emph{Junctions.} At a junction of two retained intervals, if the
incident bridge occurrences coincide, their target trace joins the
rounded ends in at most $K$ steps. If the visits are in
$[\ell,K-\ell]$ of distinct bridges of one accepted family, the
labels are adjacent in the source contact graph. Their target labels
therefore lie in a common component of at most $m_0$ bridges. A
simple chain in this component joins the rounded ends in at most
$m_0K$ steps, whether or not the two target bridges meet directly.

For the remaining junctions there are three estimates. Given
$\mathcal F_1$, each specified visit has a uniform time residue, so
the probability of a trimmed visit is at most $c_1\ell/K$. Given the
source and its skeleton, the grid shift is still uniform by
\eqref{eq:delayed-prescribed-marginals}. If both source bridge starts
are within $R_0$ of the junction, as required for retention, the
chance the shift separates them is at most $c_1R_0/H$. Apply both
bounds to the original visits before restricting to retained intervals.
Finally, given $\mathscr F$, rejection of an admissible regular family has
probability at most $\theta_u$. Summing bounds the expected number
of failed junctions by $c_1(\ell/K+R_0/H+\theta_u)\mathbb E r$.

\emph{Repairs.} Each rounded target end is a skeleton vertex within
$2R_0+c_1\log(1/u)$ of the corresponding $v_i$: its source bridge
stays within $R_0$ of its start and the paired skeleton vertices are
close.
For an omitted interval from $v_{i-1}$ to $v_i$, join the rounded ends of its
retained neighbours, using the corresponding projection
$[v_{i-1}]_{2,u}$ or $[v_i]_{2,u}$ if that neighbour is absent.
Consecutive omissions thus agree at their shared projection. At a
failed junction join the two rounded ends directly. At the first
and last vertices there are at most two further repairs from retained
ends to $[v_0]_{2,u}$ or $[v_r]_{2,u}$. Finally attach these
projections to $[0]_{2,u}$ and $[z]_{2,u}$, at mean cost at most
$c(u)$ by Section~\ref{sec:anchors-and-exceptions}. If $r=0$, only
these last attachments are needed.

The endpoints of each source interval are at most $c_1L$ apart.
Assign each repair to the cell of one source endpoint. Its physical
points before projection are within
$c_1(L+R_0+\log(1/u))=o(R)$ of that endpoint.
Lemma~\ref{lem:exception-endpoint-charge} bounds the cost of spatially
exceptional intervals. Each remaining request costs at most
$\widehat{\mathcal W}_z$ in its assigned cell $z$, by
Lemma~\ref{lem:repair-anchors}. The visited cells lie in a rooted
animal of size at most $c_1(D+1+|[0]_{1,u}|)$, as in the proof of
Lemma~\ref{lem:exception-endpoint-charge}. Each contains at most
$c_1 R^d$ source vertices, each charged only a bounded number of
times. Apply \eqref{eq:weighted-repair-cost} with these counts as
weights, $q_0>d(1/2+\zeta)$ and error exponent $n_0+1$. Taking
expectations, absorb the $O(R^2)$ allowance for the two end repairs
into $c(u)$. The interval and junction estimates then give
\begin{equation}\label{eq:global-repair-cost}
 \mathbb E\mathcal C_{\mathrm{rep}}
 \le c_1R^2\,\mathbb E\!\left[(p/K)T+
  \bigl(pL_0+u^{\eta_s}+\ell/K+R_0/H+\theta_u\bigr)r\right]
       +c_1u^{n_0}\mathbb ED+c(u).
\end{equation}

\subsection{Adding the costs}
\label{sec:adding-costs}
Concatenate the target intervals, the paths through contact components
and the repairs in source order with the endpoint attachments. Use fixed tie rules for
connecting paths and erase loops. The resulting measurable path
$\widetilde\gamma$ joins $[0]_{2,u}$ to $[z]_{2,u}$.

For the good intervals the leading target cost is
$aK|\mathcal B_G|\le aT_G+2aKr$. The excess on accepted bridges
and the cost on rejected bridges are bounded by
\eqref{eq:global-selected-chemical}. The bad intervals cost at most
$T_B+2Kr$, and successful junctions cost at most $m_0Kr$. Thus
\begin{equation}\label{eq:global-total-cost}
 \mathbb E|\widetilde\gamma|
 \le a\mathbb ET_G+\mathbb ET_B+cK\mathbb Er
      +c(K^{-\eta_m}+\theta_u)\mathbb ET
      +\mathbb E\mathcal C_{\mathrm{rep}} .
\end{equation}
By \eqref{eq:global-source-cover}, $aT_G\le(1+\xi_u)D+Z_u$:
the same speed $a$ on both lattices gives leading coefficient one.

Put $\eta_*=\min\{\eta_s,\eta_c,b\sigma/2\}$. By Table~\ref{tab:scales}
and \eqref{eq:global-local-errors},
\[
 pL_0+u^{\eta_s}+\theta_u+\ell/K+R_0/H\le c u^{\eta_*},
 \qquad R^2p/K\le c u^{1+b-2\zeta}.
\]
Substituting \eqref{eq:global-source-cover} and \eqref{eq:global-repair-cost}
into \eqref{eq:global-total-cost}, and absorbing the integrable remainders
into $c(u)$, gives \eqref{eq:main-transport} with error at most
\begin{align*}
 &c\{\xi_u+K\chi_u+K^{-\eta_m}+\theta_u
               +R^2(p/K+\chi_u u^{\eta_*})+u^{n_0}\}\\
 &\qquad\le c\bigl[\xi_u+u^{b\eta_m}
       +\log^3(1/u)\{u^{1-\varepsilon_{\mathrm{tr}}-b}
                   +u^{\eta_*-\varepsilon_{\mathrm{tr}}-2\zeta}\}\bigr].
\end{align*}
Here $pL_0=O(u)$, $\eta_*\le b\sigma/2<1$, and $n_0>1$.
Both exponents in braces are positive by \eqref{eq:global-exponent-choice}.
Since $\xi_u\to0$ and all bounds are uniform in $z$, $O$ and the
choice of geodesic, this proves Theorem~\ref{thm:main-transport}.

\subsection{A polynomial rate}
\label{sec:rate}
Every error in the path comparison is a positive power of $u$ times
at most $\log^3(1/u)$. The additive term $c(u)$ disappears in the
directional limit at fixed $u$.

\begin{corollary}[A polynomial rate]\label{cor:polynomial-isotropy}
There exist $c,u_0,\kappa_{\mathrm{iso}}>0$, depending only on $d$,
such that for $0<u<u_0$ the error in Theorem~\ref{thm:main-transport}
can be chosen with $\varepsilon_u\le cu^{\kappa_{\mathrm{iso}}}$.
Moreover,
\[
 \sup_{|v|=1}\left|\frac{\rho_u(v)}{\rho_u(e_1)}-1\right|
 \le cu^{\kappa_{\mathrm{iso}}}.
\]
\end{corollary}
\begin{proof}
Fix the parameters as in Section~\ref{sec:global-parameters}. By
\eqref{eq:source-cover-good}--\eqref{eq:source-cover-bad}, the preceding
error bound is at most $cu^{2\kappa_{\mathrm{iso}}}\log^3(1/u)$, where
\[
 2\kappa_{\mathrm{iso}}=
 \min\{\vartheta\gamma_0-\upsilon,\ \kappa_0/(2d)-\upsilon,\
 b\eta_m,\ 1-\varepsilon_{\mathrm{tr}}-b,\
 \eta_*-\varepsilon_{\mathrm{tr}}-2\zeta\}>0.
\]
This proves the asserted rate for $\varepsilon_u$.

For a rational unit vector $v$, choose an integer $m\ge1$ with
$mv\in\mathbb Z^d$ and an orthogonal map $O$ with $Oe_1=v$.
Apply \eqref{eq:main-transport} to $nmv$ with rotation $O$, and to
$nme_1$ with rotation $O^{-1}$. The target chemical distance is
bounded by the constructed path length and, in target coordinates,
the two displacements are $nme_1$ and $nmv$, respectively. Divide by
$nm$ and use the $L^1$ limit \eqref{eq:norm-definition} on each
lattice to obtain
\[
 (1+\varepsilon_u)^{-1}\le \rho_u(v)/\rho_u(e_1)\le1+\varepsilon_u.
\]
Rational unit vectors are dense in the unit sphere by stereographic
parametrization. Since $\rho_u$ is a norm, $v\mapsto\rho_u(v)$ is
continuous, and the bound extends to every unit vector.
\end{proof}

\end{document}